\documentclass{article}
\usepackage[utf8]{inputenc}
\usepackage{mathrsfs}
\usepackage{authblk}
\usepackage{mathtools}
\usepackage[colorinlistoftodos]{todonotes}  

\usepackage{comment}
\usepackage{amsmath}
\usepackage{amssymb}
\usepackage{amsthm}
\usepackage{mathrsfs}

\numberwithin{equation}{section}

\usepackage[left=3cm, right=3cm]{geometry}

\usepackage[T1]{fontenc}
\usepackage[utf8]{inputenc}
\usepackage[english]{babel}
  \usepackage{lmodern}  
\usepackage{graphicx}  \usepackage[x11names,dvipsnames]{xcolor}
\usepackage{subfigure}
\usepackage{tikz, caption}
\usetikzlibrary{calc, angles, quotes}
\usepackage{pgfplots}
\pgfplotsset{compat=1.18}
\usetikzlibrary{decorations.pathreplacing, arrows.meta, calc}
\usetikzlibrary{patterns, intersections}

\usepackage{makeidx}
\makeindex

\usepackage{multicol}
\usepackage{float}
\usepackage{tikz,pgf}
\usepackage{tikz-cd}
\usepackage{float}
\usepackage{xcolor}
\usepackage[all,knot,arc,color,web]{xy}
\usepackage{graphicx}
\xyoption{curve}
\usepackage{bbold}
\usepackage{fancyhdr}
\usepackage{stmaryrd}
\usepackage{hyperref}
\theoremstyle{plain}
\newtheorem{theorem}{Theorem}[section]
\newtheorem*{theorem*}{Theorem}
\newtheorem{proposition}[theorem]{Proposition}
\newtheorem*{proposition*}{Proposition}
\newtheorem{corollary}[theorem]{Corollary}
\newtheorem{lemma}[theorem]{Lemma}
\newtheorem{definition}[theorem]{Definition}

\theoremstyle{definition}
\newtheorem{remark}[theorem]{Remark}

\newtheorem{example}[theorem]{Example}

\newtheorem{conjecture}[theorem]{Conjecture}
\newcommand{\eps}{{\varepsilon}}

\title{Dissipative outer area billiards}
\author[1]{Luca Baracco}
\author[1]{Olga Bernardi}
\author[2]{Ana Chavez Caliz}
\author[3]{Corentin Fierobe} 
\author[3,4]{Alfonso Sorrentino}
\author[5]{Serge Tabachnikov}
\affil[1]{Department of Mathematics, University of Padova, Italy}
\affil[2]{IMATE Unidad Cuernavaca, UNAM, Mexico}
\affil[3]{Department of Mathematics, University of Rome Tor Vergata, Italy}
\affil[4]{School of Mathematics, Institute for Advanced Study, Princeton, USA}
\affil[5]{Department of Mathematics, Penn State University, USA}

\begin{document}

\maketitle

\begin{abstract}
\noindent
We study several dissipative versions of planar outer area billiards. For a constant dissipation factor $a\in(0,1)$, the resulting map is conformally exact symplectic. We prove that the boundary attracts a full neighborhood and, for sufficiently strong dissipation, coincides with the global attractor, so that no nontrivial periodic orbit exists. On the other hand, we construct smooth strongly convex tables possessing nontrivial periodic orbits, including attracting ones, and study their persistence under weak dissipation. We also consider periodically varying conformal factors: when their product is one, we prove the existence of circumscribed polygons with prescribed division ratios and obtain rigidity results for ellipses. For circular tables with a position-dependent conformal factor, we find an invariant area form and, under suitable assumptions, an exact symplectic variational formulation and invariant curves near infinity. Finally, we investigate a higher-dimensional dissipative version of outer symplectic billiards.
\end{abstract}

\tableofcontents

\section{Introduction}

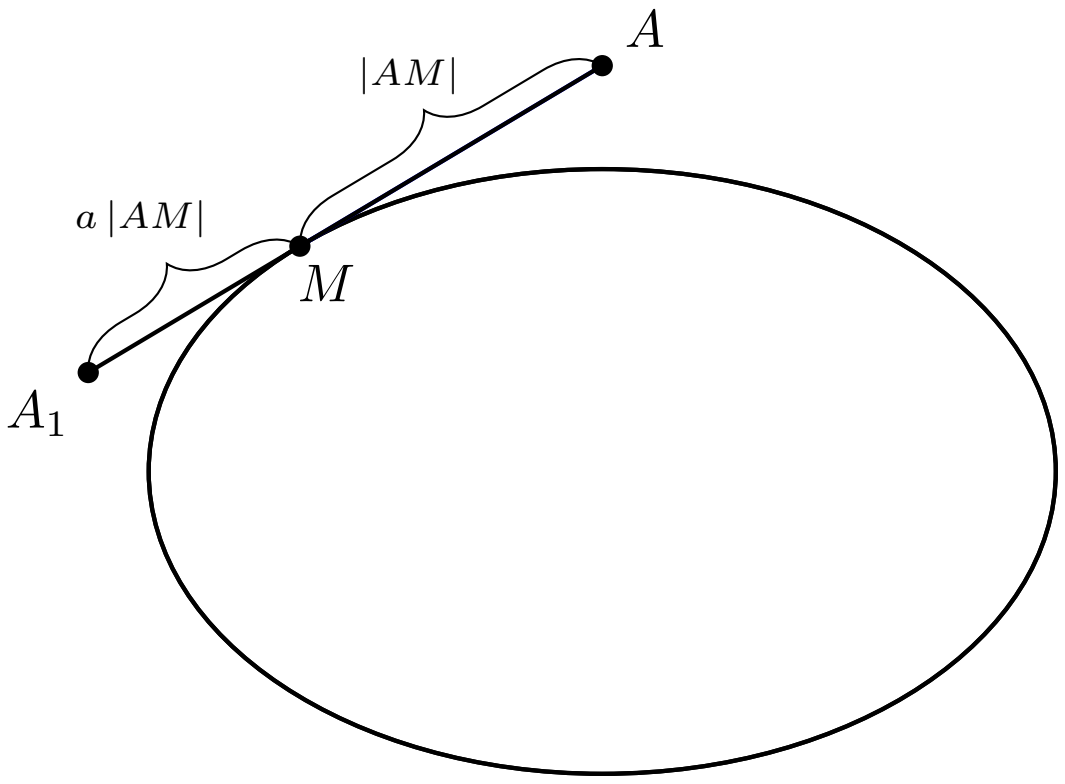
\begin{figure}[h]
\centering
\begin{tikzpicture}[scale=1]
    \draw[thick] (0,0) ellipse (3 and 2);
    \coordinate (M1) at (-2.0, 1.49);
    \coordinate (P) at (0, 2.684);
    \coordinate (Q) at (-3.4, 0.6542); 
    \draw[thick] (0,0) ellipse (3 and 2);
    \draw[thick, blue] (P) -- (M1);
    \draw[thick] (P) -- (M1) -- (Q);
    \fill (P) circle (2pt) node[above, xshift= 8 pt] {$A$};
    \fill (Q) circle (2pt) node[below left] {$A_1$};
        \fill (M1) circle (2pt) node[below, xshift = 5 pt] {$M$};
    \draw[decorate, decoration={brace, amplitude=10pt, mirror}] (P) -- (M1) node[midway, above, xshift=-8pt, yshift= 8 pt] {\scriptsize{$|AM|$}};
    \draw[decorate, decoration={brace, amplitude=10pt, mirror}] (M1) -- (Q) node[midway, above, xshift=-10pt, yshift= 10 pt] {\scriptsize{$a\,|AM|$}};    
    \end{tikzpicture}
\caption{First iteration of the dissipative outer billiard map.}
\label{fig:dissipative_outer_billiard}
\end{figure}

Outer billiards constitute a class of discrete dynamical systems associated with convex bodies. Given a strictly convex planar domain $\Omega$ and a point outside it, the outer billiard map is defined by choosing one of the two supporting lines through the point and reflecting the exterior point through the corresponding point of tangency. The system, which goes back at least to the work of B.~H.~Neumann \cite{neumann1959sharing}, has since been studied from several different viewpoints, including convex geometry, Hamiltonian dynamics and polygonal dynamics; see the paper \cite{Hasselblatt2026} by B.~Hasselblatt for a recent account of its origins and early development. Further variants, such as symplectic, contact, length, and refractive outer billiards, have also attracted considerable attention; see, for example,
\cite{AlbersChavezCalizTabachnikov2024,ChavezJackman2026,AlbersEdwardsCostaTabachnikov2025,Park2026}. \\
~\newline
\noindent Throughout the paper, a strongly convex planar domain is a strictly convex planar domain with $C^2$ boundary whose curvature is everywhere strictly positive. The classical outer billiard map is area-preserving. In this paper, we study several natural dissipative modifications of it.  \\
~\newline
\noindent
\textbf{Conformally symplectic outer billiards.} Fix $a\in(0,1)$. After choosing the right supporting line through a point $A$, let $M$ be its tangency point with $\partial\Omega$. Instead of reflecting $A$ symmetrically about $M$, we place its image $A_1$ on the opposite side of $M$ and require
\[
|A_1M|=a|AM|\, .
\]
\noindent We denote the resulting map by $\psi_a$; see Figure~\ref{fig:dissipative_outer_billiard}. The same definition makes sense for every $a>0$. Values $a>1$ give rise to expanding dynamics; by reversing the dynamics, choosing the opposite supporting line, and replacing $a$ with $1/a$, this case reduces to the dissipative regime $0<a<1$. We therefore focus first on the latter. \noindent It is a smooth analogue of the contractive outer billiards about polygons considered in \cite{DelMagnoGaivaoGutkin2015}. In contrast with the polygonal case, the boundary of a smooth table consists entirely of fixed points and plays an essential role in the asymptotic dynamics. \\
~\newline
\noindent A first remark is that $\psi_a$ retains much of the symplectic structure of the classical system. More precisely, it is conformally exact symplectic:
\[
\psi_a^*\lambda-a^2\lambda=dS,
\qquad
\psi_a^*\omega_0=a^2\omega_0\, ,
\]
where $\omega_0$ is the standard area form, $\lambda$ is a primitive of $\omega_0$, and $S$ is a generating function for the outer-billiard dynamics. The factor $a^2$ reflects the contraction of tangent segments by $a$. \\
~\newline
Recall that a map $F$ of a symplectic manifold is called conformally symplectic if $F^*\omega=c\,\omega$ for some constant $c>0$. Thus, the present model provides a particularly simple geometric example of a conformally symplectic system, with conformal factor $a^2$. The basic geometric, symplectic, and variational properties of $\psi_a$, together with the construction of a compact trapping region and of the global and Birkhoff attractors, denoted respectively by $B_0(\psi_a)$ and $B(\psi_a)$, are developed in Section~\ref{prima sezione}. \\
~\newline
Our first results, proved in Section \ref{sezione 1}, concern the dynamics near the boundary and the effect of the strength of the dissipation. For every strongly convex table and every $a\in(0,1)$, the boundary attracts a full neighborhood $V(\Omega, a)$; in particular, this neighborhood contains no nontrivial periodic orbit (Theorem~\ref{primo}). If the dissipation is sufficiently strong, every orbit eventually enters such a neighborhood. Consequently, for $a>0$ sufficiently small, 
\[B_0(\psi_a)=B(\psi_a)=\partial\Omega\, ,
\]
and $\psi_a$ has no periodic points in the exterior of the table (Theorem~\ref{secondo}). \\
~\newline
Sections~\ref{sec:periodicpoints} and~\ref{sec:nondegeneracy} investigate what happens away from this strongly dissipative regime. For circles, and hence for ellipses by affine equivariance, $\psi_a$ has no nontrivial periodic point for any $a\in(0,1)$, and its global attractor is the boundary (Proposition~\ref{prop:case_unit_disk}). This phenomenon holds uniformaly for tables close to the disk: for every $a_*<1$, there exists a $C^2$-neighborhood of the disk such that, for every table in this neighborhood and every $a\in(0,a_*]$, all forward orbits converge exponentially to the boundary (Proposition~\ref{prop:non_existence_per_orbits}).
~\newline
\noindent 
On the other hand, dissipation does not eliminate periodic dynamics for general smooth tables. Using support functions, we construct rotationally symmetric strongly convex domains possessing nontrivial periodic orbits (Proposition~\ref{prop:outer_rot_symmetry}), and show that some of these orbits can be locally attracting (Proposition~\ref{prop:local_attractor}). Thus, the absence of periodic dynamics for ellipses is a genuinely rigid phenomenon rather than a general consequence of dissipation. \\
~\newline
This motivates the study, carried out in Section~\ref{sec:nondegeneracy}, of the persistence of periodic points under weak dissipation. We prove that the natural variational notion of nondegeneracy is equivalent to the dynamical condition that $1$ is not an eigenvalue of the derivative of the return map (Theorem~\ref{thm:main0}). As a consequence, every nondegenerate periodic orbit of the conservative outer billiard persists for weak dissipation, {\it i.e.}, $a<1$ sufficiently close to $1$ (Corollary~\ref{cor:persistence_dynamical}). In particular, if the conservative outer billiard possesses a nondegenerate periodic point, then
\[
B(\psi_a)\subsetneq B_0(\psi_a)
\]
for every $a<1$ sufficiently close to $1$ (Proposition~\ref{prop:nondegenerate_attractors}). These results lead to rigidity and genericity conjectures relating periodic-orbit degeneracy, the coincidence of the two attractors, and ellipses; see Section~\ref{BC}. They are also naturally connected with Bialy's rigidity theorem \cite{Bialy2024}, according to which ellipses are the only totally integrable strongly convex outer billiard tables. \\ 
~\newline
\noindent
\textbf{Periodically varying conformal ratios.} A second model, studied in Section~\ref{sec:diffconformalratios}, allows a finite sequence of positive conformal factors $a_1,\ldots,a_q$, repeated periodically along the orbit. We consider the composition
\[
\psi_{a_1,\ldots,a_q}
:=
\psi_{a_q}\circ\psi_{a_{q-1}}\circ\cdots\circ\psi_{a_1}\, .
\]
The factors can be either contracting or expanding. Fixed points of this composition correspond to circumscribed $q$-gons whose sides are divided by their tangency points in the prescribed ratios
\[
1:a_1,\ldots,1:a_q\, .
\]
More generally, periodic points of the composition correspond to circumscribed polygons for which this ordered block of ratios is repeated periodically. We impose the product condition
\begin{equation}\label{eq:intro-product}
\prod_{i=1}^q a_i=1\, .
\end{equation}
Under this assumption, the composition is exact symplectic. Using a periodic Poincar\'e--Birkhoff argument, we prove that, for every admissible rotation number $p/q$, there exist at least two geometrically distinct $(q,p)$-gons with the prescribed ratios (Theorem~\ref{thm:2fix}). We also give a variational argument for this result. \\
These questions naturally lead us to introduce the ``conformal spectrum'' $S(\Omega)$, which records the tuples of conformal factors realized by circumscribed polygons, together with its diagonal counterpart associated with a single constant factor. For ellipses, the conformal spectrum consists exactly of the tuples satisfying \eqref{eq:intro-product}. In the triangular case, a theorem of H.~Poritsky gives a converse: if every realizable triple $(a,b,c)$ satisfies $abc=1$, then the table is an ellipse
(Theorem~\ref{thm:Por}). Thus ellipses are characterized by their triangular conformal spectrum. \\
~\newline
\noindent
\textbf{Position-dependent conformal factor.}  In Section~\ref{sec:penultima} we consider another variation of the model. The table is the unit circle and the conformal factor is a positive smooth function $f$ of the tangency point; in particular, $f$ is not required to be everywhere smaller than $1$. By affine equivariance, the same construction can be
transported to ellipses. If $x$ and $y$ denote the two tangency points associated with an exterior point, the resulting map
$\psi_f$ preserves the singular area form
\[
\eta=\frac{dx\wedge dy}{\sin(y-x)}
\]
(Theorem~\ref{thm:area}). This provides a natural conservative structure even though the amount of contraction or expansion varies along the orbit.  We then study periodic and variational aspects of this dynamics. As a first analogue of the Ivrii phenomenon, we prove that the set of $3$-periodic points has empty interior
(Theorem~\ref{thm:Ivr}). Under the zero-average condition
\[
\int_0^{2\pi}\log f(x)\,dx=0\, ,
\]
the map admits an explicit generating function and becomes an exact symplectic monotone twist map (Theorem~\ref{thm:Lagr}). Standard variational theory then provides Birkhoff minimizing orbits for every rotation number in $(0,1/2)$, and gives at least two geometrically distinct periodic orbits for each rational rotation number in that interval. \\ 
Finally, under the additional symmetry
\[
f(x)f(x+\pi)=1\, ,
\]
we analyze the dynamics at infinity. The second iterate $\psi_f^2$ is asymptotic to the time-one map of an explicit Hamiltonian flow (Theorem~\ref{HAM}). An invariant-curve argument then produces essential invariant curves arbitrarily far from the table and implies that every orbit of $\psi_f$ is bounded
(Theorem~\ref{LUCA}). \\
~\newline
\noindent
\textbf{Higher-dimensional dissipative outer billiards.} 
In Section~\ref{sect:higher-dim} we turn to the higher-dimensional symplectic setting. Outer symplectic billiards replace the tangent lines of the planar theory by the characteristic lines of a strongly convex hypersurface in $\mathbb R^{2n}$. We introduce a dissipative version by contracting the image along the characteristic direction by a factor $a\in(0,1)$. A first important difference from the planar case is that, for $a\neq1$, the resulting map is no longer conformally symplectic. Nevertheless, the main dissipative phenomena of Section~\ref{sezione 1} persist. For every $a\in(0,1)$, points sufficiently close to the table converge to its boundary (Theorem~\ref{thm:attractor}), while for sufficiently strong dissipation there are no periodic orbits in the exterior (Theorem~\ref{thm:secondo-higher}). The higher-dimensional analogue of the existence theory for periodically varying conformal factors appears substantially subtler, since neither the planar conformal-symplectic argument nor the annular winding-number argument is available in dimensions greater than two. \\
~\newline
\noindent {\bf {Acknowledgments.}} ACC was supported by the Simons Foundation International through grant SFI-MPS-T-Institutes-00011977 JS. She wishes to thank the University of Padova for its hospitality. CF and AS acknowledge the support of the Department of Excellence grant MatMod@TOV (2023--27), awarded to the Department of Mathematics of the University of Rome Tor Vergata.  This article was completed while AS was a Member of the Institute for Advanced Study in Princeton; he thanks the Institute and the anonymous donor, whose support made his membership in the 2026--27 academic year possible. AS is a member of the INdAM research group GNAMPA. AS and OB are members of the UMI group DinAmicI. ST was supported by NSF grant DMS-2404535 and Simons Foundation grant MPS-TSM-00007747. He is grateful to the University of Rome Tor Vergata for its hospitality. \\
We thank Patrice Le Calvez for a useful consultation. \\

\noindent{\bf {AI use disclosure.}} The authors used AI-assisted tools to proofread the manuscript and to help prepare some figures. All mathematical results, arguments, and proofs are entirely the work of the authors, without the use of AI.

\section{Preliminaries} \label{prima sezione}
\begin{figure}  [ht]
    \centering
    \includegraphics[width=0.4\linewidth]{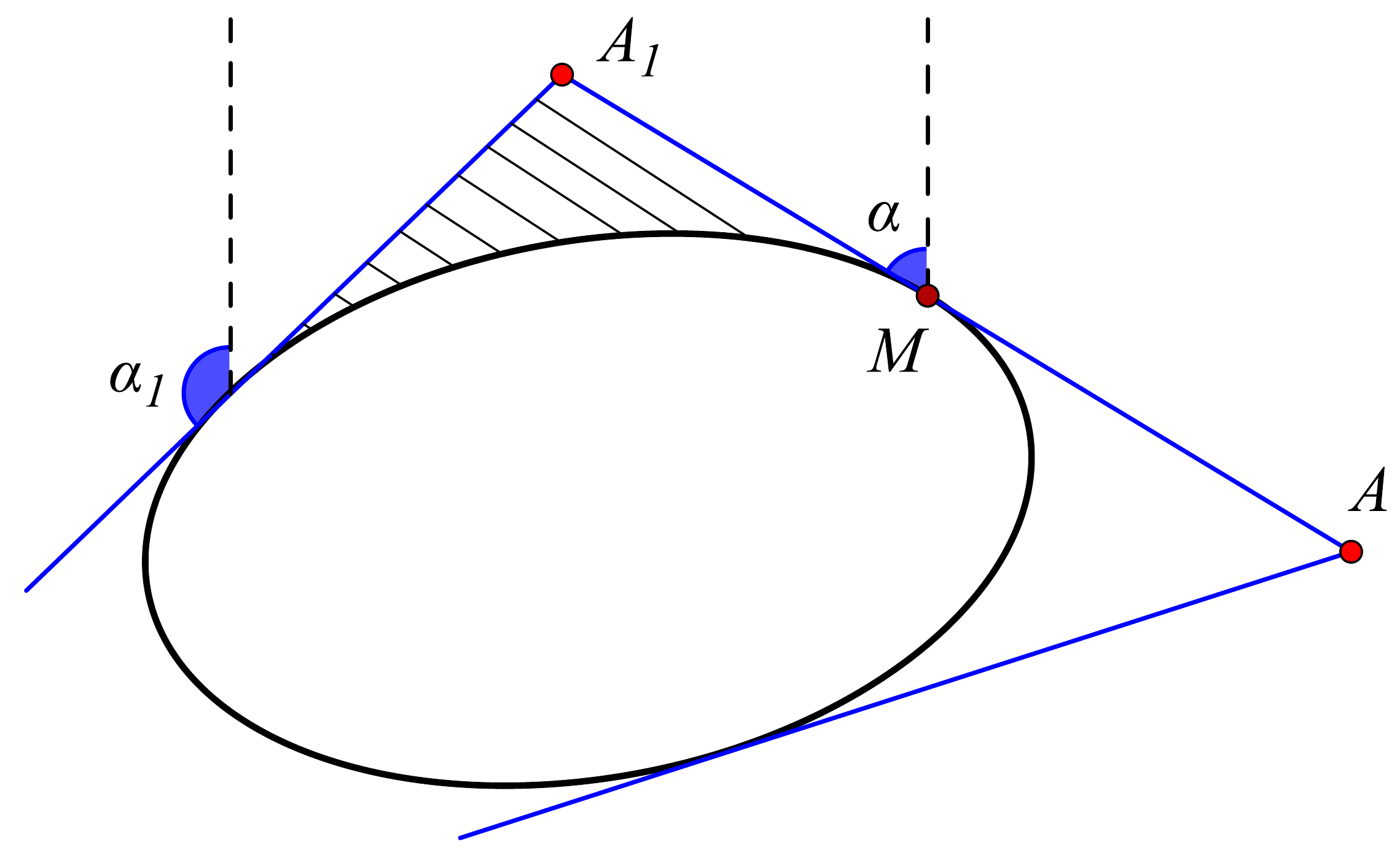}
    \caption{The dynamics of $\psi_a$ and the function $S(\alpha,\alpha_1)$ (dashed area).}
    \label{prima figura}
\end{figure}

Let $\Omega \subset \mathbb{R}^2$ be a strictly convex domain with $C^k$ boundary $\partial \Omega$, $k \ge 2$. Fix $a \in (0,1)$. The dissipative outer area billiard $\psi_a$ maps the exterior of $\Omega$ to itself. Given a point $A$ outside $\Omega$, there are two tangent lines to $\partial \Omega$ passing through $A$. Choose the right one from the viewpoint of $A$ and denote by $M$ the corresponding tangency point. Then 
\[
\psi_a(A) = A_1\, ,
\]
where \(A_1\) lies on the same tangent line, on the side of \(M\) opposite \(A\) and satisfies
\[
|A_1 M| = a\, |A M|\, ,
\]
see Figure \ref{prima figura} (and also Figure \ref{fig:dissipative_outer_billiard}). Clearly, $\psi_a$ is homotopic to the identity and coincides with the standard outer  (or dual) billiard map for $a = 1$. 
~\newline
\noindent The phase space $\mathcal{A}$, where $\psi_a$ acts, is the exterior of $\partial \Omega$ and can be identified with a semi-infinite cylinder. Let us orient $\partial \Omega$ in the counterclockwise direction and parameterize it by the angle $\alpha \in \mathbb{S} := \mathbb{R}/(2\pi \mathbb{Z})$ made by the tangent with the fixed vertical direction $(0, 1)$. Then a point $A$ outside $\Omega$ is uniquely identified by two coordinates: $(\alpha, r)$, where $r$ represents the length of the tangent segment from $A$ to $M$; therefore,  $\mathcal{A} = \mathbb{S} \times (0,+\infty)$ and 
$$\mathcal{A} \ni (\alpha,r) \mapsto \psi_a(\alpha,r) = (\alpha_1,r_1) \in \mathcal{A}\, .$$
Let $S(\alpha, \alpha_1)$ be the area of the curvilinear triangle bounded by the tangent lines from $A_1$ to $\partial \Omega$ and the arc of $\partial \Omega$ from $\alpha$ to $\alpha_1$ (see the shaded region in Figure \ref{prima figura}). A direct computation shows that
\begin{equation} \label{partial}
\partial_1 S(\alpha,\alpha_1) = -a^2\frac{r^2}{2}, \qquad  \partial_2 S(\alpha,\alpha_1) = \frac{r_1^2}{2}  
\end{equation}
or, equivalently
\begin{equation} \label{CES}
\psi_a^*\left(\frac{r^2}{2} d\alpha\right) - a^2 \frac{r^2}{2} d\alpha = dS\,.
\end{equation}
Let now $\omega_0 := dx \wedge dy = r dr \wedge d\alpha$ be the standard area form in the plane. If $\lambda = \frac{r^2}{2}d\alpha$ then $d\lambda = \omega_0$ and it follows from (\ref{CES}) that $\psi_a$ is \textit{conformally symplectic} with conformal ratio $a^2 \in (0,1)$:
$$\psi_a^* \omega_0 = a^2 \omega_0\, .$$
Moreover, it is {\it exact}, namely:
$$\psi_a^* \lambda - a^2 \lambda = dS\,. $$

\begin{remark}
On a symplectic manifold a flow or map is called {\it conformally symplectic} if it transforms the symplectic form by a constant multiplicative factor. This property suitably captures systems with friction or dissipation proportional to the momentum with a constant coefficient, and many interesting physical examples can be described and investigated within this framework.  We refer to some recent works in this direction~\cite{AllaisArnaud, ArnaudFejoz, CCD, CCD2, MS} and references therein.
One can naturally consider a more general geometric setting. A \emph{locally conformal symplectic structure} on a manifold is a genuine generalization of a symplectic structure. On each chart, a locally conformal symplectic manifold is equivalent to a symplectic manifold, but the (local) symplectic structure is only well-defined up to scaling by a constant. The monodromy of this local structure around curves can induce nontrivial rescalings. This notion was first introduced by Vaisman~\cite{Vaisman, Vaisman2} and also appeared in the work of Guedira and Lichnerowicz~\cite{GL}. It was later studied by Banyaga~\cite{Banyaga} and has attracted growing interest in recent years (see, for example,~\cite{CM}).
\end{remark}

\begin{remark}
Clearly, the definition of $\psi_a$ can be extended to every $a\in\mathbb R_+$. In particular, $0<a<1$ corresponds to the \emph{dissipative} (or \textit{area-contracting}) case, whereas  $a>1$ corresponds to the \emph{area-expanding} case. If $\psi_a^{\rm right}$ and $\psi_a^{\rm left}$ denote the maps obtained from the two possible choices of orientation, then
\[
(\psi_a^{\rm right})^{-1}=\psi_{1/a}^{\rm left},
\qquad
(\psi_a^{\rm left})^{-1}=\psi_{1/a}^{\rm right}\, .
\]
Hence the expanding case $a>1$ is reduced to the dissipative case $0<a<1$ by reversing the dynamics and replacing $a$ with $1/a$. For this reason, we restrict our analysis to the dissipative case.
\end{remark}

\noindent Supposing that $\Omega \subset \mathbb{R}^2$ is strongly convex, let $\mathbb{S} \ni \alpha \mapsto \gamma(\alpha) \in \partial \Omega$ be the parametrization of $\partial \Omega$ by the direction $\alpha$ of its tangent w.r.t. the vertical direction $(0,1)$. 
Fixed an origin $O \in \text{int}({\Omega})$ and set
$$\mathbf{e}_\alpha := (-\sin \alpha, \cos \alpha)\,.$$
By the strict convexity of $\Omega$, for every $\alpha$ there exists a unique point $M(\alpha) = \gamma(\alpha) \in \partial\Omega$ such that $\gamma'(\alpha)=\|\gamma'(\alpha)\|\mathbf{e}_\alpha$. Let $h \colon \mathbb{S}\to\mathbb{R}_+$ be the support function, defined as the distance of the origin from the affine line $\gamma(\alpha)+\mathbb{R}\gamma'(\alpha)$. 
\begin{figure}  [ht]
    \centering
    \includegraphics[width=0.45\linewidth]{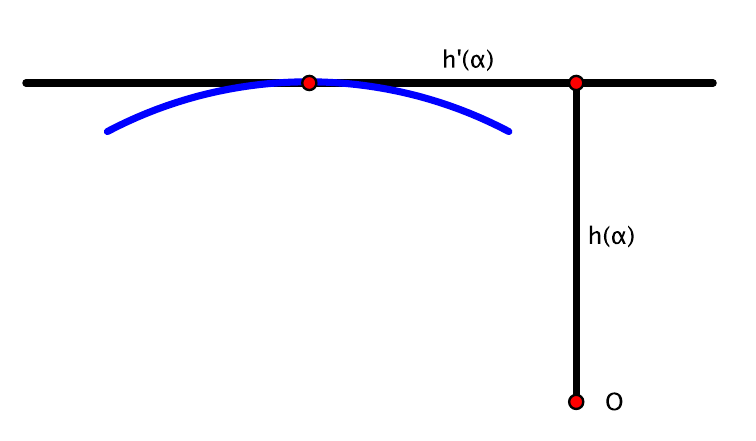}
    \caption{Parametrization of $\partial \Omega$ by the support function $h(\alpha)$.}
    \label{fig-sup}
\end{figure} 
Then we have
\begin{eqnarray}\label{diff1}
\begin{cases}
\gamma(\alpha) &= h'(\alpha)\mathbf{e}_\alpha - h(\alpha) \mathbf{e}_{\alpha + \pi/2}, \\
\gamma'(\alpha) &= (h(\alpha)+h''(\alpha))\mathbf{e}_\alpha\, .
\end{cases}
\end{eqnarray}
We refer to Figure \ref{fig-sup}. We recall that the radius of the osculating circle at $\gamma(\alpha)$ is 
$$\rho(\alpha) = h(\alpha) + h''(\alpha)\, ,$$ 
see for example \cite[Formula $2.9$]{Flan68}. \\
~\newline
\noindent The next proposition summarizes the main properties of a dissipative outer billiard map.
\begin{proposition} \label{first pro}
$(i)$ The map $\psi_a$ is $C^{k-1}$ and  extends continuously to $\textnormal{cl}(\mathcal{A})$ with $\psi_a(\alpha, 0) = (\alpha, 0)$ for every $\alpha \in \mathbb{S}$. \\
$(ii)$ For $(\alpha,r) \in \mathcal{A}$, the partial derivatives of $\psi_a$ are given by
\begin{equation*} 
\begin{split}
\frac{\partial \alpha_1}{\partial \alpha} &= \frac{\rho(\alpha) \sin(\alpha_1 - \alpha)  - a r \cos(\alpha_1 - \alpha)}{r_1} \\
\frac{\partial \alpha_1}{\partial r} &= \frac{a \sin(\alpha_1 - \alpha)}{r_1} \\
\frac{\partial r_1}{\partial \alpha} &= \frac{(\rho(\alpha) \rho(\alpha_1) - a r r_1) \sin (\alpha_1 - \alpha) - (r_1 \rho(\alpha) + a r \rho(\alpha_1))\cos(\alpha_1 - \alpha) }{r_1} \\
\frac{\partial r_1}{\partial r} &=  a \frac{\rho(\alpha_1) \sin (\alpha_1 - \alpha) -r_1 \cos(\alpha_1 - \alpha)}{r_1}\, ,
\end{split}
\end{equation*}
where $\rho(\alpha), \rho(\alpha_1)$ are the radii of curvature at points $M, M_1$ respectively. Moreover, the Jacobian determinant of $\psi_a$ is
\[
\det D\psi_a = \frac{\partial(\alpha_1, r_1)}{\partial(\alpha, r)} = a^2 \frac{r}{r_1}\, .
\]
$(iii)$ Let $(\alpha_i,r_i)_{i \in \mathbb{Z}}$ be an orbit of $\psi_a$, \(D:=\operatorname{diam}(\Omega)\) and $R = R(\Omega,a) := \frac{2D}{1-a} > 0$. Then, for every $i \in \mathbb{Z}$, 
\begin{equation} \label{contraction}
\begin{cases}
r_i \le R \Rightarrow r_{i+1} < R \\
r_{i} > R \Rightarrow r_{i+1} < r_i
\end{cases}
\end{equation}
As a consequence,
$$
\psi_a(\mathbb{S} \times [0,R]) \subset \mathbb{S} \times [0,R)
$$
and the map $\psi_a$ does not admit orbits escaping to infinity in forward time ({\it i.e.}, every orbit is bounded). \\ 
$(iv)$ The map $\psi_a$ is equivariant under orientation-preserving affine transformations. \\  
$(v)$ Define the (formal) action functional as
$$\mathcal{H}: \{\alpha_i\}_{i \in \mathbb{Z}} \mapsto \sum_{i \in \mathbb{Z}} \frac{S(\alpha_i,\alpha_{i+1})}{a^{2i}}\, .$$
A bi-infinite sequence $\{(\alpha_i,r_i)\}_{i \in \mathbb{Z}}$ is an orbit of $\psi_a$ if and only if the bi-infinite sequence $\{\alpha_i\}_{i \in \mathbb{Z}}$ is stationary for $\mathcal{H}$. 
\end{proposition}
\begin{proof} 
We start by proving $(ii)$.  
Recall that \(M(\alpha) = \gamma(\alpha)\) is the point where the line through $A$, with coordinates $(\alpha,r)$, and $A_1$, with coordinates $(\alpha_1,r_1)$, is tangent to $\partial \Omega$. 
Then:
\begin{equation}\label{eq:deriv}
\gamma'(\alpha) = \rho(\alpha)\,\mathbf{t}(\alpha), \qquad
\mathbf{t}'(\alpha) = -\mathbf{n}(\alpha)\, ,
\end{equation}
where $\mathbf{t}(\alpha) = \mathbf{e}_\alpha$ and $\mathbf{n}(\alpha) = \mathbf{e}_{\alpha - \pi/2}$. 
\noindent The point \(A\) lies on the tangent line to \(\partial \Omega\) at \(M\) and we have
\[
A = M(\alpha) - r \mathbf{t}(\alpha), \qquad r > 0\, . 
\]
The image point \(A_1\) lies on the same tangent line with distance from $M$ scaled by \(a\):
\[
A_1 = M(\alpha) + a r \mathbf{t}(\alpha)\, . 
\]
Moreover, \(A_1\) can also be expressed in terms of the opposite tangency point \(M(\alpha_1) = \gamma(\alpha_1)\):
\[
A_1 = M(\alpha_1) - r_1 \mathbf{t}(\alpha_1), \qquad r_1 > 0\, . 
\]
Equating the above equations, we conclude:
\begin{equation}
M(\alpha) + a r\mathbf{t}(\alpha) = M(\alpha_1) - r_1 \mathbf{t}(\alpha_1)\, . \label{eq:reflection}
\end{equation}
To ease notation, in the following we denote: 
$$\rho:=\rho(\alpha), \qquad \rho_1:=\rho(\alpha_1), \qquad \Delta := \alpha_1-\alpha\, .$$
Differentiating \eqref{eq:reflection} with respect to $\alpha$ and using \eqref{eq:deriv}, we obtain:
\[
e^{- i \Delta} \left( i \rho - ar \right) = r_1 \frac{\partial \alpha_1}{\partial \alpha} + i \left( \rho_1 \frac{\partial \alpha_1}{\partial \alpha} - \frac{\partial r_1}{\partial \alpha}\right)\, .
\]
Equating real and imaginary parts, we obtain $\frac{\partial \alpha_1}{\partial \alpha}$ and $\frac{\partial r_1}{\partial \alpha}$. \\
Similarly, differentiating \eqref{eq:reflection} with respect to $r$ and using \eqref{eq:deriv}, we obtain:
\[
i a e^{- i \Delta} =  r_1 \frac{\partial \alpha_1}{\partial r} + i \left( \rho_1 \frac{\partial \alpha_1}{\partial r} - \frac{\partial r_1}{\partial r}\right).
\]
Equating real and imaginary parts, we obtain $\frac{\partial \alpha_1}{\partial r}$ and $\frac{\partial r_1}{\partial r}$. \\
Finally, let us now compute the Jacobian determinant, using the above expressions:
\begin{eqnarray*}
\det D\psi_a &=& \frac{\partial \alpha_1}{\partial \alpha} \frac{\partial r_1}{\partial r} - \frac{\partial \alpha_1}{\partial r} \frac{\partial r_1}{\partial \alpha}\\
&=& \frac{a}{r_1^2} \left[ (\rho \sin\Delta - a r \cos\Delta)(\rho_1 \sin\Delta - r_1 \cos\Delta)
- (\rho \rho_1 - a r r_1)\sin^2\Delta \right. \\
&& \quad\; \left. + (a r \rho_1 + r_1 \rho)\sin \Delta \cos\Delta \right]\\
&=& \frac{a}{r_1^2} (ar_1 r) \; = a^2 \frac{r}{r_1}\, .
\end{eqnarray*}
For $(i)$, we observe that the $C^{k-1}$ regularity of $\psi_a$ in $\mathcal A$ follows from the Implicit Function Theorem applied to (\ref{eq:reflection}). Moreover, if $(\alpha_n,r_n)\to(\alpha,0)$ and
$\psi_a(\alpha_n,r_n)=(\alpha_{1,n},r_{1,n})$, any accumulation point
$(\beta,s)$ of $(\alpha_{1,n},r_{1,n})$ satisfies
\[
\gamma(\alpha)=\gamma(\beta)-s \mathbf t(\beta)\, .
\]
By strict convexity, a tangent line meets $\partial\Omega$ only at its
point of tangency; hence $\beta=\alpha$ and $s=0$. Therefore $(\alpha_1,r_1)\to(\alpha,0)$ as $r\to0$, which gives the continuous extension $\psi_a(\alpha,0)=(\alpha,0)$. \\
~\newline
\noindent We proceed to prove $(iii)$. From
\[
M_i+a r_i t(\alpha_i)
=M_{i+1}-r_{i+1}t(\alpha_{i+1})\, ,
\]
and the fact that the tangent vectors have unit length, we obtain
\[
r_{i+1}\le |M_{i+1}-M_i|+a r_i
\le D+a r_i\, .
\]
Iterating this inequality gives
\[
r_n\le a^n r_0+\frac{D(1-a^n)}{1-a}\, .
\]
Choose $R = R(\Omega,a) := \frac{2D}{1-a}$. If \(r_i\le R\), then
\[
r_{i+1}\le D+aR=R-D<R,
\]
whereas, if \(r_i>R\), then \(r_{i+1}\le D+a r_i<r_i\). Thus
\[
\psi_a\bigl(\mathbb S\times[0,R]\bigr)
\subset \mathbb S\times[0,R).
\]
Moreover, the iterated estimate shows that every forward orbit enters this trapping region after finitely many iterates. The entry time can be chosen uniformly when the initial points range over a bounded subset of the phase cylinder. In particular, no forward orbit escapes to infinity. The same conclusions hold for every \(R>2D/(1-a)\). \\
~\newline In order to justify $(iv)$, it is sufficient to recall that orientation-preserving affine transformations preserve tangent directions, orientation and the ratios of collinear segments. \\
~\newline
\noindent We finally prove $(v)$. A bi-infinite sequence $\{\alpha_i\}_{i \in \mathbb{Z}}$ is stationary for $\mathcal{H}$ if and only if
\begin{equation} \label{critical}
\frac{\partial_1 S (\alpha_i,\alpha_{i+1})}{a^{2i}} + \frac{\partial_2 S (\alpha_{i-1},\alpha_{i})}{a^{2(i-1)}} = 0, \qquad \forall i \in \mathbb{Z}\, .
\end{equation}
We can then characterize the orbits of $\psi_a$ in terms of stationary sequences. Indeed, equality (\ref{partial}) means that, for every $\alpha_i, \alpha_{i+1}$, 
$$
\frac{r_i^2}{2} = -\frac{\partial_1 S(\alpha_i,\alpha_{i+1})}{a^2}, \qquad \frac{r_{i+1}^2}{2} = \partial_2 S(\alpha_i,\alpha_{i+1}).
$$
As a consequence, $\{(\alpha_i,r_i)\}_{i \in \mathbb{Z}}$ is an orbit of $\psi_a$ if and only if the following identity holds for every $i \in \mathbb{Z}$
$$-\frac{\partial_1 S(\alpha_i,\alpha_{i+1})}{a^2} = \frac{r_i^2}{2} = \partial_2 S(\alpha_{i-1},\alpha_{i})\, ,$$
which is exactly (\ref{critical}).
\end{proof}

\noindent As a consequence of (\ref{contraction}), we can introduce the next definition.
\begin{definition} \label{global attractor} The global attractor of $\psi_a$ is the set
\begin{equation}
\label{eq:global_attractor_coco}
B_0 = B_0(\psi_a) := \bigcap_{n \ge 0} \psi_a^n(\mathbb{S} \times [0,R])\, .
\end{equation}
\end{definition}
\noindent We stress that the set $B_0$ does not depend on the choice of $R\geq R(\Omega,a)$. Indeed, if
$R_2>R_1\geq R(\Omega,a)$, there exists $N\geq1$ such that $\psi_a^N\bigl(\mathbb S\times[0,R_2]\bigr)
\subset \mathbb S\times[0,R_1]$. \\
Since $\psi_a$ is a homeomorphism of $\mathbb{S} \times [0,R]$ into its image and the sets $\psi_a^n(\mathbb{S} \times [0,R])$ are nested, compact, and connected, it follows that $B_0$ is a non-empty, compact, connected, $\psi_a$-invariant set. Moreover,
$B_0$ is not null-homotopic, since it contains $\mathbb{S} \times \{0\}$, corresponding to the boundary $\partial \Omega$, where the dynamics is the identity.  
The distinguished role of $\mathbb S\times\{0\}$ inside $B_0$ is further emphasized by the next result.
\begin{proposition} \label{S per zero minimale}
Let $K\subset \mathbb S\times[0,R]$ be a compact, connected,
$\psi_a$-invariant, not null-homotopic set. Then
\[
\mathbb S\times\{0\}\subset K\, .
\]
\end{proposition}

\begin{proof}
Suppose, by contradiction, that there exists $p\in\mathbb S\times\{0\}\setminus K$. Since $K$ is an essential continuum\footnote{i.e. a compact, connected set separating \(\mathbb S\times\{0\}\) from infinity.}, the
connected component $U$ of the complement of $K$ containing $p$ is bounded. Since $\psi_a$ is a homeomorphism of the semi-infinite
cylinder, $\psi_a(K)=K$, and $p$ is fixed, we have $\psi_a(U)=U$. On the other hand, since $\psi_a^*\omega_0=a^2\omega_0$,
\[
\operatorname{Area}(U)
=
\operatorname{Area}(\psi_a(U))
=
a^2\operatorname{Area}(U)\, .
\]
As $0<a<1$, this implies $\operatorname{Area}(U)=0$, contradicting the fact that $U$ is a nonempty relatively open set. Hence $\mathbb S\times\{0\}\subset K$.
\end{proof}

\noindent In accordance with the terminology discussed in the next remark, we refer to $\mathbb S\times\{0\}$ as the \emph{Birkhoff attractor} of $\psi_a$ and write
\[
B=B(\psi_a)=\mathbb S\times\{0\}\, .
\]

\begin{remark}
For a systematic introduction to global attractors and their relationship to Lyapunov functions, we refer to Conley's seminal monograph \cite{conley1978isolated}. For a detailed study of the topological and dynamical properties of Birkhoff attractors, we refer to \cite{Charpentier1934}, \cite{LeCalvez1988} and \cite[Chapter 6]{LeCalvez1990}. \\
Let us finally clarify the terminology used here. In the standard setting considered for Birkhoff attractors, one deals with a
conformally exact symplectic diffeomorphism of $\mathbb{S} \times \mathbb{R}$ such that
\[
\psi\bigl(\mathbb S\times[-R,R]\bigr)
\subset
\mathbb S\times(-R,R)\, ,
\]
for some $R > 0$. In this case, the Birkhoff attractor can be characterized as the minimal, with respect to inclusion, compact, connected, $\psi$-invariant subset of $\mathbb{S} \times [-R,R]$ which separates the annulus (see the characterization in \cite[Proposition~6.1(i)]{LeCalvez1990}). \\
Our situation is slightly different. The phase space is a semi-infinite cylinder,
\[
\psi_a\bigl(\mathbb S\times[0,R]\bigr)
\subset
\mathbb S\times[0,R)\, ,
\]
and the usual separation property is no longer satisfied. However, we still use the expression Birkhoff attractor for $\psi_a$ since, by Proposition \ref{S per zero minimale}, $\mathbb S\times\{0\}$ is the minimal compact, connected, $\psi_a$-invariant, not null-homotopic subset of $\mathbb S\times[0,R]$.
\end{remark}

\section{Properties of $\psi_a$ and $B(\psi_a)$} \label{sezione 1}

For a strongly convex domain $\Omega \subset \mathbb{R}^2$, in this section we study the main dynamical properties of the dissipative outer billiard map $\psi_a$ and its corresponding attractors, both in terms of $\Omega$ and the strength of the dissipation $a \in (0,1)$. In particular, we prove the following two results.

\begin{theorem} \label{primo}
For every strongly convex domain $\Omega$ with support function \(h\in C^3(\mathbb S)\), and every $a \in (0,1)$, there exists a neighborhood $V = V(\Omega,a)$ of $\Omega$ such that:
\begin{itemize}
\item[$(i)$] $\psi_a$ has no periodic orbits in $V \setminus \partial \Omega$.
\item[$(ii)$] The $\omega$-limit of $V$ is $\partial \Omega$, that is $\omega(V, \psi_a) = \partial \Omega$.
\end{itemize}
\end{theorem}

\begin{theorem} \label{secondo}
For every strongly convex domain $\Omega$ with support function \(h\in C^3(\mathbb S)\), there exists $\tilde{a} = \tilde{a}(\Omega) \in (0,1)$ such that, if $a \in (0,\tilde{a})$, then:
\begin{itemize}
\item[$(i)$] $\psi_a$ has no periodic orbits in $\mathcal{A} = \mathbb{S} \times (0,+\infty)$.
\item[$(ii)$] The Birkhoff and the global attractors coincide: $ B(\psi_a) = B_0(\psi_a) = \mathbb{S} \times \{0\}$.
\end{itemize}
\end{theorem}

\begin{remark}
Before proceeding, we comment on the relations between the regularity of the boundary and the regularity of the parametrization we make use of. $(a)$ Clearly, when we use as parameter the tangency angle $\alpha$, if $h\in C^k$ then $\gamma$ is $C^{k-1}$, since 
$$
\gamma(\alpha) = h'(\alpha)\mathbf{e}_\alpha - h(\alpha) \mathbf{e}_{\alpha + \pi/2}\, . 
$$
$(b)$ Otherwise, when we use the arc length $s$, $\gamma$ improves to $C^k$, as explained below. In fact, 
$$
\gamma'(\alpha) = (h(\alpha)+h''(\alpha))\mathbf{e}_\alpha\, ,
$$
hence  the arc length element is
\[
ds = \|\gamma'(\alpha)\|\,d\alpha = (h(\alpha)+h''(\alpha))\,d\alpha\, ,
\]
where \(h+h''>0\) because of strong convexity. The arc length function is
\[
s(\alpha)=\int_0^\alpha \bigl(h(t)+h''(t)\bigr)\,dt\, ,
\]
hence \(s(\alpha)\) is a \(C^{k-1}\)-diffeomorphism, with inverse \(\alpha(s)\in C^{k-1}\). Since $\frac{d\gamma}{ds}=\textbf{e}_\alpha(s)$, we conclude that \(\gamma(s)\in C^{k}\).
\end{remark}

\color{black}

\noindent In what follows, we describe the phase space
$\mathcal{A}=\mathbb{S}\times(0,+\infty)$ by using the coordinates
$(\alpha,r)$ introduced in Section~\ref{prima sezione}, via the
bijection
\begin{equation}\label{bijection}
\varphi(\alpha,r):=\gamma(\alpha)-r\mathbf{e}_{\alpha}\, .
\end{equation}
Moreover, we denote by $\psi=\psi_1$ the standard outer area billiard
map. Theorems~\ref{primo} and~\ref{secondo} are consequences of the
next result.

\begin{proposition}\label{sviluppo T}
Let $\Omega$ be strongly convex, with support function
$h\in C^3(\mathbb S)$, and set
\[
\rho=h+h'',\qquad
m:=\min_{\mathbb S}\rho>0,\qquad
M:=\max_{\mathbb S}\rho,\qquad
L:=\|\rho'\|_{C^0}.
\]
In the coordinates $A=\gamma(\alpha)-r\mathbf e_\alpha$, there exist $\varepsilon>0$ and $C>0$, depending only on $\Omega$,
such that
\[
\psi(\alpha,r)
=
\left(
\alpha+\frac{2r}{\rho(\alpha)}+E_1(\alpha,r),
\,
r+E_2(\alpha,r)
\right),
\]
where
\[
|E_1(\alpha,r)|+|E_2(\alpha,r)|
\le Cr^2
\]
for every $\alpha\in\mathbb S$ and $0\le r<\varepsilon$.
\end{proposition}

\begin{proof}
Let $(\alpha_1,r_1)=\psi(\alpha_0,r_0)$ and
$\Delta:=\alpha_1-\alpha_0\in(0,\pi)$.
By construction, $\gamma(\alpha_0)+r_0\mathbf e_{\alpha_0}
=
\gamma(\alpha_1)-r_1\mathbf e_{\alpha_1}$. Since
$\gamma'(\alpha)=\rho(\alpha)\mathbf e_\alpha$, integrating between the two tangency points gives
\[
\int_0^\Delta
\rho(\alpha_0+s)\mathbf e_{\alpha_0+s}\,ds
=
r_0\mathbf e_{\alpha_0}
+
r_1\mathbf e_{\alpha_1}\, .
\]
Taking exterior products with the two endpoint tangent directions,
we obtain
\[
r_0\sin\Delta
=
\int_0^\Delta
\rho(\alpha_0+s)\sin(\Delta-s)\,ds
\qquad
\text{and} \qquad
r_1\sin\Delta
=
\int_0^\Delta
\rho(\alpha_0+s)\sin s\,ds\, .
\]
The first identity implies
\[
r_0
\ge
m\,\frac{1-\cos\Delta}{\sin\Delta}
=
m\tan\frac{\Delta}{2}
\ge
\frac m2\Delta \Rightarrow
\Delta\le\frac{2}{m}r_0\, .
\]
Thus $\Delta\to0$ uniformly in $\alpha_0$ as $r_0\to0$. Using $|\rho(\alpha_0+s)-\rho(\alpha_0)|\le Ls$, we obtain
\[
\left|
r_0-\rho(\alpha_0)\tan\frac{\Delta}{2}
\right|
\le
\frac L{\sin\Delta}
\int_0^\Delta s\sin(\Delta-s)\,ds
=
L\frac{\Delta-\sin\Delta}{\sin\Delta}
=
O(\Delta^2)\, .
\]
Similarly,
\[
\left|
r_1-\rho(\alpha_1)\tan\frac{\Delta}{2}
\right|
=
O(\Delta^2).
\]
Since $\tan\frac{\Delta}{2}
=
\frac{\Delta}{2}+O(\Delta^3)$,
the first estimate gives
\[
r_0
=
\frac{\rho(\alpha_0)}{2}\Delta
+
O(\Delta^2)\, .
\]
Since $\rho(\alpha_0)\ge m>0$ and $\Delta=O(r_0)$, it follows that
$\Delta
=
\frac{2r_0}{\rho(\alpha_0)}
+
O(r_0^2)
$.
Therefore
\[
\alpha_1
=
\alpha_0
+
\frac{2r_0}{\rho(\alpha_0)}
+
O(r_0^2)\, .
\]
Moreover,
\[
r_1-r_0
=
\bigl(\rho(\alpha_1)-\rho(\alpha_0)\bigr)
\tan\frac{\Delta}{2}
+
O(\Delta^2)
=
O(\Delta^2)
=
O(r_0^2) \Rightarrow
r_1=r_0+O(r_0^2)\, .
\]
All estimates are uniform in $\alpha_0$.
\end{proof}
\begin{remark}
We shall repeatedly use the following immediate consequence of the
definition of the dissipative map. Since
$\psi_a(\alpha,r)=(\alpha_1,r_1)$
is characterized by
$\gamma(\alpha)+ar\mathbf e_\alpha
=
\gamma(\alpha_1)-r_1\mathbf e_{\alpha_1}
$, we have the identity
\begin{equation}\label{psi-a-psi}
\psi_a(\alpha,r)=\psi(\alpha,ar)\, .
\end{equation}
\end{remark}
\noindent We can now prove Theorems~\ref{primo} and~\ref{secondo}. In
the proofs, for the map $\psi_a$, we use the notation
\begin{equation}\label{notazione}
(\alpha_n^a,r_n^a):=\psi_a^n(\alpha_0,r_0)\, .
\end{equation}

\begin{proof}[Proof of Theorem~\ref{primo}]
$(i)$ Choose $\delta>0$ such that
$
a+\delta<1
$.
By Proposition~\ref{sviluppo T} and equality (\ref{psi-a-psi}),
\[
r_1^a
=
ar_0+E_2(\alpha_0,ar_0)\, ,
\]
where
\[
|E_2(\alpha_0,ar_0)|
\le
Ca^2r_0^2
\le
Ca r_0^2\, .
\]
Hence, if
$
r_0<
\min\left\{
\varepsilon,\frac{\delta}{aC}
\right\}
$,
then
\[
r_1^a
\le
ar_0+Ca r_0^2
\le
(a+\delta)r_0\, .
\]
By induction,
\begin{equation}\label{attraction}
r_n^a
\le
(a+\delta)r_{n-1}^a
\le
(a+\delta)^n r_0
<
r_0\, .
\end{equation}
In particular, no periodic orbit can exist in this neighborhood. \\
$(ii)$ This is a direct consequence of~\eqref{attraction}.
\end{proof}

\begin{remark}
Point $(ii)$ in Theorem~\ref{primo} shows that --differently from other dissipative billiards, see
\cite{bernardi_florio_leguil_2025} and \cite{baracco2025birkhoff} for dissipative Birkhoff billiards and
dissipative symplectic billiards, respectively-- the Birkhoff attractor
\[
B=B(\psi_a)=\mathbb S\times\{0\}
\]
is always an attractor, as defined, e.g.\ by C.~Conley in \cite{conley1978isolated}, whose basin of attraction $V=V(\Omega,a)$ depends both on the domain and on the strength of the dissipation.
\end{remark}

\begin{remark}
We point out that the quadratic estimates of
Proposition~\ref{sviluppo T} require only that
$\rho=h+h''$ is Lipschitz continuous and bounded away from zero.
Therefore, the same conclusion holds under the weaker assumption
$h\in C^{2,1}(\mathbb S)$. Moreover, Theorem~\ref{primo} remains valid for strongly convex
domains with $h\in C^2(\mathbb S)$. Indeed, the two integral
identities in the proof of Proposition~\ref{sviluppo T}, together
with the uniform continuity and positivity of $\rho$, imply
\[
\frac{r_0}
{\rho(\alpha_0)\tan(\Delta/2)}
\longrightarrow1,
\qquad
\frac{r_1}
{\rho(\alpha_1)\tan(\Delta/2)}
\longrightarrow1,
\]
uniformly as $\Delta\to0$. Since
$\rho(\alpha_1)/\rho(\alpha_0)\to1$ uniformly, it follows that
$\frac{r_1}{r_0}\longrightarrow1$ uniformly as $r_0\to0$. Using~\eqref{psi-a-psi}, we therefore obtain
$\frac{r_1^a}{ar_0}\longrightarrow1$
uniformly as $r_0\to0$. Fix $k\in(a,1)$. For sufficiently small
$r_0$,
\[
r_1^a\le kr_0\, .
\]
Iteration gives
\[
r_n^a\le k^n r_0\, .
\]
Thus a sufficiently small neighborhood of the boundary is forward
invariant; every orbit in it approaches the boundary, and no exterior
periodic orbit lies in it.
\end{remark}

\begin{remark}
The function $F(\alpha,r)=r^2$ is a strict Lyapunov function for $\psi_a$ in the neighborhood $V$
of Theorem~\ref{primo}. Indeed, by~\eqref{attraction},
\[
F\bigl(\psi_a(\alpha,r)\bigr)
=
(r_1^a)^2
\le
(a+\delta)^2r^2
<
r^2
=
F(\alpha,r)\, ,
\]
while $F=0$ on $\mathbb S\times\{0\}$.
\end{remark}

\noindent We proceed with the proof of Theorem~\ref{secondo}.

\begin{proof}[Proof of Theorem~\ref{secondo}]
$(i)$ Fix an origin $O\in\operatorname{int}(\Omega)$ and take an
arbitrary point $A_0\in\mathcal A$. Let $(A_n)_{n\in\mathbb N}$ be
its orbit under $\psi_a$. For every $n\ge0$, let $M_{n+1}$ be the tangency point used in the
iteration from $A_n$ to $A_{n+1}$, and set
\[
s_{n+1}:=|M_{n+1}A_{n+1}|\, .
\]
By definition of $\psi_a$,
\[
s_{n+1}
=
a|M_{n+1}A_n|.
\]
We refer to Figure~\ref{mia prima figura}.
\begin{figure}[ht]
    \centering
    \includegraphics[width=0.3\linewidth]{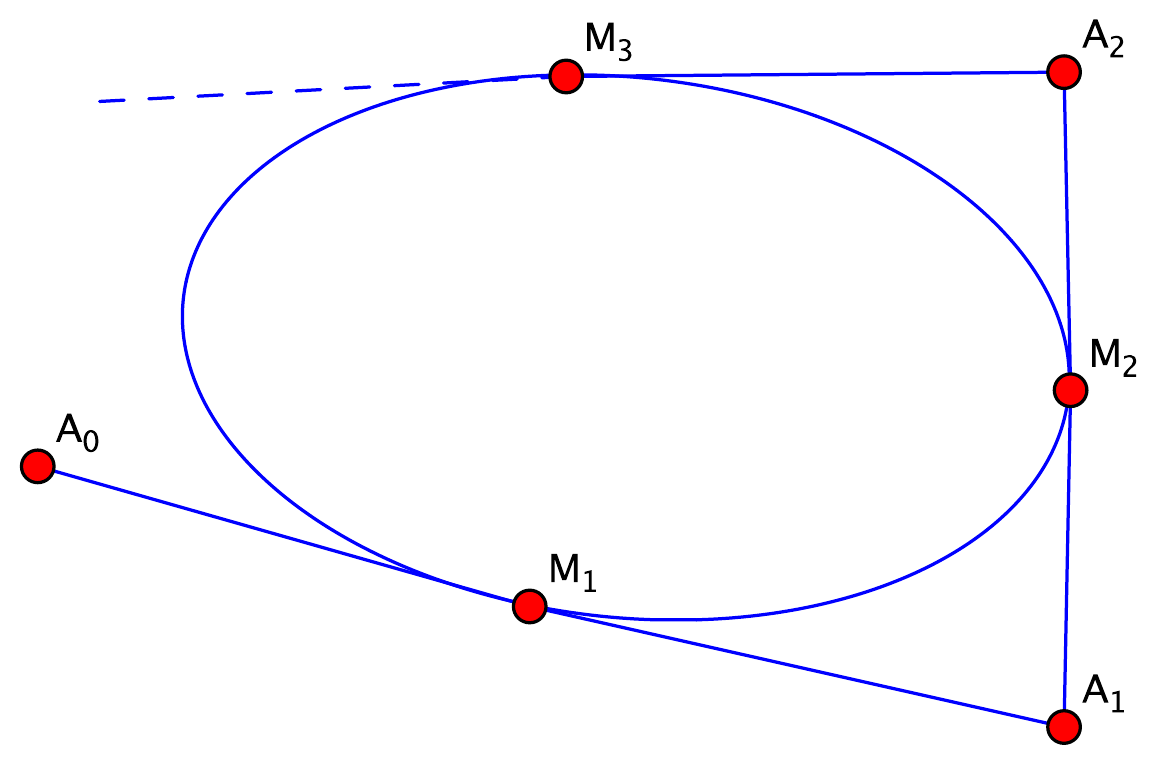}
    \caption{Notation for the proof of Theorem~\ref{secondo}.}
    \label{mia prima figura}
\end{figure}
\noindent Let $D=\operatorname{diam}(\Omega)$. To obtain the result, it is sufficient to prove that, for $a>0$
sufficiently small, every orbit eventually enters the neighborhood of
$\partial\Omega$ given by Theorem~\ref{primo}. Since
\[
OA_{n+1}
=
OM_{n+1}+M_{n+1}A_{n+1}\, ,
\]
we have
\[
|OA_{n+1}|
\le
D+s_{n+1}\, .
\]
Moreover,
\[
s_{n+1}
=
a|M_{n+1}A_n|
\le
a(D+|OA_n|)
\Rightarrow 
|OA_{n+1}|
\le
(1+a)D+a|OA_n|\, .
\]
Iterating,
\[
|OA_n|
\le
\frac{1+a}{1-a}D
+
a^n|OA_0|\, .
\]
Consequently,
\begin{equation}\label{per uniformita}
s_{n+1}
\le
\frac{2aD}{1-a}
+
a^{n+1}|OA_0|\, .
\end{equation}
\noindent Let now $V=V(\Omega,a)$ be the neighborhood given by
Theorem~\ref{primo}. Choosing $\delta=\frac{1-a}{2}$ in its proof, we may take
\[
V(\Omega,a)
=
\mathbb S\times[0,\sigma(\Omega,a)),
\qquad
\sigma(\Omega,a)
=
\min\left\{
\varepsilon,\frac{1-a}{2aC}
\right\}.
\]
For every $a\in(0,1/2)$,
\[
\sigma(\Omega,a)
\ge
\min\left\{
\varepsilon,\frac1{2C}
\right\}
=:
\sigma_*(\Omega)>0\, .
\]
Hence
\[
V'
:=
\mathbb S\times[0,\sigma_*(\Omega))
\subset V(\Omega,a)
\]
for every $a\in(0,1/2)$.
We now relate the quantity $s_n$ to the coordinate $r_n$ of
$A_n$. The point $A_n$ lies on the positive side of the tangent line
at $M_n$ at distance $s_n$ from $M_n$. If $P_n$ denotes the point on
the opposite side of $M_n$ at the same distance $s_n$, then $A_n=\psi(P_n)$. Hence Proposition~\ref{sviluppo T}, applied to $P_n$, gives
\[
r_n=s_n+O(s_n^2)
\qquad\text{as }s_n\to0\, ,
\]
uniformly in the tangency point. Therefore there exists $\eta>0$, depending only on $\Omega$, such that
\[
0<s_n<\eta
\quad\Longrightarrow\quad
r_n\le2s_n\, .
\]
\noindent Set
\[
\eta_*:=
\min\left\{
\eta,\frac{\sigma_*(\Omega)}2
\right\}.
\]
By~\eqref{per uniformita}, if $a>0$ is sufficiently small, the first
term on the right-hand side is smaller than $\eta_*/2$. Once such an
$a$ is fixed, the second term is smaller than $\eta_*/2$ for all
sufficiently large $n$. Hence
$
s_n<\eta_*
$
for all sufficiently large $n$, and therefore
$r_n\le2s_n<\sigma_*(\Omega)$.
Thus
\[
A_n\in V'\subset V(\Omega,a)
\]
for all sufficiently large $n$. Theorem~\ref{primo} then implies that
the orbit approaches $\partial\Omega$. In particular, no periodic
orbit can exist in $\mathcal A$. \\
\noindent $(ii)$ Let $\mathbb S\times[0,R]$ be the compact trapping region used
in the definition of $B_0(\psi_a)$; see
Formula~\eqref{eq:global_attractor_coco}. Since $|OA_0|$ is uniformly
bounded for $A_0\in\mathbb S\times[0,R]$, the estimates in $(i)$ show
that all points of $\mathbb S\times[0,R]$ enter $V'$ after a uniform
number of iterates. Once in $V'$, inequality~\eqref{attraction}
implies uniform convergence to $\mathbb S\times\{0\}$. Hence
\[
B_0(\psi_a)
=
\bigcap_{n\ge0}
\psi_a^n(\mathbb S\times[0,R])
\subset
\mathbb S\times\{0\}.
\]
The reverse inclusion follows from the fact that
$\mathbb S\times\{0\}$ is fixed by $\psi_a$. Therefore
\[
B_0(\psi_a)
=
\mathbb S\times\{0\}
=
B(\psi_a).
\]
\end{proof}

\section{Periodic points}\label{sec:periodicpoints}

\noindent A periodic point of $\psi_a$ is a pair $(\alpha,r)\in\mathcal A$ for which there exists an integer $q\geq 1$ satisfying
\[
\psi_a^q(\alpha,r) = (\alpha,r)\, .
\]
If $p \geq 1$ is an integer coprime with $q$, {{that is $\gcd(q,p)=1$}}, we say that a periodic point $(\alpha,r) \in \mathcal{A}$ of $\psi_a$ has rotation number $p/q$ if
\[
\tilde \psi_a^q(\alpha,r)=(\alpha+{2\pi}p,r)\, ,
\]
where $\tilde\psi_a:\mathbb R\times(0,+\infty)\to\mathbb R\times(0,+\infty)$ is the lift of $\psi_a$ to the universal cover of $\mathcal A$. For every $\psi_a$, $a \in (0,1]$, the boundary $\mathbb S\times\{0\}$ of $\mathcal{A}$ is filled with fixed points (of rotation number $0$). Moreover, the rotation interval is contained in $[0,1/2)$. Finally, it is worth noting that --directly from Definition \ref{global attractor}-- the following property holds.
\begin{proposition} 
\label{prop:gattractor_contains_porbits}
For every {{strictly convex}} domain $\Omega$ and every $a \in (0,1)$, the global attractor $B_0(\psi_a)$ contains the periodic orbits of $\psi_a$. Hence, if $\psi_a$ has periodic points  in $\mathcal{A}$, then $\mathbb{S} \times \{0\} = B(\psi_a) \subsetneq B_0(\psi_a)$.
\end{proposition}

\subsection{Circular and nearly circular domains}

\noindent We first consider the simplest case of the circle (or, by point~\((iv)\) of Proposition~\ref{first pro}, of an ellipse). We then discuss the gradual disappearance of periodic points as the domains approach the circle. \\
~\newline
\noindent When $\Omega=\mathbb D$ is the unit disk, the dissipative outer billiard map $\psi_a$ can be written explicitly as
\begin{equation}
\label{eq:circular_outer_map}
\tilde{\psi}_a(\alpha,r) = (\alpha+2\arctan(ar), ar)\, ,
\end{equation}
where $\tilde\psi_a$ is the lift of $\psi_a$ to the universal cover of $\mathcal A$. The following proposition follows immediately from this formula.
\begin{proposition}
\label{prop:case_unit_disk}
For $\Omega=\mathbb D$, the dissipative outer billiard map $\psi_a$ has no periodic points, for every $a \in (0, 1)$. Moreover, the global attractor satisfies $B_0(\psi_a) = \mathbb S\times\{0\}$, for every $a \in (0, 1)$.
\end{proposition}

\begin{proof}
    The proof is a direct consequence of the following consequence of \eqref{eq:circular_outer_map}:
    \[
    \psi_a^n(\mathbb{S} \times [0,R])=\mathbb{S} \times [0,a^nR]\, ,
    \]
for every $R>0$ and $n \ge 0$.
\end{proof}

\noindent In what follows, $\mathcal{S}_k$ denotes the set of strongly convex domains with $C^k$ boundary, $k \ge 2$.
For each \(\Omega\in\mathcal S_k\), fix a normalized arc length parametrization \(\gamma:\mathbb S\to\partial\Omega\).
We endow \(\mathcal S_k\) with the corresponding \(C^k\)-topology so that $\Omega_n\to \Omega$ iff $\|\gamma_n - \gamma\|_{C^k} \to 0$.

\begin{proposition}
\label{prop:non_existence_per_orbits}
Fix \(a_*\in(0,1)\). There exist a \(C^2\)-neighborhood \(\mathcal U\) of the unit disk $\mathbb{D} \in \mathcal S_2$ and a constant \(\kappa\in(a^*,1)\) such that, for every \(\Omega\in\mathcal U\), every \(a\in(0,a_*]\), and every forward orbit
\[
(\alpha^a_n,r^a_n)=\psi_a^n(\alpha_0,r_0)\, ,
\]
one has
\[
r^a_n\le\kappa^n r_0\, .
\]
In particular, every forward orbit approaches the boundary; there are no periodic points in the exterior of the table, and
\[
B(\psi_a)=B_0(\psi_a)=\mathbb S\times\{0\}.
\]
\end{proposition}
\noindent We premise a technical result. 
\begin{lemma}
\label{lemma:estimates_iterates}
Let \(\Omega\) be a strongly convex domain with \(C^2\) boundary, and denote its minimum and maximum radii of curvature by
\[
m = m(\Omega) :=\min_{\mathbb S}\rho >0,
\qquad
M = M(\Omega) :=\max_{\mathbb S}\rho\, .
\]
For every \(a\in(0,1)\), if \(
(\alpha_1,r_1):=\psi_a(\alpha,r)\),
then
\[
a\frac{m}{M}\,r
\le r_1
\le a\frac{M}{m}\,r.
\]
\end{lemma}

\begin{proof} Parameterize \(\partial\Omega\) by the tangent angle, as in Section \ref{prima sezione}. Choose the lift for which \(\Delta:=\alpha_1-\alpha\in(0,\pi)\). By the definition of the map,
\[
\gamma(\alpha)+ar\textbf{e}_\alpha
=
\gamma(\alpha_1)-r_1\bf{e}_{\alpha_1}\, .
\]
Using \(\gamma'(\beta)=\rho(\beta)\bf{e}_\beta\), we obtain
\[
\int_0^\Delta\rho(\alpha+s){\bf{e}}_{\alpha+s}\,ds
=ar {\bf{e}}_\alpha+r_1{\bf{e}}_{\alpha_1}\, .
\]
Taking exterior products with the two endpoint tangent directions gives
\[
ar\sin\Delta
=
\int_0^\Delta\rho(\alpha+s)\sin(\Delta-s)\,ds \qquad \text{and} \qquad r_1\sin\Delta
=
\int_0^\Delta\rho(\alpha+s)\sin s\,ds.
\]
Both weights are nonnegative, and
\[
\int_0^\Delta\sin s\,ds
=
\int_0^\Delta\sin(\Delta-s)\,ds
=1-\cos\Delta.
\]
Consequently, both \(ar\) and \(r_1\) lie between $m\tan\frac{\Delta}{2}$ and $M\tan\frac{\Delta}{2}$, so that
\[
\frac{m}{M}\le\frac{r_1}{ar}\le\frac{M}{m} \Rightarrow
a\frac mM r\le r_1\le a\frac Mm r\, .
\]
This completes the proof. 
\end{proof}

\noindent We can now prove Proposition \ref{prop:non_existence_per_orbits}.

\begin{proof}[Proof of Proposition \ref{prop:non_existence_per_orbits}]
Recall that we choose \(\kappa\in(a_*,1)\). For the unit disk, the radius of curvature
is identically equal to \(1\), and hence
\[
m(\mathbb D)=M(\mathbb D)=1.
\]
Since the radius of curvature depends continuously on the boundary in
the \(C^2\)-topology, the ratio \(M(\Omega)/m(\Omega)\) is continuous
near \(\mathbb D\). We may therefore choose a \(C^2\)-neighborhood
\(\mathcal U\) of \(\mathbb D\) such that
\[
\frac{M(\Omega)}{m(\Omega)}
<
\frac{\kappa}{a_*}
\qquad
\text{for every } \Omega\in\mathcal U.
\]
\noindent Let now \(\Omega\in\mathcal U\), \(a\in(0,a_*]\), and let
\[
(\alpha_n^a,r_n^a)=\psi_a^n(\alpha_0,r_0)
\]
be a forward orbit. By Lemma~\ref{lemma:estimates_iterates},
\[
r_{n+1}^a
\le
a\frac{M(\Omega)}{m(\Omega)}\,r_n^a
\le
a_*\frac{M(\Omega)}{m(\Omega)}\,r_n^a
<
\kappa r_n^a.
\]
Iterating, we obtain
\[
r_n^a\le \kappa^n r_0,
\qquad n\ge0.
\]
Since \(\kappa<1\), it follows that \(r_n^a\to0\) as \(n\to+\infty\).
Thus every forward orbit approaches the boundary
\(\mathbb S\times\{0\}\). In particular, there are no periodic points
in \(\mathcal A\). Finally, for every \(R>0\), the preceding estimate gives
\[
\psi_a^n(\mathbb S\times[0,R])
\subset
\mathbb S\times[0,\kappa^nR].
\]
Since every point of \(\mathbb S\times\{0\}\) is fixed, taking the intersection over \(n\ge0\) yields
\[
B_0(\psi_a)=\mathbb S\times\{0\} \Rightarrow
B(\psi_a)=B_0(\psi_a)=\mathbb S\times\{0\}\, .
\]
\end{proof}

\subsection{Rotationally symmetric domains and nontrivial periodic points}

\noindent {{Given a strongly convex domain \(\Omega\subset\mathbb R^2\), we describe its boundary in terms of the support function \(h(\alpha)\), see \eqref{diff1}. We recall that \(\Omega\) is \(n\)-fold symmetric, for \(n\ge2\), if the corresponding support function is \(2\pi/n\)-periodic. The aim of this section is to show that dissipation does not, in general, prevent the existence of periodic orbits. Rotationally symmetric domains provide a natural class of examples. \\
~\newline
\noindent The next proposition gives an explicit criterion for the existence of an \(n\)-periodic orbit in an \(n\)-fold symmetric table; the resulting orbit forms a regular \(n\)-gon.}}

\begin{proposition} \label{prop:outer_rot_symmetry}
Let \(\Omega\) be a strongly convex domain with support function \(h\in C^2(\mathbb S)\), and suppose that \(h\) is
\(2\pi/n\)-periodic for some \(n\ge3\). If \(\alpha\in\mathbb R\)
satisfies
\[
0<h'(\alpha)<\tan\left(\frac{\pi}{n}\right)h(\alpha)\, ,
\]
the point with coordinates
    \[
    (\alpha,r) = \left(\alpha, \tan\left(\frac{\pi}{n}\right)h(\alpha)+h'(\alpha)\right)
    \]
    is periodic of period $n$ for the dissipative outer billiard map $\psi_{a}$ with
    \[
    a = \frac{\tan\left(\frac{\pi}{n}\right)h(\alpha)-h'(\alpha)}{\tan\left(\frac{\pi}{n}\right)h(\alpha)+h'(\alpha)}\, .
    \]
Moreover, its orbit is given by the collection of pairs $(\alpha+\frac{2\pi k}{n},r)_{k=0,\ldots,n-1}$, and corresponds to a regular polygon of side length $2\tan\left(\frac{\pi}{n}\right)h(\alpha)$.
\end{proposition}

\begin{remark}
Set \(\tau:=\tan(\pi/n)\). For an \(n\)-fold symmetric table, one necessarily has
\[
|h'(\alpha)|<\tau h(\alpha).
\]
Indeed, the distances from the tangency point to the adjacent vertices of the circumscribed regular \(n\)-gon are
\[
\tau h(\alpha)+h'(\alpha)
\quad\text{and}\quad
\tau h(\alpha)-h'(\alpha),
\]
and both are strictly positive. Consequently, the factor
\[
a=\frac{\tau h(\alpha)-h'(\alpha)}
        {\tau h(\alpha)+h'(\alpha)}
\]
equals \(1\) when \(h'(\alpha)=0\), belongs to \((0,1)\) when \(h'(\alpha)>0\), and is greater than \(1\) when \(h'(\alpha)<0\).
\end{remark}

\begin{figure}[ht!]
    \centering
\begin{tikzpicture}[scale=1.5]

\def\eps{0.1}
\def\shift{15} 

\pgfmathsetmacro{\alphaZero}{\shift}
\pgfmathsetmacro{\alphaOne}{\shift + 120}
\pgfmathsetmacro{\alphaTwo}{\shift + 240}

\pgfmathsetmacro{\rZero}{1 + \eps*cos(3*\alphaZero)}
\pgfmathsetmacro{\rOne}{1 + \eps*cos(3*\alphaOne)}
\pgfmathsetmacro{\rTwo}{1 + \eps*cos(3*\alphaTwo)}

\coordinate (P0) at ({\alphaZero}:{\rZero});
\coordinate (P1) at ({\alphaOne}:{\rOne});
\coordinate (P2) at ({\alphaTwo}:{\rTwo});

\pgfmathsetmacro{\drZero}{-3 * \eps * sin(3*\alphaZero)}
\pgfmathsetmacro{\psiAngle}{atan2(\rZero, \drZero)}
\pgfmathsetmacro{\betaTangent}{\alphaZero + \psiAngle}
\pgfmathsetmacro{\dDist}{\rZero * sin(\psiAngle)}

\pgfmathsetmacro{\Rtri}{2 * abs(\dDist)}
\pgfmathsetmacro{\gammaAngle}{\betaTangent - 90}

\coordinate (S0) at ({\gammaAngle + 60}:{\Rtri});
\coordinate (S1) at ({\gammaAngle + 180}:{\Rtri});
\coordinate (S2) at ({\gammaAngle + 300}:{\Rtri});

\draw[thick, blue!80!black, smooth, samples=360, domain=0:360] 
    plot ({cos(\x)*(1 + \eps*cos(3*\x))}, {sin(\x)*(1 + \eps*cos(3*\x))});

\draw[thick, red!80!black] (S0) -- (S1) -- (S2) -- cycle;

\fill[red!80!black] (P0) circle (0.7pt) node[right, black] {\small $\alpha_0$};
\fill[red!80!black] (P1) circle (0.7pt) node[above left, black] {\small $\alpha_1$};
\fill[red!80!black] (P2) circle (0.7pt) node[below left, black] {\small $\alpha_2$};

\node at (S0) [above right] {\small $A_0$};
\node at (S1) [left] {\small $A_1$};
\node at (S2) [below right] {\small $A_2$};

\end{tikzpicture}
\caption{A $3$-fold symmetric domain: in polar coordinates, the boundary is given by $r(\alpha) = 1+0.1\cos(3\alpha)$, $\alpha_0=15^\circ$ and the resulting $a$ is approximately $0.816$.}
\label{fig:periodic}
\end{figure}
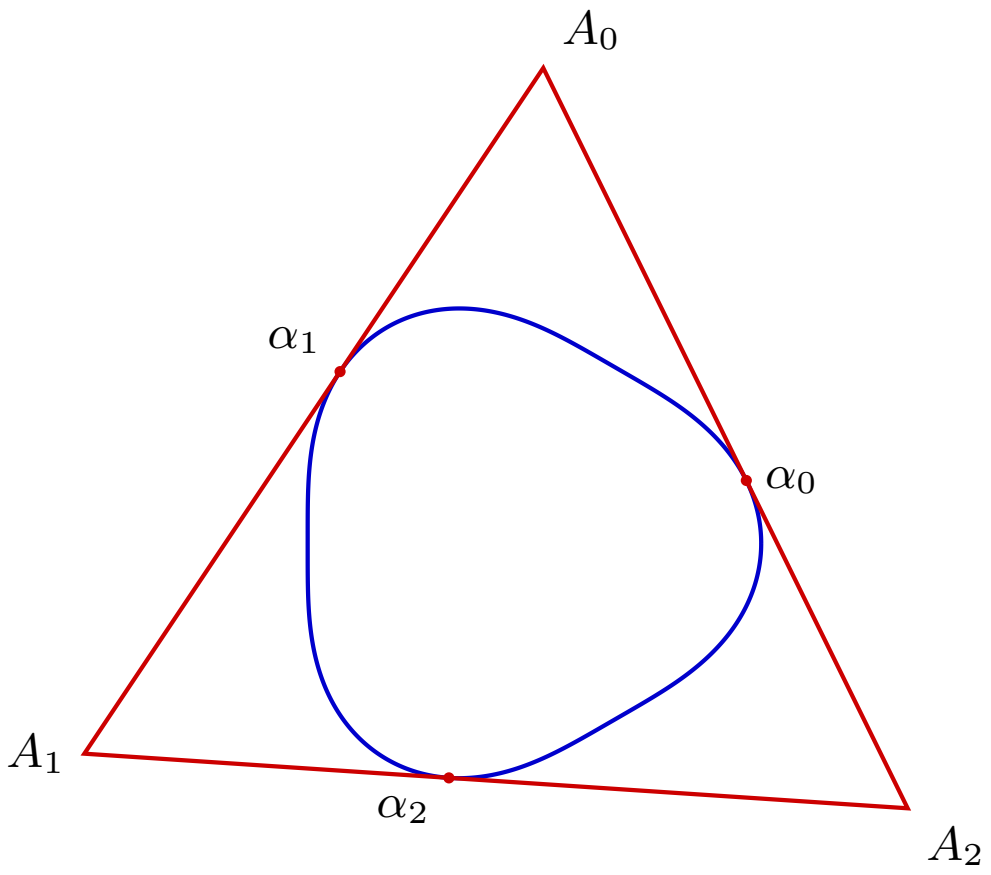

\begin{proof}[Proof of Proposition \ref{prop:outer_rot_symmetry}] 
We consider the parametrization $\gamma$ of $\partial\Omega$ given as in \eqref{diff1} by
\[
\gamma(\alpha) = h'(\alpha)\mathbf{e}_\alpha - h(\alpha) \mathbf{e}_{\alpha + \pi/2}\, .
\]
Given $\alpha \in \mathbb{R}$, let 
\[
\alpha_k = \alpha+\frac{2k\pi}{n} \qquad \text{for } k\in\mathbb Z\, .
    \]
Moreover, let $A_k$ be the point of intersection of the tangent lines to $\partial \Omega$ at $\gamma(\alpha_{k-1})$ and $\gamma(\alpha_{k})$, see Figure \ref{fig:periodic}. By symmetry, the polygon with vertices $A_0, A_1 \cdots A_{n-1}$ is regular. We denote by
\[
r_k':=\overline{\gamma(\alpha_k)A_{k+1}}
\]
the length of the segment $\gamma(\alpha_k)A_{k+1}$, counted positively if $\overrightarrow{\gamma(\alpha_k)A_{k+1}}$ is a positive multiple of $\gamma'(\alpha_k)$ and counted negatively if not. In the same way, we denote by
\[
r_k:={\overline{A_k \gamma(\alpha_k)}}
\]
the length of the segment $A_k \gamma(\alpha_k)$, with the same sign convention. 
Since $h$ is $\frac{2\pi}{n}$-periodic, {{$r_k=r_0 =: r$}} and $r_k'=r_0'$ for any $k \in \mathbb{Z}$, and the quotient
\[
a = \frac{r_k'}{r_k}
\]
is independent of $k$. Hence $(\alpha,r)$ is an $n$-periodic point of $\psi_a$. \\ 
\noindent 
In order to compute $r$, we start from the equation
    \begin{equation}
        \label{eq:successive_bounce}
        \gamma(\alpha)+ar\mathbf{e}_{\alpha} = \gamma(\alpha_1)-r\mathbf{e}_{\alpha_1}\, .
    \end{equation}
    Replacing $\gamma(\alpha)$ and $\gamma(\alpha_1)$ by their expression depending on $h$, see \eqref{diff1}, equality \eqref{eq:successive_bounce} can be rewritten as
\begin{equation}
        \label{eq:successive_bounce2}
        (h'(\alpha)+ar)\mathbf{e}_{\alpha}-h(\alpha)\mathbf{e}_{\alpha+\frac{\pi}{2}} = (h'(\alpha_1)-r)\mathbf{e}_{\alpha_1}
        -h(\alpha_1)\mathbf{e}_{\alpha_1+\frac{\pi}{2}}\, .
    \end{equation}
\noindent Taking the scalar product of \eqref{eq:successive_bounce2} with $\mathbf{e}_{\alpha}$ and $\mathbf{e}_{\alpha+\frac{\pi}{2}}$ respectively, we have the system
\[
    \left\{
    \begin{array}{rcl}
         h(\alpha)\cos\left(\frac{2\pi}{n}\right)-(h'(\alpha)-r)\sin\left(\frac{2\pi}{n}\right) &=& h(\alpha)\\
         h(\alpha)\sin\left(\frac{2\pi}{n}\right)+(h'(\alpha)-r)\cos\left(\frac{2\pi}{n}\right)&=&h'(\alpha)+ar
    \end{array}
    \right.
\]
Solutions of this system provide the desired expressions of $a$ and $r$.
\end{proof}

\noindent {{As a consequence of this proposition, we obtain that, for any fixed dissipative parameter, there exists a table with prescribed \(n\)-fold symmetry admitting an \(n\)-periodic orbit.}}

\begin{proposition} \label{corentin alfonso}
For every \(n\ge3\) and \(a\in(0,1)\), there exists a smooth strongly convex \(n\)-fold symmetric table for which \(\psi_a\) has an
\(n\)-periodic orbit.
\end{proposition}

\begin{remark}
Here the table depends on \(n\) and \(a\). This is consistent with Theorem~\ref{secondo}, which fixes the table \(\Omega\) before choosing its strong-dissipation threshold \(\widetilde a(\Omega)\).
\end{remark}

\begin{proof}[Proof of Proposition \ref{corentin alfonso}]
The idea is to start from a regular \(n\)-gon and mollify its support function. Fix \(n\ge3\) and \(a\in(0,1)\), and set
\[
\tau:=\tan\left(\frac{\pi}{n}\right),
\qquad
b:=\tau\frac{1-a}{1+a}\in(0,\tau).
\]
Consider the support function of the regular \(n\)-gon with vertices on the unit circle:
\[
H(\alpha):=
\max_{0\le j<n}
\cos\left(\alpha-\frac{2\pi j}{n}\right).
\]
This function is positive, even, and \(2\pi/n\)-periodic. Moreover,
\[
H(\alpha)=\cos\alpha
\qquad\text{for }|\alpha|<\frac{\pi}{n}.
\]
Let \(\eta_\delta\) be an even nonnegative smooth periodic function\footnote{Such functions are sometimes called mollifiers.}
of integral \(1\), supported near \(0\), and define
\[
h_{\delta,\varepsilon}:=H*\eta_\delta+\varepsilon,
\qquad \varepsilon>0.
\]
This function is smooth, positive, even, and \(2\pi/n\)-periodic. The distribution \(H+H''\) defines a nonnegative measure: it vanishes between the joining angles, while the jumps of \(H'\) at those angles are positive. Therefore
\[
h_{\delta,\varepsilon}
+h_{\delta,\varepsilon}''
=(H+H'')*\eta_\delta+\varepsilon
\ge\varepsilon>0.
\]
Thus \(h_{\delta,\varepsilon}\) is the support function of a smooth strongly convex \(n\)-fold symmetric table. Choose
\[
\alpha_*\in\left(-\frac{\pi}{n},0\right)
\]
such that
\[
-\tan\alpha_*>b.
\]
Since \(H(\alpha)=\cos\alpha\) in a neighborhood of \(\alpha_*\), we have
\[
\frac{h_{\delta,\varepsilon}'(\alpha_*)}
     {h_{\delta,\varepsilon}(\alpha_*)}
\longrightarrow
-\tan\alpha_*
\qquad\text{as }\delta,\varepsilon\to0.
\]
Hence, for sufficiently small \(\delta,\varepsilon>0\), this ratio is greater than \(b\). On the other hand, since
\(h_{\delta,\varepsilon}\) is even,
\[
h_{\delta,\varepsilon}'(0)=0.
\]
By continuity, there exists \(\alpha\in(\alpha_*,0)\) such that
\[
\frac{h_{\delta,\varepsilon}'(\alpha)}
     {h_{\delta,\varepsilon}(\alpha)}
=b.
\]
At this angle,
\[
\frac{\tau h_{\delta,\varepsilon}(\alpha)
      -h_{\delta,\varepsilon}'(\alpha)}
     {\tau h_{\delta,\varepsilon}(\alpha)
      +h_{\delta,\varepsilon}'(\alpha)}
=
\frac{\tau-b}{\tau+b}
=a.
\]
Proposition~\ref{prop:outer_rot_symmetry} therefore supplies the required \(n\)-periodic orbit.
\end{proof}

\noindent {{We now study the stability of the periodic orbits provided by Proposition~\ref{prop:outer_rot_symmetry}. By rotating the angular coordinate, we may assume without loss of generality that \(\alpha=0\).}}

\begin{proposition}
\label{prop:local_attractor}
Let \(n\ge3\) and set $\tau:=\tan (\pi/n)$. There exists a nonempty open set of triples
\[
(h(0),h'(0),h''(0))
\]
satisfying
\begin{equation} \label{condizione 2 jet}
h(0)>0,\qquad
{{0<h'(0)<\tau h(0)}},\qquad
h(0)+h''(0)>0\, ,
\end{equation}
such that, for every strongly convex \(n\)-fold symmetric table whose support function has a \(2\)-jet in this set, the \(n\)-periodic orbit
through
\[
(0,r),\qquad
r=\tau h(0)+h'(0)\, ,
\]
given by Proposition~\ref{prop:outer_rot_symmetry}, with
\[
a=
\frac{\tau h(0)-h'(0)}
     {\tau h(0)+h'(0)}\, ,
\]
is locally attracting.
\end{proposition}

\begin{proof}
Set
\[
\delta:=\frac{2\pi}{n},
\qquad
\rho:=h(0)+h''(0)\, .
\]
By the \(n\)-fold rotational symmetry,
\[
D\psi_a\left(\frac{2\pi k}{n},r\right)
=
D\psi_a(0,r),
\qquad k=0,\ldots,n-1\, .
\]
Therefore
\[
D\psi_a^n(0,r)
=
\prod_{k=0}^{n-1}
D\psi_a\left(\frac{2\pi k}{n},r\right)
=
\left(D\psi_a(0,r)\right)^n\, .
\]
It is thus sufficient to find a nonempty open set of parameters for
which the eigenvalues of \(D\psi_a(0,r)\) have modulus strictly smaller
than \(1\). By Proposition~\ref{first pro}$(ii)$,
\[
D\psi_a(0,r)=
\begin{pmatrix}
\dfrac{\rho}{r}\sin\delta-a\cos\delta
&
\dfrac{a}{r}\sin\delta
\\[2mm]
\dfrac{\rho^2-ar^2}{r}\sin\delta-\rho(1+a)\cos\delta
&
\dfrac{a\rho}{r}\sin\delta-a\cos\delta
\end{pmatrix}\, .
\]
Consequently,
\[
\det D\psi_a(0,r)=a^2
\]
and
\[
\operatorname{Tr}D\psi_a(0,r)
=
(1+a)\frac{\rho}{r}\sin\delta-2a\cos\delta\, .
\]
\noindent Set $c:=\frac{\rho}{r}>0$. The discriminant of the characteristic polynomial is
\[
\begin{aligned}
\Delta
&=
\left(\operatorname{Tr}D\psi_a(0,r)\right)^2-4a^2\\
&=
\left(
2a(\cos\delta-1)-(1+a)c\sin\delta
\right)
\left(
2a(\cos\delta+1)-(1+a)c\sin\delta
\right).
\end{aligned}
\]
Since \(a>0\), \(c>0\), and \(0<\delta<\pi\), the first factor is
strictly negative. Hence \(\Delta>0\) whenever
\[
2a(\cos\delta+1)-(1+a)c\sin\delta<0\, .
\]
If, in addition,
\[
\left|
(1+a)c\sin\delta-2a\cos\delta
\right|<1\, ,
\]
then the two eigenvalues are real and have the same sign, since their
product is \(a^2>0\). Since the absolute value of their sum is strictly
smaller than \(1\), both eigenvalues belong to \((-1,1)\). Thus, the two strict inequalities above provide sufficient conditions for the orbit to be  local attracting. \\
\noindent {{It remains to show that these conditions are satisfied for a nonempty open set of \(2\)-jets. Fix $c_0\in(0,1)$. As \(a\to0^+\), we have
\[
2a(\cos\delta+1)-(1+a)c_0\sin\delta
\longrightarrow
-c_0\sin\delta<0
\]
and
\[
(1+a)c_0\sin\delta-2a\cos\delta
\longrightarrow
c_0\sin\delta\in(0,1)\, .
\]
Hence there exists \(a_0>0\), sufficiently small, for which both strict inequalities are satisfied. \\
Now fix any \(h_0>0\), and define
\[
h'(0)
=
\tau h_0\frac{1-a_0}{1+a_0} \qquad \text{and} \qquad 
h''(0)
=
\frac{2c_0\tau h_0}{1+a_0}-h_0\, .
\]
Then
\[
0<h'(0)<\tau h_0
\qquad \text{and} \qquad h_0+h''(0)
=
\frac{2c_0\tau h_0}{1+a_0}>0\, .
\]
Moreover, the parameters associated with this \(2\)-jet are exactly \(a_0\) and \(c_0\), since
\[
\frac{\tau h_0-h'(0)}
     {\tau h_0+h'(0)}
=a_0 \qquad \text{and} \qquad 
\frac{h_0+h''(0)}
     {\tau h_0+h'(0)}
=c_0\, .
\]
Thus the \(2\)-jet just constructed satisfies the sufficient conditions for local attractivity. Moreover, the quantities
\[
a=
\frac{\tau h(0)-h'(0)}
     {\tau h(0)+h'(0)}
\qquad\text{and}\qquad
c=
\frac{h(0)+h''(0)}
     {\tau h(0)+h'(0)}
\]
depend continuously on the \(2\)-jet. Since all the inequalities above are strict, they remain valid for every \(2\)-jet in a sufficiently small neighborhood of the one just constructed. This yields the required nonempty open set. Hence, for every strongly convex \(n\)-fold symmetric table whose support function has a \(2\)-jet in this open set, \((0,r)\) is an attracting fixed point of \(\psi_a^n\). Therefore, the corresponding \(n\)-periodic orbit is locally attracting for \(\psi_a\).}}
\end{proof}

\begin{figure}  [ht]
    \centering
    \includegraphics[width=0.7\linewidth]{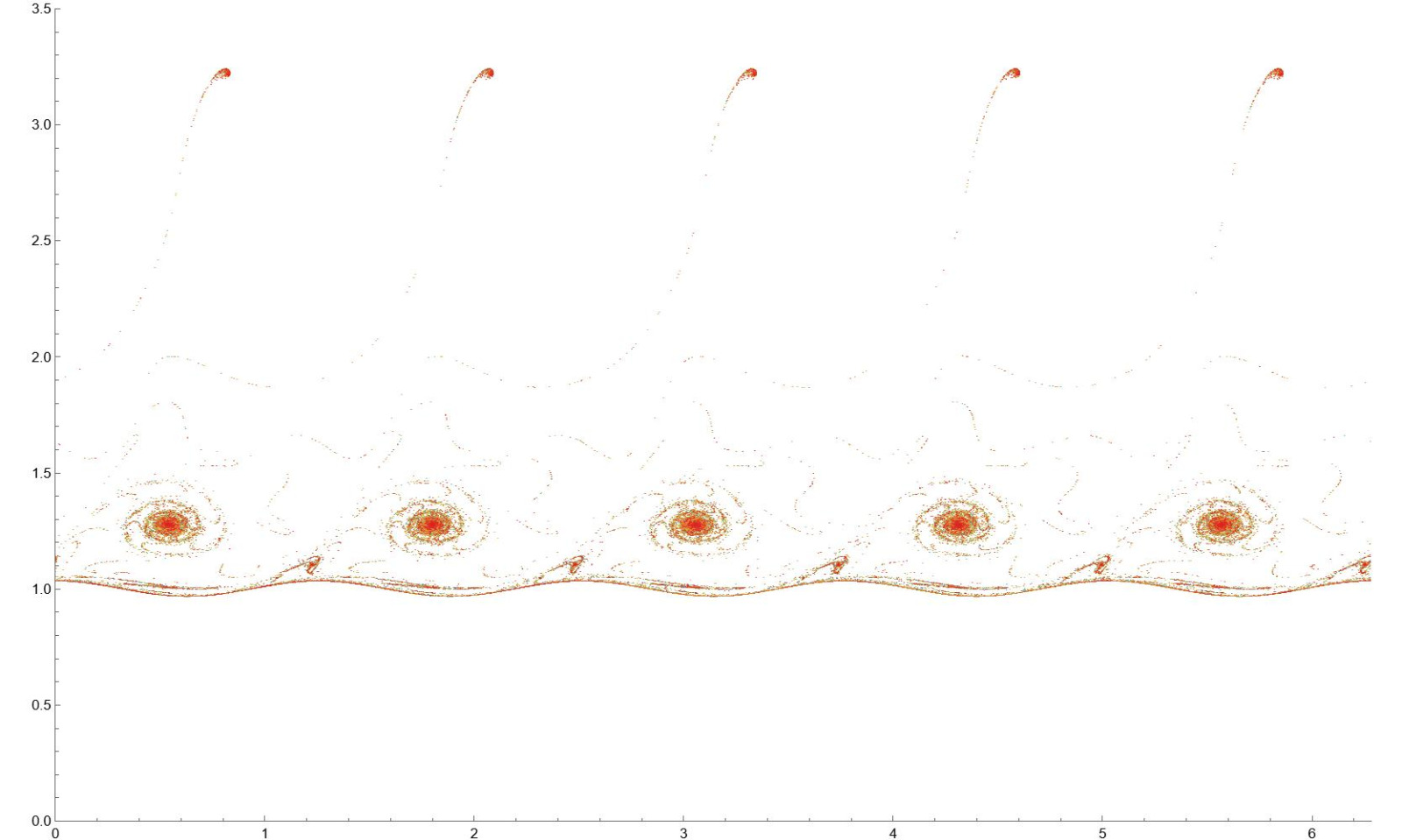}
    \caption{Phase portrait for a $5$-fold symmetric domain and the corresponding locally attracting $5$-periodic points.}
    \label{Luca Baracco}
\end{figure}

\begin{remark} Figure \ref{Luca Baracco} shows the phase portrait of $\psi_a$ for a $5$-fold symmetric domain: here the boundary is polar-parameterized with the radius function $r(\alpha) = 1 + \sin(5 \alpha)/30$ and $a = 0.9$. The locally attracting $5$-periodic points are visible in the numerical phase portrait.
\end{remark}

\noindent {{The previous proposition is formulated in terms of the \(2\)-jet \((h(0),h'(0),h''(0))\) of the support function. In order to ensure
that the admissible jets occurring there are actually realized by strongly convex \(n\)-fold symmetric tables, we prove the following realization result. It shows that every \(2\)-jet satisfying the conditions (\ref{condizione 2 jet}) can be extended to a smooth \(2\pi/n\)-periodic
support function with positive radius of curvature.}}

\begin{proposition}\label{prop:construction_support_condition}
Let \(n\ge3\), and set
\[
T:=\frac{2\pi}{n},
\qquad
\tau:=\tan\left(\frac{\pi}{n}\right).
\]
Suppose that \(H,u,v\in\mathbb R\) satisfy
\[
H>0,\qquad |u|<\tau H,\qquad H+v>0.
\]
Then there exists a smooth \(T\)-periodic function \(h\) such that
\[
h(0)=H,\qquad h'(0)=u,\qquad h''(0)=v,
\]
and
\[
h>0,\qquad h+h''>0.
\]
In particular, \(h\) is the support function of a smooth strongly convex
\(n\)-fold symmetric table.
\end{proposition}

\begin{proof}
Consider the \(T\)-periodic function
\[
G(s):=
\frac{\cos(s-T/2)}{2\sin(T/2)}, \qquad 0<s<T\, .
\]
Since $|s-T/2|<T/2=\pi/n\le\pi/3$, we have that \(G(s)>0\). {{On each interval not containing a multiple of \(T\), one has $G''+G=0$. Moreover,
$G'(0^+)=\frac12$ and $G'(T^-)=-\frac12$ so that the periodic extension of \(G'\) has a jump of size \(1\) at
\(0\). Consequently,
\[
G''+G=\delta_0
\]
in the sense of distributions on the circle \(\mathbb R/T\mathbb Z\).}} Thus, for every smooth \(T\)-periodic function \(\rho\), the periodic
convolution
\[
h(t):=
\int_0^T G(t-s)\rho(s)\,ds
\]
is smooth and satisfies
\[
h''+h=\rho\, .
\]
In particular,
\[
h(0)
=
\int_0^T G(-s)\rho(s)\,ds \qquad \text{
and} \qquad
h'(0)
=
\int_0^T G'(-s)\rho(s)\,ds\, .
\]
We shall construct a smooth positive \(T\)-periodic function \(\rho\)
such that
\[
\rho(0)=H+v, \qquad
\int_0^T G(-s)\rho(s)\,ds=H,
\qquad  \text{
and} \qquad 
\int_0^T G'(-s)\rho(s)\,ds=u\, .
\]
Then the corresponding function \(h\) satisfies $h(0)=H$, $h'(0)=u$, and, since \(h''+h=\rho\), also
$h''(0)=\rho(0)-h(0)=v$. \\
For a smooth \(T\)-periodic function \(f\), set
\[
\mathcal M(f):=
\left(
\int_0^T G(-s)f(s)\,ds,\,
\int_0^T G'(-s)f(s)\,ds
\right).
\]
Choose a smooth positive \(T\)-periodic function \(q\) such that $q(0)=H+v$ and whose integral is arbitrarily small. Since \(G\) and \(G'\) are
bounded, \(\mathcal M(q)\) can be made arbitrarily small. \\
Set
\[
(H_1,u_1):=(H,u)-\mathcal M(q)\, .
\]
Since
\[
H>0,\qquad |u|<\tau H\, ,
\]
and these inequalities are strict, \(q\) can be chosen so that
\[
H_1>0,
\qquad
|u_1|<\tau H_1\, .
\]
For \(0<s<T\), using the periodic extension of \(G\), we have
\[
\frac{G'(-s)}{G(-s)}
=
\tan(s-T/2)\, .
\]
As \(s\) varies in \((0,T)\), the right-hand side ranges over $(-\tau,\tau)$. Since
$\frac{u_1}{H_1}\in(-\tau,\tau)$, we may choose two points \(s_1,s_2\in(0,T)\), away from \(0\), such that
\[
\tan(s_1-T/2)
<
\frac{u_1}{H_1}
<
\tan(s_2-T/2)\, .
\]
Choose nonnegative smooth \(T\)-periodic bump functions
\(\varphi_1,\varphi_2\), supported in sufficiently small neighborhoods
of \(s_1\) and \(s_2\), respectively. Since \(G>0\), the first
components of \(\mathcal M(\varphi_i)\) are positive, and by taking the
supports sufficiently small we may arrange that
\[
\frac{\mathcal M_2(\varphi_1)}
     {\mathcal M_1(\varphi_1)}
<
\frac{u_1}{H_1}
<
\frac{\mathcal M_2(\varphi_2)}
     {\mathcal M_1(\varphi_2)}\, .
\]
Hence the vector \((H_1,u_1)\) lies in the interior of the positive cone
generated by $\mathcal M(\varphi_1)$ and $\mathcal M(\varphi_2)$. Therefore there exist \(\lambda_1,\lambda_2>0\) such that
\[
\lambda_1\mathcal M(\varphi_1)
+
\lambda_2\mathcal M(\varphi_2)
=
(H_1,u_1)\, .
\]
\noindent Define
\[
\rho
:=
q+\lambda_1\varphi_1+\lambda_2\varphi_2\, .
\]
Since the supports of \(\varphi_1,\varphi_2\) are disjoint from \(0\), $\rho(0)=q(0)=H+v$. Moreover,
$\rho>0$ and $
\mathcal M(\rho)
=
\mathcal M(q)+(H_1,u_1)
=
(H,u)$. Thus the corresponding solution \(h\) satisfies
\[
h(0)=H,\qquad
h'(0)=u,\qquad
h''(0)=v\, .
\]
Finally, since \(G>0\) and \(\rho>0\),
\[
h(t)
=
\int_0^T G(t-s)\rho(s)\,ds>0
\]
for every \(t\), while
\[
h+h''=\rho>0\, .
\]
Hence \(h\) is the support function of a smooth strongly convex \(n\)-fold symmetric table.
\end{proof}

\begin{remark}
We finally notice that dissipative outer billiards about polygons exhibit a rather different behavior from the smooth case described
above. Indeed, in \cite[Corollary~3.4]{DelMagnoGaivaoGutkin2015}, the authors prove that, under a sufficiently strong dissipation
assumption, the outer billiard about a convex \(k\)-gon admits a periodic orbit\footnote{This orbit is called the \textit{Fagnano orbit}.} of rotation number \(1/k\), which is a global attractor. {{By contrast, in the smooth case a periodic orbit in the exterior cannot be a global attractor, since every boundary point is fixed and the global attractor necessarily contains the whole boundary; see  Theorem~\ref{primo}.}}
\end{remark}

\section{Persistence of nondegenerate periodic points}
\label{sec:nondegeneracy}

Let $\Omega \subset \mathbb{R}^2$ be a strongly convex domain. In this section, we keep the notation introduced in Section \ref{prima sezione}. We use the coordinates \((\alpha,r)\in\mathcal A\) introduced there. We assume that $\gamma\in C^k(\mathbb S)$, for $k\ge2$.
\(M(\alpha)=\gamma(\alpha)\) denotes the tangency point, and \(e_\alpha\) denotes the positively oriented unit tangent vector at \(M(\alpha)\). Moreover, we denote by
\[
L(\alpha):=\gamma(\alpha)+\mathbb R \textbf{e}_\alpha
\]
the tangent line at \(M(\alpha)\). For $\alpha<\beta<\alpha+\pi$,
let
\[
W(\alpha,\beta):=L(\alpha)\cap L(\beta)\, .
\]
We define the positive functions \(Q\) and \(P\) by
\begin{equation}
\label{eq:PQ_def}
W(\alpha,\beta)
=
\gamma(\alpha)+Q(\alpha,\beta)\textbf{e}_\alpha
=
\gamma(\beta)-P(\alpha,\beta)\textbf{e}_\beta\, .
\end{equation}
Thus \(Q(\alpha,\beta)\) and \(P(\alpha,\beta)\) are the lengths of the two tangent segments joining the respective tangency points to \(W(\alpha,\beta)\).

\begin{lemma}
\label{lem:twist}
The functions \(P\) and \(Q\) are of class \(C^{k}\) and strictly positive on $\{(\alpha,\beta)\in\mathbb R^2:0<\beta-\alpha<\pi\}$. Moreover,
\begin{equation} \label{twistQ}
\partial_2Q(\alpha,\beta)
=
\frac{P(\alpha,\beta)}{\sin(\beta-\alpha)}>0\, .
\end{equation}
\end{lemma}

\begin{proof}
Since $0<\beta-\alpha<\pi$, the tangent vectors \(\textbf{e}_\alpha\) and \(\textbf{e}_\beta\) are linearly independent because
\begin{equation} \label{determinante}
\det(\textbf{e}_\alpha,\textbf{e}_\beta)=\sin(\beta-\alpha)>0\, .
\end{equation}
Hence the identity
\[
Q(\alpha,\beta)\textbf{e}_\alpha+P(\alpha,\beta)\textbf{e}_\beta
=
\gamma(\beta)-\gamma(\alpha)
\]
uniquely determines \(P(\alpha,\beta)\) and \(Q(\alpha,\beta)\). The $C^k$ regularity of \(P\) and \(Q\) follows from the fact that $\gamma$ is assumed to be \(C^k\), $k \ge 2$, and their positivity follows from the convexity of \(\Omega\). Differentiating \eqref{eq:PQ_def} with respect to \(\beta\), with \(\alpha\) fixed, and using $\gamma'(\beta)=\rho(\beta)\textbf{e}_\beta$, we obtain
\[
\partial_2Q(\alpha,\beta)\textbf{e}_\alpha
=
\bigl(\rho(\beta)-\partial_2P(\alpha,\beta)\bigr)\textbf{e}_\beta
-
P(\alpha,\beta)\textbf{e}'_\beta\, .
\]
Taking determinants with \(\textbf{e}_\beta\), using (\ref{determinante}) and $\det(\textbf{e}'_\beta,\textbf{e}_\beta)=-1$, gives
\[
\partial_2Q(\alpha,\beta)\sin(\beta-\alpha)
=
P(\alpha,\beta)\, ,
\]
which proves \eqref{twistQ}.
\end{proof}
\noindent Since \(\gamma\) and \(\textbf{e}_\alpha\) are \(2\pi\)-periodic, the
functions \(P\) and \(Q\) satisfy
\begin{equation}
\label{eq:PQ_periodic}
P(\alpha+2\pi m,\beta+2\pi m)=P(\alpha,\beta),
\qquad
Q(\alpha+2\pi m,\beta+2\pi m)=Q(\alpha,\beta)
\end{equation}
for every \(m\in\mathbb Z\).
\noindent The functions \(P\) and \(Q\) provide a convenient way to express the
map \(\psi_a\). Indeed, $\psi_a(\alpha,r)=(\alpha_1,r_1)$ means that
\[
\gamma(\alpha)+ar\textbf{e}_\alpha
=
\gamma(\alpha_1)-r_1\textbf{e}_{\alpha_1}.
\]
Comparing this identity with \eqref{eq:PQ_def}, we obtain
\begin{equation}
\label{eq:PQ_map}
Q(\alpha,\alpha_1)=ar
\qquad \text{and} \qquad
P(\alpha,\alpha_1)=r_1\, .
\end{equation}
Notice that \eqref{twistQ} gives precisely the twist property of the
map: differentiating the first relation in \eqref{eq:PQ_map} with
respect to \(r\) yields
\[
\frac{\partial\alpha_1}{\partial r}
=
\frac{a}{\partial_2Q(\alpha,\alpha_1)}>0\, .
\]

\subsection{A first persistence result}

\noindent We now reformulate the condition for the existence of an
\(n\)-periodic orbit as a system of equations for the angular
coordinates of its tangency points. This formulation will allow us to
study the persistence of periodic orbits as the parameter \(a\) varies. \\
\noindent Fix \(n\ge3\) and an integer \(\ell\) such that $1\leq \ell<\frac n2$. The integer \(\ell\) represents the winding number of the periodic
orbit. Let
\[
\boldsymbol{\alpha}
=
(\alpha_0,\ldots,\alpha_{n-1})
\]
be a lift of the angular coordinates satisfying
\[
\alpha_0<\alpha_1<\cdots<\alpha_{n-1}
<
\alpha_0+2\pi\ell\, .
\]
We extend the sequence to all \(i\in\mathbb Z\) by setting
\begin{equation}
\label{eq:alpha_extension}
\alpha_{i+n}:=\alpha_i+2\pi\ell\, .
\end{equation}
Set $\Delta_i:=\alpha_{i+1}-\alpha_i$, for $i\in\mathbb Z$, and define
\[
\mathcal D=\mathcal D_{n,\ell}
:=
\left\{
\boldsymbol{\alpha}\in\mathbb R^n:
0<\Delta_i<\pi,\quad i=0,\ldots,n-1
\right\},
\]
where the extension \eqref{eq:alpha_extension} is understood.
\noindent For \(\boldsymbol{\alpha}\in\mathcal D\), set
\begin{equation}
\label{eq:pq}
p_i(\boldsymbol{\alpha})
:=
P(\alpha_{i-1},\alpha_i)
\qquad \text{and} \qquad
q_i(\boldsymbol{\alpha})
:=
Q(\alpha_i,\alpha_{i+1})\, .
\end{equation}
\noindent By \eqref{eq:PQ_periodic} and \eqref{eq:alpha_extension}, these
quantities are \(n\)-periodic:
\begin{equation}
\label{eq:pq_periodic}
p_{i+n}=p_i,
\qquad
q_{i+n}=q_i.
\end{equation}
Moreover, define
\[
G:
\mathcal D\times(0,+\infty)
\longrightarrow\mathbb R^n
\]
by
\begin{equation}
\label{eq:Gdef}
G(\boldsymbol{\alpha};a)
=
\bigl(
G_0(\boldsymbol{\alpha};a),
\ldots,
G_{n-1}(\boldsymbol{\alpha};a)
\bigr)\, ,
\end{equation}
where
\begin{equation}
\label{eq:Gi}
G_i(\boldsymbol{\alpha};a)
:=
q_i(\boldsymbol{\alpha})
-
a p_i(\boldsymbol{\alpha})\, .
\end{equation}

\begin{definition}
A vector
\(\boldsymbol{\alpha}\in\mathcal D\) determines an
\(n\)-periodic orbit for \(\psi_a\) if
\[
G(\boldsymbol{\alpha};a)=0\, .
\]
\end{definition}

\begin{lemma}
\label{lem:orbitmatch}
If $G(\boldsymbol{\alpha};a)=0$, then, setting
\[
X_i
:=
(\alpha_i,p_i(\boldsymbol{\alpha})),
\qquad i=0,\ldots,n-1\, ,
\]
one has
\[
\psi_a(X_i)=X_{i+1},
\qquad i=0,\ldots,n-1\, ,
\]
where the angular coordinate is understood modulo \(2\pi\).
\end{lemma}

\begin{proof}
Suppose that $G(\boldsymbol{\alpha};a)=0$ and write $\psi_a(\alpha_i,p_i)=(\alpha',r')$,
where we choose the lift \(\alpha'\in(\alpha_i,\alpha_i+\pi)\).
By \eqref{eq:PQ_map},
\[
Q(\alpha_i,\alpha')=a p_i.
\]
On the other hand, since \(G_i(\boldsymbol{\alpha};a)=0\),
\[
Q(\alpha_i,\alpha_{i+1})
=
q_i
=
a p_i.
\]
Both \(\alpha'\) and \(\alpha_{i+1}\) lie in the interval  $(\alpha_i,\alpha_i+\pi)$, where
\(Q(\alpha_i,\cdot)\) is strictly increasing, by Lemma ~\ref{lem:twist}; hence
\[
\alpha'=\alpha_{i+1}.
\]
Therefore
\[
r'
=
P(\alpha_i,\alpha_{i+1})
=
p_{i+1},
\]
and thus
\[
\psi_a(X_i)=X_{i+1}.
\]
\end{proof}

\noindent The next proposition establishes a first persistence result for periodic orbits of \(\psi_a\) (for $a$ close to $1$) under a suitable nondegeneracy condition on the system \(G\).

\begin{proposition}
\label{prop:persistence_a}
Suppose that
\(\boldsymbol{\alpha}^*\in\mathcal D\) satisfies
\begin{equation}
\label{eq:hyp}
G(\boldsymbol{\alpha}^*;1)=0
\end{equation}
and
\begin{equation}
\label{eq:nondegG}
\det
D_{\boldsymbol{\alpha}}
G(\boldsymbol{\alpha}^*;1)
\neq0\, .
\end{equation}
Then there exist \(\delta \in (0,1)\) and a \(C^k\) map
\[
a\longmapsto\boldsymbol{\alpha}(a)\, ,
\qquad
a\in(1-\delta,1+\delta),
\]
such that
\[
\boldsymbol{\alpha}(1)=\boldsymbol{\alpha}^*
\qquad
\text{and}
\qquad
G(\boldsymbol{\alpha}(a);a)=0\, .
\]
In particular, for every $a\in(1-\delta,1]$, the dissipative outer billiard map \(\psi_a\) possesses an \(n\)-periodic orbit close to the one determined by
\(\boldsymbol{\alpha}^*\).
\end{proposition}

\begin{proof}
Since \(P\) and \(Q\) are of class \(C^k\), the map
\(G\) is of class \(C^k\). The conclusion follows directly from the Implicit Function Theorem applied to \(G\) at $(\boldsymbol{\alpha}^*,1)$. Indeed, \eqref{eq:nondegG} gives a $C^k$ map
$a\longmapsto\boldsymbol{\alpha}(a)$ such that
\[
G(\boldsymbol{\alpha}(a);a)=0
\]
and
\[
\boldsymbol{\alpha}(a)\longrightarrow
\boldsymbol{\alpha}^*
\qquad\text{as }a\to1\, .
\]
Since \(\mathcal D\) is open and \(\boldsymbol{\alpha}^*\in\mathcal D\), after reducing \(\delta\) if
necessary we have $\boldsymbol{\alpha}(a)\in\mathcal D$ for all \(a\in(1-\delta,1+\delta)\). Lemma~\ref{lem:orbitmatch} then gives the corresponding
\(n\)-periodic orbit.
\end{proof}

\subsection{Two notions of nondegeneracy}

Let $\boldsymbol{\alpha}^*\in\mathcal D$ determine an \(n\)-periodic orbit of \(\psi_a\), so $G(\boldsymbol{\alpha}^*;a)=0$. Set
\[
X_i
:=
(\alpha_i^*,p_i(\boldsymbol{\alpha}^*)),
\qquad i=0,\ldots,n-1\, .
\]
\noindent To simplify the notation, in what follows we write
\begin{equation}
\label{eq:derivative_notation}
\begin{aligned}
\partial_1p_i
&:=
\partial_1P(\alpha_{i-1}^*,\alpha_i^*),
&
\partial_2p_i
&:=
\partial_2P(\alpha_{i-1}^*,\alpha_i^*),
\\
\partial_1q_i
&:=
\partial_1Q(\alpha_i^*,\alpha_{i+1}^*),
&
\partial_2q_i
&:=
\partial_2Q(\alpha_i^*,\alpha_{i+1}^*).
\end{aligned}
\end{equation}
By \eqref{eq:PQ_periodic} and \eqref{eq:alpha_extension}, these
coefficients are \(n\)-periodic in \(i\). There are two natural notions of nondegeneracy:
\begin{itemize}
\item[(N1)] $\det
D_{\boldsymbol{\alpha}}
G(\boldsymbol{\alpha}^*;a)
\neq0$;
\item[(N2)] \(1\) is not an eigenvalue of the derivative of the
return map $D\psi_a^n(X_0)$.
\end{itemize}
\noindent The main result of this section shows that these two conditions are equivalent.

\begin{theorem}
\label{thm:main0}
Let
\(\boldsymbol{\alpha}^*\in\mathcal D\) satisfy
\[
G(\boldsymbol{\alpha}^*;a)=0\, .
\]
Then
\[
\det
D_{\boldsymbol{\alpha}}
G(\boldsymbol{\alpha}^*;a)
\neq0
\quad\Longleftrightarrow\quad
1\notin\sigma\bigl(D\psi_a^n(X_0)\bigr)\, .
\]
\end{theorem}

\noindent We prove the theorem by identifying the kernels of the two relevant
linear operators.

\noindent We first characterize the kernel of
\(D_{\boldsymbol{\alpha}}G\).

\begin{lemma}
\label{lem:kerG}
A vector $\boldsymbol{\xi}
=
(\xi_0,\ldots,\xi_{n-1})\in\mathbb R^n$
belongs to
\[
\ker
D_{\boldsymbol{\alpha}}
G(\boldsymbol{\alpha}^*;a)
\]
if and only if, after extending it \(n\)-periodically by $\xi_{i+n}:=\xi_i$,
it satisfies
\begin{equation}
\label{eq:dagger}
-a\,\partial_1p_i\,\xi_{i-1}
+
\bigl(
\partial_1q_i-a\,\partial_2p_i
\bigr)\xi_i
+
\partial_2q_i\,\xi_{i+1}
=
0
\end{equation}
for every \(i\in\mathbb Z\).
\end{lemma}

\begin{proof}
By \eqref{eq:pq},
\[
p_i(\boldsymbol{\alpha})
=
P(\alpha_{i-1},\alpha_i),
\qquad
q_i(\boldsymbol{\alpha})
=
Q(\alpha_i,\alpha_{i+1})\, .
\]
Hence
\[
\partial_{\alpha_{i-1}}p_i
=
\partial_1P(\alpha_{i-1},\alpha_i),
\qquad
\partial_{\alpha_i}p_i
=
\partial_2P(\alpha_{i-1},\alpha_i)\, ,
\]
while
\[
\partial_{\alpha_i}q_i
=
\partial_1Q(\alpha_i,\alpha_{i+1}),
\qquad
\partial_{\alpha_{i+1}}q_i
=
\partial_2Q(\alpha_i,\alpha_{i+1})\, ,
\]
and all other partial derivatives vanish. Therefore the \(i\)-th row of \(D_{\boldsymbol{\alpha}}G\) has nonzero entries only in columns \(i-1,i,i+1\), and its action on \(\boldsymbol{\xi}\) is precisely
\[
-a\,\partial_1p_i\,\xi_{i-1}
+
\bigl(
\partial_1q_i-a\,\partial_2p_i
\bigr)\xi_i
+
\partial_2q_i\,\xi_{i+1}\, .
\]
The conclusion follows.
\end{proof}

\begin{remark}
Equation~\eqref{eq:dagger} is the linearization of the orbit equations \(G_i(\boldsymbol{\alpha};a)=0\), and can therefore be viewed as a
discrete Jacobi-type equation along the periodic orbit. In this sense, vectors in
\[
\ker D_{\boldsymbol{\alpha}}G(\boldsymbol{\alpha}^*;a)
\]
play the role of discrete Jacobi fields.
\end{remark}

\noindent We next compute the linearization of one iterate of the map along the periodic orbit.

\begin{lemma}
\label{lem:Ti}
Let $T_i:=D\psi_a(X_i)$. Then
\begin{equation}
\label{eq:Ti}
T_i
=
\begin{pmatrix}
-\dfrac{\partial_1q_i}{\partial_2q_i}
&
\dfrac{a}{\partial_2q_i}
\\[3mm]
\partial_1p_{i+1}
-
\partial_2p_{i+1}
\dfrac{\partial_1q_i}{\partial_2q_i}
&
a\,\dfrac{\partial_2p_{i+1}}{\partial_2q_i}
\end{pmatrix}\, .
\end{equation}
\end{lemma}

\begin{proof}
By (\ref{eq:PQ_map}),
\[
\psi_a(\alpha,r)
=
\bigl(
\alpha_1(\alpha,r),
P(\alpha,\alpha_1(\alpha,r))
\bigr),
\]
where
\[
Q(\alpha,\alpha_1(\alpha,r))=ar.
\]
Differentiating this identity gives
\[
\partial_1Q(\alpha,\alpha_1)
+
\partial_2Q(\alpha,\alpha_1)
\partial_\alpha\alpha_1
=
0,
\qquad
\text{and}\qquad
\partial_2Q(\alpha,\alpha_1)
\partial_r\alpha_1
=
a\, .
\]
Since $\partial_2Q(\alpha,\alpha_1)>0$ by Lemma~\ref{lem:twist}, we obtain
\[
\partial_\alpha\alpha_1
=
-\frac{\partial_1Q(\alpha,\alpha_1)}
        {\partial_2Q(\alpha,\alpha_1)},
\qquad
\partial_r\alpha_1
=
\frac{a}
     {\partial_2Q(\alpha,\alpha_1)}\, .
\]
Writing
\[
r_1(\alpha,r)
:=
P(\alpha,\alpha_1(\alpha,r)),
\]
we have
\[
\partial_\alpha r_1
=
\partial_1P(\alpha,\alpha_1)
+
\partial_2P(\alpha,\alpha_1)
\partial_\alpha\alpha_1\, ,
\]
and
\[
\partial_r r_1
=
\partial_2P(\alpha,\alpha_1)
\partial_r\alpha_1\, .
\]
Evaluating at
\[
(\alpha,\alpha_1)
=
(\alpha_i^*,\alpha_{i+1}^*)
\]
gives \eqref{eq:Ti}.
\end{proof}

\noindent By the chain rule,
\begin{equation}
\label{eq:return_derivative}
D\psi_a^n(X_0)
=
T_{n-1}T_{n-2}\cdots T_1T_0.
\end{equation}
\noindent Let us now prove the following result, which clearly implies Theorem~\ref{thm:main0}.
\begin{proposition}
\label{thm:main}
Let
\(\boldsymbol{\alpha}^*\in\mathcal D\) satisfy
$G(\boldsymbol{\alpha}^*;a)=0$. Then
\[
\ker
D_{\boldsymbol{\alpha}}
G(\boldsymbol{\alpha}^*;a)
\cong
\ker
\bigl(
D\psi_a^n(X_0)-I
\bigr).
\]
\end{proposition}

\begin{proof}
Let $\boldsymbol{\xi}
=
(\xi_0,\ldots,\xi_{n-1})
\in
\ker
D_{\boldsymbol{\alpha}}
G(\boldsymbol{\alpha}^*;a)$, and extend \(\boldsymbol{\xi}\) \(n\)-periodically. Define
\begin{equation}
\label{eq:eta_def}
\eta_i
:=
\partial_1p_i\,\xi_{i-1}
+
\partial_2p_i\,\xi_i,
\qquad i\in\mathbb Z\, .
\end{equation}
{\textbf{Claim 1:}}
\begin{equation}
\label{eq:Tiaction}
T_i
\begin{pmatrix}
\xi_i\\
\eta_i
\end{pmatrix}
=
\begin{pmatrix}
\xi_{i+1}\\
\eta_{i+1}
\end{pmatrix}
\qquad
\text{for every }i\, .
\end{equation}
Indeed, using \eqref{eq:Ti}, the first component of the left-hand side is
\[
-\frac{\partial_1q_i}{\partial_2q_i}\xi_i
+
\frac{a}{\partial_2q_i}\eta_i
=
\frac{
a\eta_i-\partial_1q_i\,\xi_i
}{
\partial_2q_i
}\, .
\]
By \eqref{eq:eta_def},
\[
a\eta_i-\partial_1q_i\xi_i
=
a\,\partial_1p_i\xi_{i-1}
+
\bigl(
a\,\partial_2p_i-\partial_1q_i
\bigr)\xi_i\, .
\]
Equation \eqref{eq:dagger} therefore gives
\[
a\eta_i-\partial_1q_i\xi_i
=
\partial_2q_i\,\xi_{i+1}\, ,
\]
and hence the first component equals \(\xi_{i+1}\).
For the second component, using the identity just obtained,
\[
\begin{aligned}
\biggl(
T_i
\begin{pmatrix}
\xi_i\\
\eta_i
\end{pmatrix}
\biggr)_2
&=
\left(
\partial_1p_{i+1}
-
\partial_2p_{i+1}
\frac{\partial_1q_i}{\partial_2q_i}
\right)\xi_i
+
a\frac{\partial_2p_{i+1}}{\partial_2q_i}\eta_i
\\
&=
\partial_1p_{i+1}\xi_i
+
\partial_2p_{i+1}
\frac{
a\eta_i-\partial_1q_i\xi_i
}{
\partial_2q_i
}
\\
&=
\partial_1p_{i+1}\xi_i
+
\partial_2p_{i+1}\xi_{i+1}
=
\eta_{i+1}\, .
\end{aligned}
\]
This proves \eqref{eq:Tiaction}. Define now
\[
\Xi:
\ker
D_{\boldsymbol{\alpha}}
G(\boldsymbol{\alpha}^*;a)
\longrightarrow
\mathbb R^2
\]
by
\[
\Xi(\boldsymbol{\xi})
:=
(\xi_0,\eta_0)\, .
\]
\textbf{Claim 2:}
\[
\Xi:
\ker
D_{\boldsymbol{\alpha}}
G(\boldsymbol{\alpha}^*;a)
\longrightarrow
\ker(D\psi^n_a(X_0)-I)
\]
is an isomorphism between vector spaces. \\
By repeated application of \eqref{eq:Tiaction},
\[
\begin{aligned}
D\psi_a^n(X_0)
\begin{pmatrix}
\xi_0\\
\eta_0
\end{pmatrix}
&=
T_{n-1}\cdots T_0
\begin{pmatrix}
\xi_0\\
\eta_0
\end{pmatrix}
\\
&=
\begin{pmatrix}
\xi_n\\
\eta_n
\end{pmatrix}
=
\begin{pmatrix}
\xi_0\\
\eta_0
\end{pmatrix},
\end{aligned}
\]
because \(\boldsymbol{\xi}\) is \(n\)-periodic and the coefficients in \eqref{eq:eta_def} are \(n\)-periodic by
\eqref{eq:alpha_extension},
\eqref{eq:derivative_notation} and \eqref{eq:PQ_periodic}; hence
\(\boldsymbol{\eta}\) is \(n\)-periodic as well. Thus
\[
\Xi(\boldsymbol{\xi})
\in
\ker
\bigl(
D\psi_a^n(X_0)-I
\bigr)\, .
\]
We now show that \(\Xi\) is injective. If $\Xi(\boldsymbol{\xi})=(0,0)$,
then \eqref{eq:Tiaction} gives successively
\[
(\xi_1,\eta_1)=T_0(0,0)=(0,0),
\]
and hence
\[
(\xi_i,\eta_i)=(0,0),
\qquad i=0,\ldots,n-1.
\]
Therefore
\[
\boldsymbol{\xi}=0.
\]
It remains to prove surjectivity. Let
\[
(\xi_0,\eta_0)
\in
\ker
\bigl(
D\psi_a^n(X_0)-I
\bigr).
\]
Define successively
\[
\begin{pmatrix}
\xi_{i+1}\\
\eta_{i+1}
\end{pmatrix}
:=
T_i
\begin{pmatrix}
\xi_i\\
\eta_i
\end{pmatrix},
\qquad
i=0,\ldots,n-1\, .
\]
Since the initial vector is fixed by the return map,
\[
(\xi_n,\eta_n)=(\xi_0,\eta_0).
\]
We can therefore extend both sequences \(n\)-periodically. From the first component,
\begin{equation}
\label{eq:first_inverse}
\xi_{i+1}
=
\frac{
a\eta_i-\partial_1q_i\xi_i
}{
\partial_2q_i
}\, .
\end{equation}
Using this identity in the second component gives
\[
\begin{aligned}
\eta_{i+1}
&=
\left(
\partial_1p_{i+1}
-
\partial_2p_{i+1}
\frac{\partial_1q_i}{\partial_2q_i}
\right)\xi_i
+
a
\frac{\partial_2p_{i+1}}
     {\partial_2q_i}
\eta_i
\\
&=
\partial_1p_{i+1}\xi_i
+
\partial_2p_{i+1}\xi_{i+1}\, .
\end{aligned}
\]
Since this also holds for \(i=n-1\), using
\[
(\xi_n,\eta_n)=(\xi_0,\eta_0),
\]
we obtain
\[
\eta_i
=
\partial_1p_i\xi_{i-1}
+
\partial_2p_i\xi_i
\]
for every $i$. Substituting this identity into \eqref{eq:first_inverse} yields
\[
-a\,\partial_1p_i\,\xi_{i-1}
+
\bigl(
\partial_1q_i-a\,\partial_2p_i
\bigr)\xi_i
+
\partial_2q_i\,\xi_{i+1}
=
0\, .
\]
By Lemma~\ref{lem:kerG},
\[
\boldsymbol{\xi}
\in
\ker
D_{\boldsymbol{\alpha}}
G(\boldsymbol{\alpha}^*;a).
\]
By construction,
\[
\Xi(\boldsymbol{\xi})=(\xi_0,\eta_0).
\]
Thus \(\Xi\) is surjective and therefore an isomorphism.
\end{proof}

\begin{proof}[Proof of Theorem~\ref{thm:main0}]
By Proposition~\ref{thm:main},
\[
\ker
D_{\boldsymbol{\alpha}}
G(\boldsymbol{\alpha}^*;a)
\cong
\ker
\bigl(
D\psi_a^n(X_0)-I
\bigr).
\]
Since
\(D_{\boldsymbol{\alpha}}G\) is an \(n\times n\) matrix,
\[
\det
D_{\boldsymbol{\alpha}}
G(\boldsymbol{\alpha}^*;a)
\neq0
\]
if and only if its kernel is trivial. By the isomorphism above, this is
equivalent to
\[
\ker
\bigl(
D\psi_a^n(X_0)-I
\bigr)
=
\{0\}\, ,
\]
which in turn is equivalent to saying that \(1\) is not an eigenvalue
of \(D\psi_a^n(X_0)\).
\end{proof}

\subsection{Birkhoff conjecture for dissipative outer area billiards}
\label{BC}

As an immediate consequence of Proposition~\ref{prop:persistence_a} and Theorem~\ref{thm:main0}, we obtain the following persistence result
for nondegenerate periodic points.

\begin{corollary}
\label{cor:persistence_dynamical}
Let \(X_0\) be an \(n\)-periodic point of \(\psi_1\) and assume that it
is nondegenerate, namely
\[
1\notin\sigma\bigl(D\psi_1^n(X_0)\bigr)\, .
\]
Then there exist \(\delta \in (0,1)\) and a \(C^k\) family of points
\[
a\longmapsto X(a), \qquad a\in(1-\delta,1]\, ,
\]
such that \(X(1)=X_0\) and \(X(a)\) is a nondegenerate
\(n\)-periodic point of \(\psi_a\) for every
\(a\in(1-\delta,1]\).
\end{corollary}

\begin{proof}
Choose a lift of the orbit of \(X_0\), and let \(\ell\) be its winding
number, so that
\[
\alpha_{i+n}^*=\alpha_i^*+2\pi\ell\, .
\]
The corresponding vector
\[
\boldsymbol{\alpha}^*
=
(\alpha_0^*,\ldots,\alpha_{n-1}^*)
\]
belongs to \(\mathcal D_{n,\ell}\). By Theorem~\ref{thm:main0}, the nondegeneracy of \(X_0\) implies
\[
\det D_{\boldsymbol{\alpha}}
G(\boldsymbol{\alpha}^*;1)\neq0\, .
\]
Hence Proposition~\ref{prop:persistence_a} provides, for \(\delta>0\) sufficiently small, a \(C^k\) map
$a\longmapsto\boldsymbol{\alpha}(a)$, $a\in(1-\delta,1]$, with
$
\boldsymbol{\alpha}(1)=\boldsymbol{\alpha}^*$ and $
G(\boldsymbol{\alpha}(a);a)=0$. Set
$X(a)
:=
\bigl(
\alpha_0(a),
p_0(\boldsymbol{\alpha}(a))
\bigr)$. The corresponding orbit therefore determines an \(n\)-periodic point
\(X(a)\) of \(\psi_a\), with \(X(1)=X_0\). Moreover, by continuity of
\[
(\boldsymbol{\alpha},a)
\longmapsto
\det D_{\boldsymbol{\alpha}}G(\boldsymbol{\alpha};a),
\]
and since
\[
\det D_{\boldsymbol{\alpha}}
G(\boldsymbol{\alpha}^*;1)\neq0,
\]
after possibly reducing \(\delta\) we have
\[
\det D_{\boldsymbol{\alpha}}
G(\boldsymbol{\alpha}(a);a)\neq0
\qquad
\text{for every }a\in(1-\delta,1]\, .
\]
Applying again Theorem~\ref{thm:main0}, we conclude that
\[
1\notin
\sigma\bigl(D\psi_a^n(X(a))\bigr)
\]
for every \(a\in(1-\delta,1]\). Hence \(X(a)\) is nondegenerate.
\end{proof}

\noindent In what follows, the previous corollary will be used to
relate the nondegeneracy of periodic orbits of the standard outer
billiard map \(\psi=\psi_1\) to the structure of the attractors of its
dissipative perturbations \(\psi_a\). More precisely, it will provide a
necessary condition for the equality
\[
B(\psi_a)=B_0(\psi_a)
\]
to hold for every \(a\in(0,1)\).
\noindent By Proposition~\ref{prop:case_unit_disk} and affine equivariance, when
\(\partial\Omega\) is an ellipse, the global attractor and the Birkhoff
attractor coincide for every \(a\in(0,1)\). We recall that ellipses are totally integrable and that Bialy proved
that, within the class of strongly convex domains, they are the only
totally integrable examples \cite{Bialy2024}. For an ellipse, the
dynamics on each invariant curve is conjugate to a rigid rotation.
Consequently, whenever such a curve contains an \(n\)-periodic point,
the whole curve consists of \(n\)-periodic points. Differentiating
\(\psi^n=\mathrm{id}\) along the curve shows that \(1\) is an
eigenvalue of the corresponding return map. Hence every periodic point
of \(\psi\) is degenerate.

\noindent The next proposition shows that the existence of a nondegenerate periodic point for \(\psi\) prevents the Birkhoff and global attractors
from coinciding for all sufficiently weak dissipations ({\it i.e.}, $a<1$ with $a$ sufficiently close to $1$).

\begin{proposition}
\label{prop:nondegenerate_attractors}
Let \(\Omega\) be a strongly convex domain such that the corresponding outer area billiard map \(\psi=\psi_1\) possesses a nondegenerate periodic point. Then there exists $a_*(\Omega)\in(0,1)$ such that, for every $a\in(a_*(\Omega),1)$, one has
\[
\mathbb S\times\{0\}
=
B(\psi_a)
\subsetneq
B_0(\psi_a).
\]
\end{proposition}

\begin{proof}
Let \(X_0\) be a nondegenerate \(n\)-periodic point of \(\psi\). By Corollary~\ref{cor:persistence_dynamical}, there exist \(\delta>0\) and a \(C^k\) family of points
\[
a\longmapsto X(a),
\qquad
a\in(1-\delta,1],
\]
such that \(X(1)=X_0\) and \(X(a)\) is a nondegenerate \(n\)-periodic point of \(\psi_a\) for every \(a\in(1-\delta,1]\). Hence, for every \(a\in(1-\delta,1)\), the map \(\psi_a\) possesses a periodic point
\(X(a)\in\mathcal A\). By Proposition~\ref{prop:gattractor_contains_porbits}, every periodic orbit of \(\psi_a\) is contained in \(B_0(\psi_a)\). On the other hand,
$X(a)\notin B(\psi_a)=\mathbb S\times\{0\}$. It follows that
\[
B(\psi_a)\subsetneq B_0(\psi_a).
\]
We then conclude by taking
\[
a_*(\Omega):=1-\delta.
\]
\end{proof}

\noindent Equivalently, we obtain the following necessary condition for the coincidence of the two attractors for every dissipative parameter.

\begin{corollary}
\label{verso Birkhoff}
Let \(\Omega\) be a strongly convex domain such that
\[
\mathbb S\times\{0\}
=
B(\psi_a)
=
B_0(\psi_a)
\]
for every $a\in(0,1)$. Then every periodic point of the corresponding outer area billiard map \(\psi=\psi_1\) is degenerate.
\end{corollary}

\begin{proof}
This follows directly from Proposition~\ref{prop:nondegenerate_attractors}.
\end{proof}

\noindent The above corollary suggests the following two related conjectures. 

\begin{conjecture}
\label{CON1}
{\textit{Let $\Omega \subset \mathbb{R}^2$ be strongly convex. Then
$\mathbb{S} \times \{0\}
=
B(\psi_a)
=
B_0(\psi_a)
$
for every $a \in (0,1)$ if and only if $\partial \Omega$ is an ellipse.}}
\end{conjecture}

\begin{conjecture}
\label{CON2}
{\textit{Let $\Omega \subset \mathbb{R}^2$ be strongly convex. Then the outer billiard map around $\Omega$ has only degenerate periodic points if and only if $\partial \Omega$ is an ellipse.}}
\end{conjecture}

\noindent The conjectures above are naturally related. First:
\[
\text{Conjecture~\ref{CON2}}
\Longrightarrow
\text{Conjecture~\ref{CON1}}
\]
Indeed, if $B(\psi_a)=B_0(\psi_a)$ for every $a\in(0,1)$, then every periodic point of \(\psi\) is degenerate; Conjecture~\ref{CON2} would therefore imply that \(\partial\Omega\) is an ellipse. Moreover, we underline that Conjecture \ref{CON2} would recover Bialy's rigidity theorem: total integrability implies that periodic points belong to invariant curves and are therefore degenerate; Conjecture \ref{CON2} would then force \(\Omega\) to be an ellipse. The purpose of this article is not to attack these conjectures. However, we notice that the property required in Conjecture \ref{CON2} is rare in the sense explained below.

\noindent Let \(\mathcal S\) denote the set of strongly convex domains
with \(C^\infty\) boundary. We identify \(\mathcal S\) with the open
subset
\[
\left\{
h\in C^\infty(\mathbb S):h+h''>0
\right\}
\]
of the Fr\'echet space \(C^\infty(\mathbb S)\), where \(h\) denotes
the support function of the domain. We endow \(\mathcal S\) with the
Whitney \(C^\infty\) topology induced by the seminorms
\(\|\cdot\|_{C^k}\), \(k\ge0\). In particular, \(\mathcal S\) is a
Baire space, and every residual subset of \(\mathcal S\), that is, a
set containing a countable intersection of open dense sets, is dense.

\noindent Following the same techniques first introduced by V. Petkov and L. Stojanov for Birkhoff billiards in \cite{PeSto} and \cite{PetkovStojanov1987b} and more recently revisited in \cite{baracco2026generic} for symplectic billiards. 
A possible approach to the following conjecture is to adapt those techniques and apply the multijet transversality theorem (see \cite[Theorem 4.13 and Lemma 4.14]{GG73}).

\begin{conjecture}
\label{prop:generic_statement_birkhoff_attractor}
{\textit{There exists a residual set $\tilde{\mathcal{S}} \subset \mathcal{S}$ such that every periodic point in $\mathcal{A}$ for the outer area billiard $\psi$ around $\Omega \in \tilde{\mathcal{S}}$ is nondegenerate.}}
\end{conjecture}

\noindent Motivated by
Conjecture~\ref{prop:generic_statement_birkhoff_attractor} and
Proposition~\ref{prop:nondegenerate_attractors}, we formulate the
following stronger generic version of the separation between the two
attractors.

\begin{conjecture}
{\textit{There exists a residual set
\(\tilde{\mathcal S}\subset\mathcal S\) such that, for every
\(\Omega\in\tilde{\mathcal S}\), there exists $a_*(\Omega)\in(0,1)$
such that $
\mathbb S\times\{0\}
=
B(\psi_a)
\subsetneq
B_0(\psi_a)$
for every $a\in(a_*(\Omega),1)$.}}
\end{conjecture}

\noindent Conjecture~\ref{CON2} would yield a stronger, non-generic version of the last conjecture. Namely, for every non-elliptic strongly
convex domain, Conjecture~\ref{CON2} would provide a nondegenerate periodic point of \(\psi\), and Proposition~\ref{prop:nondegenerate_attractors} would then imply the existence of \(a_*(\Omega)\in(0,1)\) such that $B(\psi_a)\subsetneq B_0(\psi_a)$ for every $a\in(a_*(\Omega),1)$. Finally, Conjecture~\ref{prop:generic_statement_birkhoff_attractor}, together with the existence of at least one periodic point for the corresponding outer area billiard, implies the last conjecture by Proposition~\ref{prop:nondegenerate_attractors}. Hence:
\[
\text{generic nondegeneracy}
\Longrightarrow
\text{generic separation of the attractors}
\]

\section{Different conformal ratios}
\label{sec:diffconformalratios}
\noindent In this section we consider outer area billiards with conformal factors varying periodically along the orbit. We first study the existence and multiplicity of circumscribed $(q,p)$-gons with prescribed ratios, using a periodic Poincar\'e--Birkhoff argument and, alternatively, a variational approach. We then introduce the associated spectra and conclude with examples and a rigidity result of Poritsky characterizing ellipses through the triangular spectrum.
\subsection{Existence of $(q,p)$-gons with prescribed ratios}
\noindent Let $\Omega$ be a strictly convex domain and let $p,q\in\mathbb N$ satisfy $q\geq3$, $0<p<\frac q2$ and $\gcd(p,q)=1$. We call a circumscribed $q$-gon with rotation number $p/q$ a $(q,p)$-gon.
We ask whether there exists a $(q,p)$-gon circumscribed
about $\Omega$ whose sides are divided by the corresponding tangency points in the prescribed ratios
\[
1:a_1,\ldots,1:a_q\, .
\]
Equivalently, does the map
\[
\psi_{a_1,\ldots,a_q}
:=
\psi_{a_q}\circ\psi_{a_{q-1}}\circ\cdots\circ\psi_{a_1}
\]
have a fixed point whose associated circumscribed polygon has rotation number $p/q$ and the prescribed division ratios? We are interested in whether suche $(q,p)$ polygons exists and how many of them must exist at least. As the example of the circle (and hence of the ellipse) shows, the answer can be negative unless
$\prod_{i=1}^q a_i=1$. More generally, the next result holds.
\begin{theorem} \label{thm:2fix}
Let $\Omega$ be a strictly convex domain and let $p,q\in\mathbb N$ satisfy
\[
q\geq3,\qquad 0<p<\frac q2,\qquad \gcd(p,q)=1\, .
\]
Let $a_1,\ldots,a_q>0$. If
\[
\prod_{i=1}^q a_i=1\, ,
\]
then there exist at least two distinct $(q,p)$-gons with the prescribed ratios $1:a_1,\ldots,1:a_q$.
\end{theorem}

\begin{remark}
The group $\mathbb Z_q$ acts on the $q$-tuples $(a_1,\ldots,a_q)$ by cyclic permutation. The same circumscribed polygon provides a solution for each of the $q$ cyclic permutations of the conformal factors. Hence, in what follows, we do not distinguish between the corresponding fixed points of
\[
\psi_{a_1,\ldots,a_q},\qquad
\psi_{a_2,\ldots,a_q,a_1},\qquad\ldots
\]
associated with the same polygon.
\end{remark}

\noindent Before proving Theorem~\ref{thm:2fix}, we recall the following periodic version of the Poincar\'e--Birkhoff theorem, which follows from Neumann's periodic-orbit argument \cite[Theorem~3.1]{Neumann1977}, together with Carter's strong-intersection version of the Poincaré--Birkhoff theorem \cite{Carter1982}. We recall that Neumann explicitly observes that his arguments remain valid when area preservation is replaced by Birkhoff's topological intersection condition.

\begin{theorem}[Periodic Poincar\'e--Birkhoff theorem]
\label{thm:periodic_PB}
Let
\[
F:\mathbb A\longrightarrow\mathbb A,
\qquad
\mathbb A=\mathbb S\times[0,1]\, ,
\]
be an orientation-preserving homeomorphism isotopic to the identity,
and let
\[
\widetilde F:\mathbb R\times[0,1]
\longrightarrow
\mathbb R\times[0,1]
\]
be a lift. Let \(p,q\in\mathbb Z\), with \(q\geq1\) and \(\gcd(p,q)=1\). Assume that
\begin{equation}
\label{eq:PB_twist_periodic}
\pi_1\bigl(\widetilde F^{\,q}(x,0)\bigr)-x-2\pi p<0
\end{equation}
and
\begin{equation}
\label{eq:PB_twist_periodic_top}
\pi_1\bigl(\widetilde F^{\,q}(x,1)\bigr)-x-2\pi p>0
\end{equation}
for every \(x\in\mathbb R\). Assume moreover that every essential simple closed curve
\[
\Gamma\subset\operatorname{int}(\mathbb A)
\]
meets its image under \(F^q\) in at least two distinct points:
\begin{equation}
\label{eq:PB_strong_intersection}
\#\bigl(\Gamma\cap F^q(\Gamma)\bigr)\geq2\, .
\end{equation}
Then \(F\) possesses at least two distinct periodic orbits of period \(q\) and rotation number \(p/q\).
\end{theorem}

\begin{remark}
The intersection hypothesis is formulated only for essential simple closed curves contained in the interior of the annulus, in accordance
with Carter's theorem: if a twist homeomorphism has at most one fixed point in the interior, then there exists an essential simple closed curve contained in the interior which meets its image in at most one point. The conclusion concerning two distinct periodic orbits follows from the periodic-orbit argument of Neumann~\cite[Theorem~3.1]{Neumann1977}.
\end{remark}

\begin{figure}  [ht]
    \centering
\includegraphics[width=0.40\linewidth]{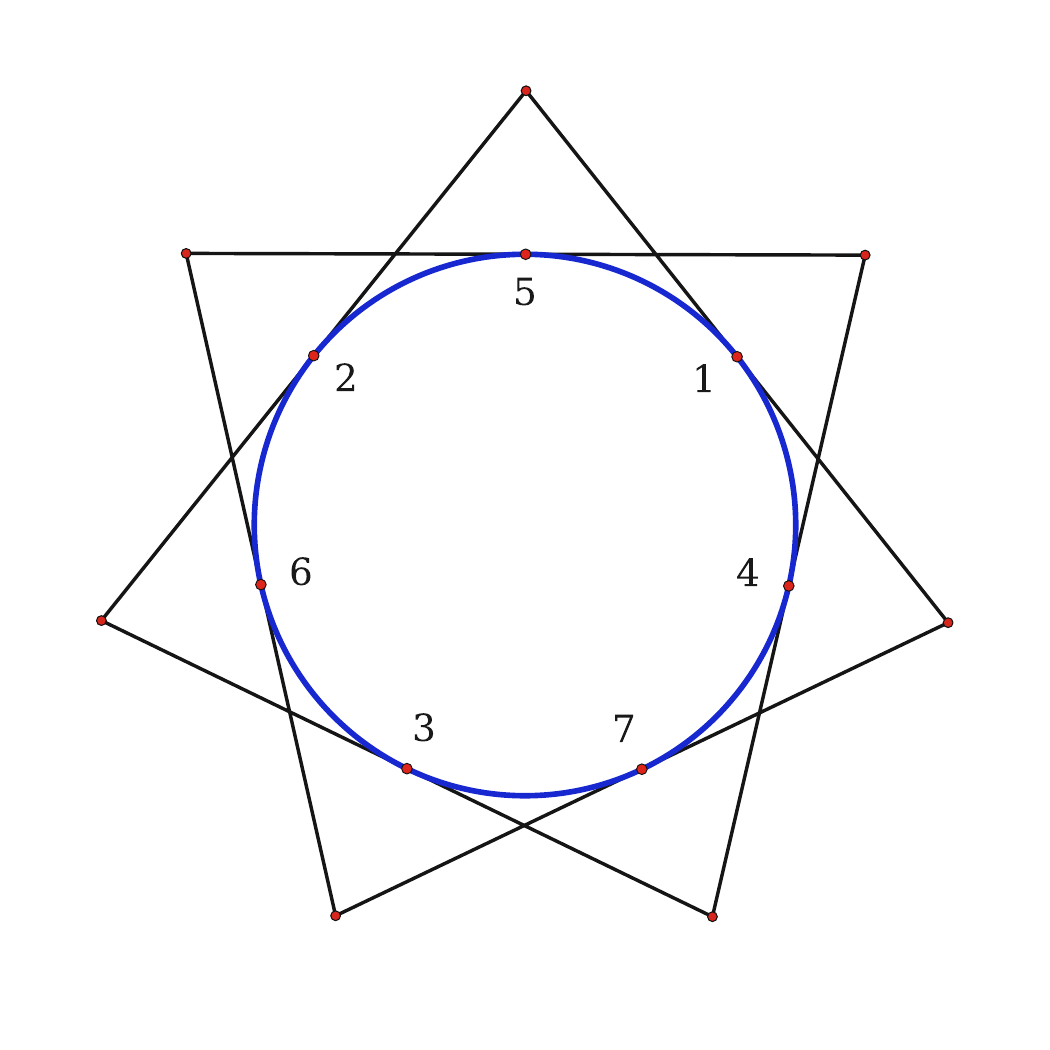}
    \caption{An element in $C(2,7)$, represented by a heptagon with winding number $2$.}
    \label{fig:6-2}
\end{figure}

\begin{proof}[Proof of Theorem~\ref{thm:2fix}]
We first take into account a possible cyclic symmetry of the \(q\)-tuple \((a_1,\ldots,a_q)\). This is needed in order to distinguish geometrically different polygons from different cyclic labelings of the same polygon. Indeed, if the tuple is invariant under a nontrivial cyclic shift, the same polygon may give
rise to several fixed points of \(\psi_{a_1,\ldots,a_q}\). Let \(d\) be the smallest positive integer such that $a_{i+d}=a_i$ for every \(i\), with indices understood modulo \(q\). Then \(d\mid q\);
write $q=md$. Since the \(q\)-tuple consists of \(m\) repetitions of the same block
and $\prod_{i=1}^q a_i=1$, we have
$\left(\prod_{i=1}^d a_i\right)^m=1$. Since all the factors are positive, it follows that $\prod_{i=1}^d a_i=1$. Set
\[
\Phi
:=
\psi_{a_d}\circ\cdots\circ\psi_{a_1} \Rightarrow
\Psi=\psi_{a_1,\ldots,a_q}=\Phi^m\, ,
\]
and \(\Phi\) preserves the area form $\omega_0=r\,dr\wedge d\alpha$. \\
\indent We compactify the phase cylinder $\mathcal A=\mathbb S\times[0,+\infty)$ by adding a circle at infinity. More precisely, using the coordinate $s=\frac{r}{1+r}$, we identify its compactification with $\widehat{\mathcal A} = \mathbb S\times[0,1]$. For every \(a>0\), the map \(\psi_a\) extends continuously to
\(\widehat{\mathcal A}\), and its restriction to the upper boundary is
\[
\widehat\psi_a(\alpha,1)
=
(\alpha+\pi,1)\, .
\]
Hence \(\Phi\) extends to a homeomorphism $\widehat\Phi: \widehat{\mathcal A}\longrightarrow\widehat{\mathcal A}$ whose dynamics on the two boundary components is
\[
\widehat\Phi(\alpha,0)=(\alpha,0),
\qquad
\widehat\Phi(\alpha,1)=(\alpha+d\pi,1)\, .
\]
\indent We next verify the strong intersection property required in
Theorem~\ref{thm:periodic_PB}. Let $\Gamma\subset\operatorname{int}(\widehat{\mathcal A})$ be an essential simple closed curve, and denote by \(A_\Gamma\) the compact subannulus bounded by \(\mathbb S\times\{0\}\) and
\(\Gamma\). Since \(\Gamma\) is contained in the interior of the compactified annulus, \(A_\Gamma\) has finite \(\omega_0\)-area. The map \(\Phi^m\) fixes the lower boundary and preserves \(\omega_0\); consequently,
\[
\Phi^m(A_\Gamma)=A_{\Phi^m(\Gamma)}
\qquad 
\text{and}
\qquad 
\operatorname{Area}(A_{\Phi^m(\Gamma)})
=
\operatorname{Area}(A_\Gamma)\, .
\]
Suppose that \(\Gamma\) and \(\Phi^m(\Gamma)\) had at most one point in common. Since two distinct essential simple closed curves in an annulus having at most one common point cannot cross, the corresponding subannuli are nested. Hence one of \(A_\Gamma\) and \(A_{\Phi^m(\Gamma)}\) is properly contained in the other. Since the difference contains a nonempty open set, this would give a strict inequality between their areas, a contradiction. If the two curves coincide, they have infinitely many common points. Therefore
\begin{equation}
\label{eq:strong_intersection_Phi}
\#\bigl(\Gamma\cap\Phi^m(\Gamma)\bigr)\geq2
\end{equation}
for every essential simple closed curve
\(\Gamma\subset\operatorname{int}(\widehat{\mathcal A})\). \\
\indent We now apply Theorem~\ref{thm:periodic_PB} to
\(\widehat\Phi\). Choose a lift
\[
\widetilde\Phi:
\mathbb R\times[0,1]
\longrightarrow
\mathbb R\times[0,1]\, 
\]
such that $\widetilde\Phi(\alpha,0)=(\alpha,0)$.
On the lower boundary,
\[
\widetilde\Phi^{\,m}_1(\alpha,0)-\alpha-2\pi p
=
-2\pi p<0\, ,
\]
whereas on the upper boundary,
\[
\widetilde\Phi^{\,m}_1(\alpha,1)-\alpha-2\pi p
=
md\pi-2\pi p
=
\pi(q-2p)>0\, ,
\]
because \(0<p<q/2\). Moreover, $\gcd(p,m)=1$, since \(m\mid q\) and \(\gcd(p,q)=1\). All the hypotheses of Theorem~\ref{thm:periodic_PB} are therefore satisfied. Hence \(\widehat\Phi\) possesses at least two distinct periodic orbits of period \(m\) and rotation number \(p/m\). These orbits lie in the interior of \(\widehat{\mathcal A}\), since the boundary rotation numbers are \(0\) and \(d/2\), whereas \(0<p/m<d/2\). Each iterate of \(\Phi\) corresponds to \(d\) successive applications
of the maps $\psi_{a_1},\ldots,\psi_{a_d}$. Thus an \(m\)-periodic orbit of \(\Phi\) corresponds to a trajectory closing after $md=q$ successive steps of the original sequence $\psi_{a_1},\ldots,\psi_{a_q}$, and its winding number is \(p\). It therefore determines a
\((q,p)\)-gon with the prescribed ratios $1:a_1,\ldots,1:a_q$. \\
\indent Finally, we check that the two periodic orbits obtained above give two distinct polygons also modulo cyclic relabeling. By the minimality
of \(d\), a cyclic shift preserves the ordered \(q\)-tuple \((a_1,\ldots,a_q)\) if and only if the number of shifted positions is
a multiple of \(d\). On the other hand, applying \(\Phi\) once amounts to moving the initial point forward by \(d\) consecutive sides of the polygon. Hence the different cyclic labelings of the same polygon which are compatible with the ordered tuple \((a_1,\ldots,a_q)\) are precisely the points belonging to a single periodic orbit of \(\Phi\). Therefore, two distinct periodic orbits of \(\Phi\) cannot arise from two different cyclic labelings of the same polygon. We conclude that there exist at least two distinct \((q,p)\)-gons with the prescribed ratios.
\end{proof}
\noindent It is also instructive to sketch a variational approach to the proof of Theorem~\ref{thm:2fix}; we refer to \cite[Proposition~4.1]{FT} for the details and the technical issues involved. For simplicity, assume that the ordered \(q\)-tuple \((a_1,\ldots,a_q)\) has no nontrivial cyclic symmetry; for instance, one may assume that the conformal factors \(a_i\) are pairwise distinct. This avoids the additional equivariant considerations arising from cyclic relabelings. Choose positive numbers \(b_1,\ldots,b_q\) such that
\[
a_i=\frac{b_{i+1}}{b_i},
\qquad i=1,\ldots,q\, ,
\]
where the indices are understood cyclically. Such a choice is possible precisely because $\prod_{i=1}^q a_i=1$. Notice that the \(b_i\)'s are determined up to multiplication by a common positive constant, which only rescales the functional below and hence does not affect its critical points. As before, parameterize \(\partial\Omega\) by the tangent direction \(\alpha\in\mathbb S\). Let \(C(p,q)\) be the space of \(q\)-tuples \((\alpha_1,\ldots,\alpha_q)\) satisfying
\begin{equation}
\label{eq:conf}
\alpha_i<\alpha_{i+1}<\alpha_i+\pi,
\qquad
\sum_{i=1}^q(\alpha_{i+1}-\alpha_i)=2\pi p\, ,
\end{equation}
with respect to the cyclic order on the circle. The space \(C(p,q)\) is an open smooth manifold diffeomorphic to
\(\mathbb S\times D^{q-1}\), where \(D^{q-1}\) denotes an open \((q-1)\)-dimensional cell. For every \(i\), the positive tangent ray at \(\alpha_i\) intersects
the negative tangent ray at \(\alpha_{i+1}\). These intersection points are the vertices of a possibly self-intersecting circumscribed \(q\)-gon with rotation number \(p/q\); see Figure~\ref{fig:6-2}. Consider the weighted area functional
\[
\mathcal H(\alpha_1,\ldots,\alpha_q)
=
\sum_{i=1}^q
\frac{S(\alpha_{i-1},\alpha_i)}{b_i^2}\, .
\]
By Proposition~\ref{first pro}$(v)$, its critical points on \(C(p,q)\) are precisely the circumscribed polygons whose sides are divided by
the corresponding tangency points in the prescribed ratios \(1:a_1,\ldots,1:a_q\). The only difficulty is that \(C(p,q)\) is noncompact. Its topological
boundary corresponds to configurations for which at least one of the inequalities in~\eqref{eq:conf} becomes an equality. The boundary analysis carried out in \cite[Proposition~4.1]{FT} shows that, after removing a sufficiently small neighborhood of this topological boundary, one obtains a compact manifold with boundary \(C_\varepsilon(p,q)\), homotopy equivalent to \(C(p,q)\), such that the gradient of \(\mathcal H\) points outward along \(\partial C_\varepsilon(p,q)\). In particular, no critical point is lost at the boundary, and the usual Lusternik--Schnirelmann argument applies to \(\mathcal H|_{C_\varepsilon(p,q)}\). Since
\[
C_\varepsilon(p,q)\simeq C(p,q)\simeq\mathbb S
\qquad 
\text{and} \qquad 
\operatorname{cat}(\mathbb S)=2\, ,
\]
the functional \(\mathcal H\) has at least two critical points. Under the simplifying assumption that the ordered tuple \((a_1,\ldots,a_q)\) has no nontrivial cyclic symmetry, these critical points cannot arise merely from two cyclic labelings of the same polygon. Hence they determine at least two distinct \((q,p)\)-gons with the prescribed ratios.

\subsection{Two notions of spectrum and a theorem by Poritsky}
\noindent Let $\Omega$ be a strictly convex domain and let $p,q\in\mathbb N$ satisfy
\begin{equation} \label{condizione p e q}
q\geq3,\qquad 0<p<\frac q2,\qquad \gcd(p,q)=1\, .
\end{equation}
Let $S_{q,p}(\Omega)$ be the set of tuples $(a_1,\ldots,a_q)\in\mathbb R_+^q$ such that the map $\psi_{a_1,\ldots,a_q}$ has a fixed point corresponding to a
$(q,p)$-gon. Moreover, let 
$$S'_{q,p}(\Omega) := \bigl\{a\in\mathbb R_+: (a,\ldots,a)\in S_{q,p}(\Omega)\bigr\}\, ,$$
which describes the $(q,p)$-periodic orbits of the single map $\psi_a$. We introduce two notions of spectrum. 
\begin{definition}
The ``conformal spectrum'' of $\Omega$ is given by
\[
S(\Omega) := \left\{S_{q,p}(\Omega): (q,p) \text{ as in (\ref{condizione p e q})}\right\}\, .
\]
The ``diagonal spectrum'' of $\Omega$ is given by
$$
S'(\Omega):= \left\{S'_{q,p}(\Omega): (q,p) \text{ as in (\ref{condizione p e q})}\right\}\, .
$$
\end{definition}

\noindent As an immediate consequence of Theorem~\ref{thm:2fix},
\[
\left\{
(a_1,\ldots,a_q)\in\mathbb R_+^q:
\prod_{i=1}^q a_i=1
\right\}
\subset S_{q,p}(\Omega)
\]
for every admissible pair $(q,p)$. For a circle, the radial coordinate after $q$ successive applications of $\psi_{a_1},\ldots,\psi_{a_q}$ is multiplied by $\prod_{i=1}^q a_i$; hence a fixed point in the exterior can exist only if $\prod_{i=1}^q a_i=1$. By affine equivariance, the same is true for every ellipse. Therefore, for an ellipse,
\[
S_{q,p}(\Omega)
=
\left\{
(a_1,\ldots,a_q)\in\mathbb R_+^q:
\prod_{i=1}^q a_i=1
\right\},
\qquad
S'_{q,p}(\Omega)=\{1\}\, .
\]

\begin{figure}[ht]
    \centering
    \begin{minipage}[t]{0.48\linewidth}
        \centering
        \begin{minipage}[c][4cm][c]{\linewidth}
            \centering
            \includegraphics[width=0.55\linewidth]{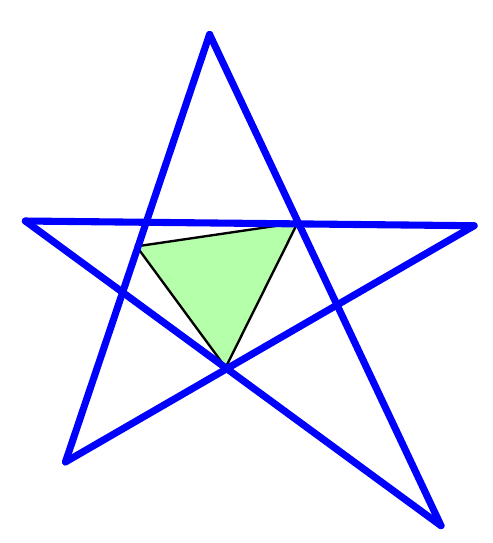}
        \end{minipage}
        \caption{An example showing that
        $S_{5,2}(\triangle)\neq\varnothing$.}
        \label{fig-spec}
    \end{minipage}
    \hfill
    \begin{minipage}[t]{0.48\linewidth}
        \centering
        \begin{minipage}[c][4cm][c]{\linewidth}
            \centering
            \includegraphics[width=0.65\linewidth]{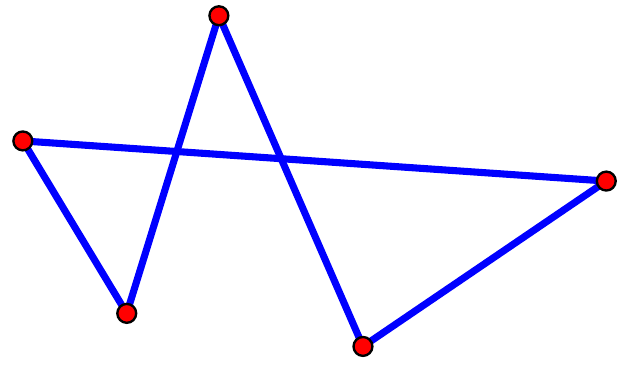}
        \end{minipage}
        \caption{A self-intersecting \((5,1)\)-polygon,
        up to isotopy.}
        \label{pent}
    \end{minipage}
\end{figure}

\begin{example}\label{ex:tri}
{\rm
The above definition also makes sense for convex polygons. Let $\Omega=\triangle$ be a triangle and $P$ be a circumscribed $(q,1)$-polygon about $\triangle$, with sides $e_1,\ldots,e_q$. Since all the conformal factors are positive, every side $e_i$ contains a vertex of $\triangle$ in its interior. \\
We first remark that
$$S_{3,1}(\triangle)=\mathbb R_+^3\, .$$ 
Indeed, fix $(a_1,a_2,a_3)\in\mathbb R_+^3$ and start with an arbitrary nondegenerate triangle $P$. On its three sides choose points which divide the corresponding sides in the prescribed ratios $1:a_1$, $1:a_2$, and $1:a_3$. These three points form another triangle $\triangle'$. Since any two nondegenerate triangles are affinely equivalent, there exists an affine transformation sending \(\triangle'\) to \(\triangle\). By the affine equivariance of the construction (Proposition~\ref{first pro}$(iv)$), the image of \(P\) is then a triangle circumscribed about \(\triangle\) whose sides are divided by the tangency points in the prescribed ratios. \\
We proceed by proving that 
$$S_{4,1}(\triangle) = \varnothing = S_{5,1}(\triangle)\, .$$ 
Suppose first that $q=4$. A $(4,1)$-orbit is a simple quadrilateral. Therefore, the same vertex of $\triangle$ cannot belong to the
interiors of two distinct sides; otherwise these two sides would intersect at an interior point, contradicting simplicity. Thus the four sides would have to contain four distinct vertices of
the table, which is impossible for $\triangle$. Thus $S_{4,1}(\triangle)=\varnothing$. \\
Let now $q=5$. If the $(5,1)$-polygon is simple, the same argument applies: its five sides would require five distinct vertices of the triangle. Otherwise, in the self-intersecting case, the \((5,1)\)-polygon has, up to isotopy, the configuration shown in Figure~\ref{pent}. A vertex of $\triangle$ can belong to the interiors of two different sides of the orbit only if those two sides intersect at that vertex. Hence, in the self-intersecting configuration just described, a vertex of the triangle can be shared by two sides only at one of the two double points. Even if the two double points are occupied by two vertices of $\triangle$, each of the two remaining sides must contain another vertex of the triangle. These two vertices must be distinct from each other and from those at the double points; otherwise an additional intersection would occur in the interiors of the corresponding sides. Consequently, such a configuration would require at least four distinct vertices of the table. Hence $S_{5,1}(\triangle)=\varnothing$. \\
On the contrary, see Figure~\ref{fig-spec}, it holds that
\[
S_{5,2}(\triangle)\neq\varnothing\,.
\]}
\end{example}

\begin{example}\label{ex:sym}
{\rm
Let $\Omega$ be a strongly convex domain with a $3$-fold rotational
symmetry. Take the  center of rotation as the origin. Then its support
function satisfies
\[
h(\alpha)=h\left(\alpha+\frac{2\pi}{3}\right).
\]
For every direction $\alpha\in\mathbb S$, the three corresponding
support lines form an origin-centered circumscribed equilateral
triangle. This triangle determines a conformal factor $a>0$ for which
$\psi_a$ has a $3$-periodic orbit, and hence
$a\in S'_{3,1}(\Omega)$. As recalled in~(\ref{diff1}), the parametrization of $\partial\Omega$
in terms of the support function is
\[
\gamma(\alpha)
=
\bigl(
h(\alpha)\cos\alpha-h'(\alpha)\sin\alpha,\,
h(\alpha)\sin\alpha+h'(\alpha)\cos\alpha
\bigr)\, .
\]
A direct computation gives
\[
a(\alpha)
=
\frac{\sqrt3\,h(\alpha)-h'(\alpha)}
     {\sqrt3\,h(\alpha)+h'(\alpha)}\, .
\]
Let
\[
M(\Omega)
:=
\max_{\alpha\in\mathbb S}\frac{h'(\alpha)}{h(\alpha)},
\qquad
m(\Omega)
:=
\min_{\alpha\in\mathbb S}\frac{h'(\alpha)}{h(\alpha)}\, .
\]
Since the function
\[
x\longmapsto\frac{\sqrt3-x}{\sqrt3+x}
\]
is decreasing on the relevant interval, we obtain
\[
\left[
\frac{\sqrt3-M(\Omega)}{\sqrt3+M(\Omega)},
\frac{\sqrt3-m(\Omega)}{\sqrt3+m(\Omega)}
\right]
\subset S'_{3,1}(\Omega)\, .
\]
For a disk one has $h'\equiv0$, and the above interval reduces to the single point $\{1\}$. Notice that the hypothesis of $3$-fold rotational symmetry, as well as the above support-function formula, is not affine invariant. The resulting dynamical statement, however, is affine invariant: by Proposition~\ref{first pro}$(iv)$, for every orientation-preserving affine transformation $A$,
\[
S'_{q,p}(A\Omega)=S'_{q,p}(\Omega).
\]
Thus the conclusion extends immediately to affine images of $3$-fold symmetric domains. In particular, since every ellipse is an affine image of a disk,
\[
S'_{3,1}(\Omega)=\{1\}
\]
for every ellipse. One should therefore not apply the above support-function formula directly to an ellipse: its derivation uses the identity
$h(\alpha+2\pi/3)=h(\alpha)$, which is not preserved by a general affine transformation.
}
\end{example}

\begin{remark}
The same construction can be adapted to domains with $k$-fold
rotational symmetry, $k>3$, and yields analogous information on
$S'_{k,1}(\Omega)$. More generally, it is natural to ask whether,
for every sufficiently smooth strictly convex domain $\Omega$ and
every pair $(q,p)$ satisfying (\ref{condizione p e q}), $S'_{q,p}(\Omega)\subset\mathbb R_+$
is connected, or equivalently an interval (possibly reduced to a single point).
\end{remark}

\noindent Regarding the spectrum $S_{3,1}(\Omega)$, H. Poritsky proved in Section~7 of \cite{PORI} a rigidity result which can be reformulated in the present language as follows.

\begin{theorem}\label{thm:Por}
Let $\Omega$ be a smooth strictly convex domain. Assume that
\[
(a,b,c)\in S_{3,1}(\Omega)
\quad\Longrightarrow\quad
abc=1\, .
\]
Then $\partial\Omega$ is an ellipse. Equivalently, if for every $a,b,c>0$ with $abc\neq1$ the map $\psi_{a,b,c}$ has no fixed point corresponding to a circumscribed
triangle, then $\partial\Omega$ is an ellipse.
\end{theorem}

\noindent Combined with Theorem~\ref{thm:2fix}, Poritsky's result says that
ellipses are characterized by
\[
S_{3,1}(\Omega)
=
\left\{(a,b,c)\in\mathbb R_+^3:abc=1\right\}.
\]

\noindent The case considered in \cite{PORI} involved negative values of some conformal factors, but the proof goes through for $a,b,c > 0$. For completeness, we present it here. 

\begin{proof}
Consider a circumscribed triangle $ABC$, touching $\partial\Omega$ at the points $R\in AB$, $P\in BC$, and $Q\in CA$; see
Figure~\ref{fig-Por}. The corresponding conformal factors are
\[
a=\frac{AR}{RB},\qquad
b=\frac{BP}{PC},\qquad
c=\frac{CQ}{QA}\, .
\]
Since $(a,b,c)\in S_{3,1}(\Omega)$, the hypothesis of the
theorem gives\[
\frac{AR}{RB}\cdot
\frac{BP}{PC}\cdot
\frac{CQ}{QA}=1\, .
\]
For a conic inscribed in a circumscribed triangle, the corresponding product of the three division ratios equals \(1\).

\begin{figure}[ht]
    \centering
    \includegraphics[width=0.4\linewidth]{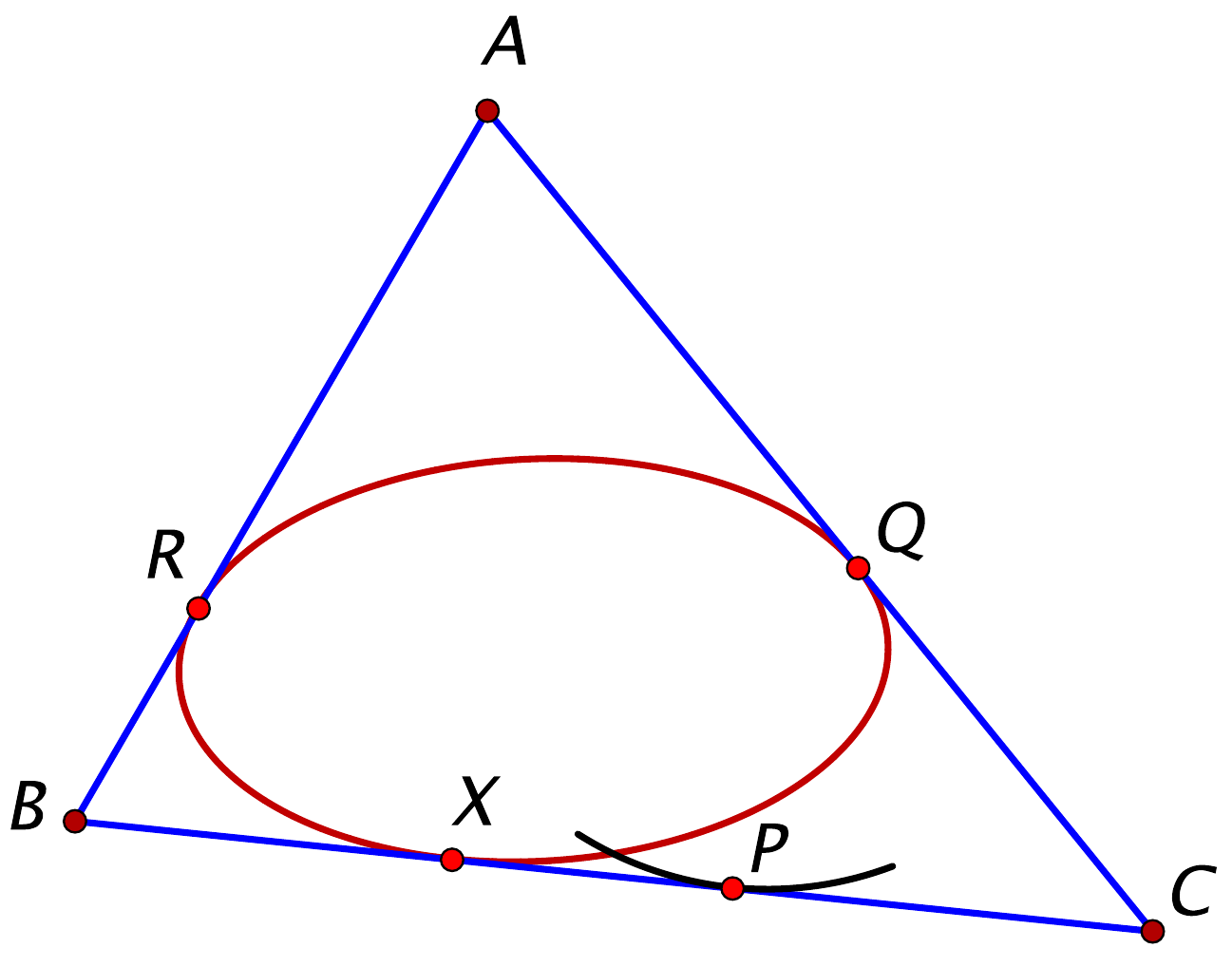}
    \caption{Proof of Theorem~\ref{thm:Por}.}
    \label{fig-Por}
\end{figure}

\noindent
We claim that the germ of $\partial\Omega$ at point $P$ is that of a conic. We first prove this local statement. Fix two points $Q,R\in\partial\Omega$, and let $\ell_Q$ and $\ell_R$ be the tangent lines to $\partial\Omega$ at $Q$ and $R$, respectively. Let $A=\ell_Q\cap\ell_R$. Consider the pencil of conics tangent to $\ell_R$ at $R$ and to $\ell_Q$ at $Q$. In a sufficiently small neighborhood of the arc of $\partial\Omega$ between $Q$ and $R$, these conics form a smooth one-dimensional foliation $\mathcal F$. Now let $P$ vary in this arc, and denote by $\ell_P$ the tangent line to $\partial\Omega$ at $P$. Set
\[
B=\ell_R\cap\ell_P,
\qquad
C=\ell_Q\cap\ell_P\, .
\]
There is a unique conic of the above pencil tangent to
$\ell_P$; let $X$ be its tangency point with $\ell_P=BC$. For this
conic, the classical relation for a circumscribed triangle gives
\[
\frac{AR}{RB}\cdot
\frac{BX}{XC}\cdot
\frac{CQ}{QA}=1\, .
\]
On the other hand, applying the hypothesis of the theorem to the circumscribed triangle determined by the three tangent lines $\ell_R,\ell_P,\ell_Q$, we have
\[
\frac{AR}{RB}\cdot
\frac{BP}{PC}\cdot
\frac{CQ}{QA}=1\, .
\]
Comparing the last two identities yields
\[
\frac{BX}{XC}=\frac{BP}{PC}\, ,
\]
and hence $X=P$. Thus, for every $P$ in the considered arc, the tangent line to $\partial\Omega$ at $P$ is also tangent at $P$ to the leaf of $\mathcal F$ passing through $P$. Therefore $\partial\Omega$ is everywhere tangent to the one-dimensional foliation $\mathcal F$ on this arc. It follows that this arc of $\partial\Omega$ is contained in a single leaf of $\mathcal F$, and hence coincides locally with a conic. We have therefore proved that the germ of $\partial\Omega$ at every point is the germ of a conic. Since $\partial\Omega$ is connected, these local conics must coincide: indeed, two neighboring local representations overlap along a nontrivial arc, and two conics agreeing on such an arc are identical. Consequently the whole curve $\partial\Omega$ is a single conic. Since $\Omega$ is bounded and strictly convex, this conic is an ellipse.
\end{proof}

\section{Variable conformal ratio in the circle} \label{sec:penultima}

\begin{figure}[ht]
    \centering
    \includegraphics[width=0.3\linewidth]{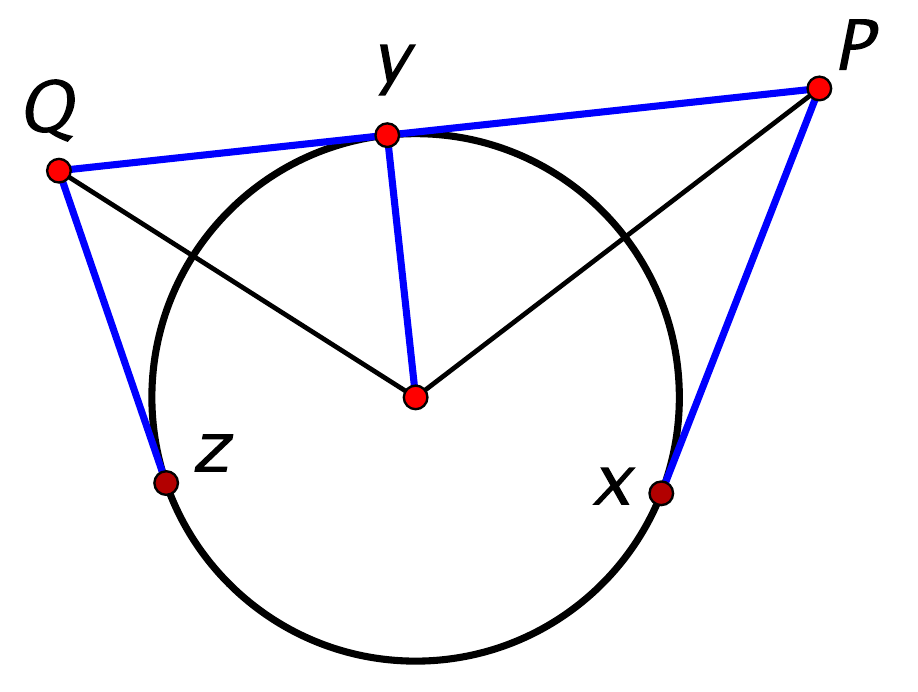}
    \caption{The coordinates and the map.}
    \label{circle}
\end{figure}

In this section we consider the unit circle and allow the conformal factor to depend on the tangency point. We first identify an invariant area form for the resulting map. We then discuss an analogue of the Ivrii problem for period three and, under a zero-average condition on the logarithm of the conformal factor, obtain an exact symplectic monotone twist formulation. Finally, under an additional symmetry, we study the dynamics at infinity and prove the existence of essential invariant curves arbitrarily far from the table. \\
~\newline
\noindent Parametrize the unit circle by angles in $[0,2\pi)$, and let $f$ be a positive, smooth, $2\pi$-periodic function. Given a point $P$ outside of the circle, draw two tangents to it and let $x$ and $y$ be the coordinates of these tangency points, taken in the order given by the counterclockwise orientation of the circle. We use $(x,y)$ as the coordinates of $P$ and we denote by $y-x$ the oriented angle from $x$ to $y$. Referring to Figure~\ref{circle}, let
\[
\psi_f:P\mapsto Q
\]
be the conformal outer billiard map with conformal factor $f(y)$.

\begin{remark}\label{rotazioni sui bordi}
The phase space can be identified with
\[
\mathcal A
=
\{(x,y)\in\mathbb R^2:0<y-x<\pi\}/(2\pi\mathbb Z)\, ,
\]
where the diagonal corresponds to the boundary of the billiard table and $y-x=\pi$ to infinity. The map $\psi_f$ extends continuously to the compactification of $\mathcal A$. On the lower boundary it is the identity, whereas on the upper boundary it is the antipodal rotation. More precisely, for a suitable lift,
\[
\tilde \psi_f(x,x)=(x,x),
\qquad
\tilde\psi_f(x,x+\pi)=(x+\pi,x+2\pi)\, ,
\]
with corresponding rotation numbers $0$ and $1/2$.
\end{remark}

\begin{remark}
The construction is affine equivariant. Hence all the dynamical statements below extend to ellipses after changing the function $f$ by the affine conjugacy. Notice that the Euclidean angular parameter is not preserved by an affine transformation. Thus, if \(A\) maps the circle to an ellipse, the corresponding conformal factor is defined by $\tilde f\bigl(A(\cos y,\sin y)\bigr)=f(y)$, and in general it is not given by the same function \(f\) of the Euclidean angular coordinate on the ellipse.
\end{remark}

\begin{lemma}\label{lm:circ}
$\psi_f:P\mapsto Q$ if and only if
\begin{equation}\label{eq:circ}
\tan\left(\frac{z-y}{2}\right)
=
f(y)\tan\left(\frac{y-x}{2}\right).
\end{equation}
\end{lemma}

\begin{proof}
Since
\[
|Py|
=
\tan\left(\frac{y-x}{2}\right),
\qquad
|Qy|
=
\tan\left(\frac{z-y}{2}\right),
\]
the result follows.
\end{proof}

\begin{theorem}\label{thm:area}
The differential $2$-form
\begin{equation} \label{diff two form}
\eta
:=
\frac{dx\wedge dy}{\sin(y-x)}
\end{equation}
is invariant under the map $\psi_f$.
\end{theorem}

\begin{figure}
    \centering
\usetikzlibrary{angles,quotes,calc}
\begin{tikzpicture}[scale=2, >=stealth]

\def\ph{25}
\def\th{32}
\def\R{1}

\coordinate (O) at (0,0);
\coordinate (X) at (1.35,0);
\coordinate (P) at
  ({sec(\th)*cos(\ph)},{sec(\th)*sin(\ph)});
\coordinate (M) at ({cos(\ph-\th)},{sin(\ph-\th)});
\coordinate (N) at ({cos(\ph+\th)},{sin(\ph+\th)});

\draw[thick] (O) circle (1);
\draw[thick,blue!70!black] (M)--(P)--(N);

\draw[dashed,gray] (O)--(M) (O)--(N);
\draw[thick,red!70!black] (O)--(P);
\draw[gray,->] (O)--(X);

\pic[draw, "$\theta$", angle radius=0.35cm,
     angle eccentricity=1.35] {angle=M--O--P};
\pic[draw, "$\theta$", angle radius=0.48cm,
     angle eccentricity=1.3] {angle=P--O--N};
\pic[draw, "$\varphi$", angle radius=0.7cm,
     angle eccentricity=1.25] {angle=X--O--P};

\fill (O) circle (0.8pt) node[below left] {$O$};
\fill (P) circle (0.8pt) node[above right] {$P$};
\fill (M) circle (0.8pt) node[right] {$x$};
\fill (N) circle (0.8pt) node[above right] {$y$};

\node[blue!70!black,below right] at ($(M)!0.55!(P)$)
  {$\rho$};
\node[blue!70!black,above right] at ($(N)!0.55!(P)$)
  {$\rho$};
\end{tikzpicture}
    \caption{The point $P$ is the intersection of the tangents to the unit circle at the points 
with angular coordinates $x=\varphi-\theta$ and $y=\varphi+\theta$.  The two tangent segments have length $\rho=\tan\theta$.}
\label{fig:placeholder}
\end{figure}
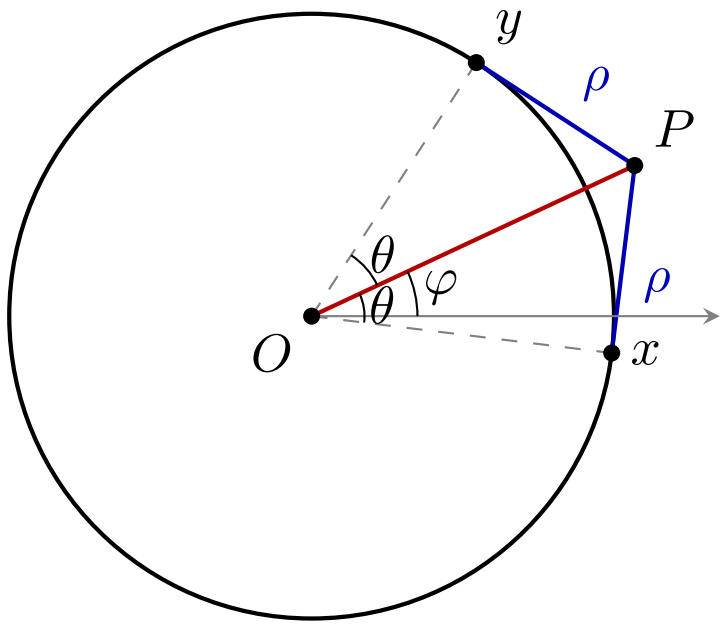

\begin{proof} Take the exterior derivative of equation~\eqref{eq:circ} and take the wedge product with $dy$ to obtain
\[
\frac{dy\wedge dz}
{\cos^2\left(\frac{z-y}{2}\right)}
=
f(y)
\frac{dx\wedge dy}
{\cos^2\left(\frac{y-x}{2}\right)}\, .
\]
Expressing $f(y)$ from~\eqref{eq:circ} and substituting it into the
previous identity gives
\[
\frac{dx\wedge dy}{\sin(y-x)}
=
\frac{dy\wedge dz}{\sin(z-y)}\, ,
\]
as required.
\end{proof}
\noindent It will be useful throughout this section to introduce
\[
\theta:=\frac{y-x}{2},
\qquad
\varphi:=\frac{x+y}{2},
\qquad
\rho:=\tan\theta\, .
\]
Geometrically, $\rho$ is the length of either tangent segment from
$P$ to the unit circle, see Figure \ref{fig:placeholder}. If $P=(p_1,p_2)$ and
$r=|P|$, then
\[
r^2=1+\rho^2.
\]
This technical lemma will be useful in the sequel. 
\begin{lemma}\label{lem:eta-coordinates}
The next identities hold. 
\[
\eta
=
\frac{d\varphi\wedge d\rho}{\rho}
=
\frac{dx\wedge d\rho}{\rho}\, .
\]
Moreover, in Cartesian coordinates $P=(p_1,p_2)$,
\[
\eta
=
-\frac{dp_1\wedge dp_2}{p_1^2+p_2^2-1}\, .
\]
Equivalently, in polar coordinates $P = r(\cos \varphi, \sin \varphi)$,
\[
\eta
=
-\frac{r\,dr\wedge d\varphi}{r^2-1}\, .
\]
In particular, if $\omega_0:=dp_1\wedge dp_2$ denotes the standard Euclidean area form, then 
$$\omega_0=-\rho^2\eta\, .$$ 
Finally,
\[
\eta
=
-d\bigl((\log\rho)\,dx\bigr)\, .
\]
\end{lemma}

\begin{proof}
We have $dx=d\varphi-d\theta$ and $dy=d\varphi+d\theta$, and hence $dx\wedge dy = 2\,d\varphi\wedge d\theta$. Moreover,
\[
\sin(y-x)
=
\sin(2\theta)
=
\frac{2\tan\theta}{1+\tan^2\theta}
=
\frac{2\rho}{1+\rho^2}\, ,
\]
while $d\rho=(1+\rho^2)\,d\theta$. Therefore
\[
\eta
=
\frac{dx\wedge dy}{\sin(y-x)}
=
\frac{d\varphi\wedge d\rho}{\rho}.
\]
Since $dx=d\varphi-d\theta$ and $d\theta$ is proportional to $d\rho$, we also have $dx\wedge d\rho=d\varphi\wedge d\rho$, which proves
\[
\eta
=
\frac{dx\wedge d\rho}{\rho}\, .
\]
The point $P$ is the intersection of the tangent lines to the unit
circle at the points of angular coordinates $x$ and $y$. Thus
\[
P
=
\frac{1}{\cos\theta}
(\cos\varphi,\sin\varphi) \Rightarrow
r=|P|=\frac{1}{\cos\theta}\, .
\]
Since $\rho=\tan\theta$, it follows that
\[
r^2
=
\frac{1}{\cos^2\theta}
=
1+\tan^2\theta
=
1+\rho^2\, .
\]
In polar coordinates, $P = (p_1,p_2) = r(\cos\varphi, \sin\varphi)$, we have
$dp_1 \wedge dp_2 = r dr\wedge d\varphi$. Differentiating $r^2=1+\rho^2$ gives
$r dr=\rho d\rho$. Hence
\[
dp_1\wedge dp_2
=
\rho\,d\rho\wedge d\varphi
=
-\rho^2\eta\, .
\]
Since $\rho^2=r^2-1=p_1^2+p_2^2-1$, we obtain
\[
\eta
=
-\frac{dp_1\wedge dp_2}
{p_1^2+p_2^2-1}\, .
\]
Equivalently,
\[
\eta
=
-\frac{r\,dr\wedge d\varphi}{r^2-1}
=
\frac{r\,d\varphi\wedge dr}{r^2-1}\, .
\]
Finally,
\[
\eta
=
\frac{dx\wedge d\rho}{\rho}
=
dx\wedge d(\log\rho) \Rightarrow
d\bigl((\log\rho)\,dx\bigr)
=
d(\log\rho)\wedge dx
=
-\eta\, ,
\]
and hence
\[
\eta
=
-d\bigl((\log\rho)\,dx\bigr)\, .
\]
\end{proof}

\noindent
This lemma also gives a useful geometric interpretation of the invariance established in Theorem~\ref{thm:area}. On the one hand, in the coordinates $(x,\rho)$ introduced above, the outer billiard map $\psi=\psi_1$ preserves both $\rho$ and the Euclidean area form $\omega_0$. Since $\omega_0=-\rho^2\eta$,
it follows that $\psi$ preserves $\eta$. On the other hand, the map
\[
R_f:(x,\rho)\longmapsto (x,f(x)\rho)
\]
also preserves $\eta$, because
\[
R_f^*\left(\frac{dx\wedge d\rho}{\rho}\right)
=
\frac{dx\wedge d(f(x)\rho)}{f(x)\rho}
=
\frac{dx\wedge d\rho}{\rho}\, .
\]
If $\psi(x,\rho)=(y,\rho)$, then $\psi_f(x,\rho)=(y,f(y)\rho)$, and hence $\psi_f=R_f\circ\psi$. Therefore
\[
\psi_f^*\eta
=
\psi^*(R_f^*\eta)
=
\psi^*\eta
=
\eta\, .
\]

\noindent
Note that $\eta$ blows up at both boundary components
$y=x$ and $y-x=\pi$. In particular, the total $\eta$-area of the
phase space is infinite. Moreover, it seems natural to ask whether an
analogous invariant area form exists when the table is not an ellipse.

\subsection{An Ivrii-type question for period $3$}

The Ivrii conjecture asserts that the set of periodic billiard points has measure zero. There are many results toward this conjecture, both for inner and outer billiards; see \cite{Tab1995,genin2007configuration,tumanov2020scarcity,sharipova2025ivrii} for outer billiards. Here we prove a topological analogue for period three: the set of $3$-periodic points has empty interior. Since empty interior does not imply measure zero, Theorem~\ref{thm:Ivr} should be regarded as a first analogue of the Ivrii phenomenon in this setting.

\begin{figure}[ht]
    \centering
    \includegraphics[width=0.35\linewidth]{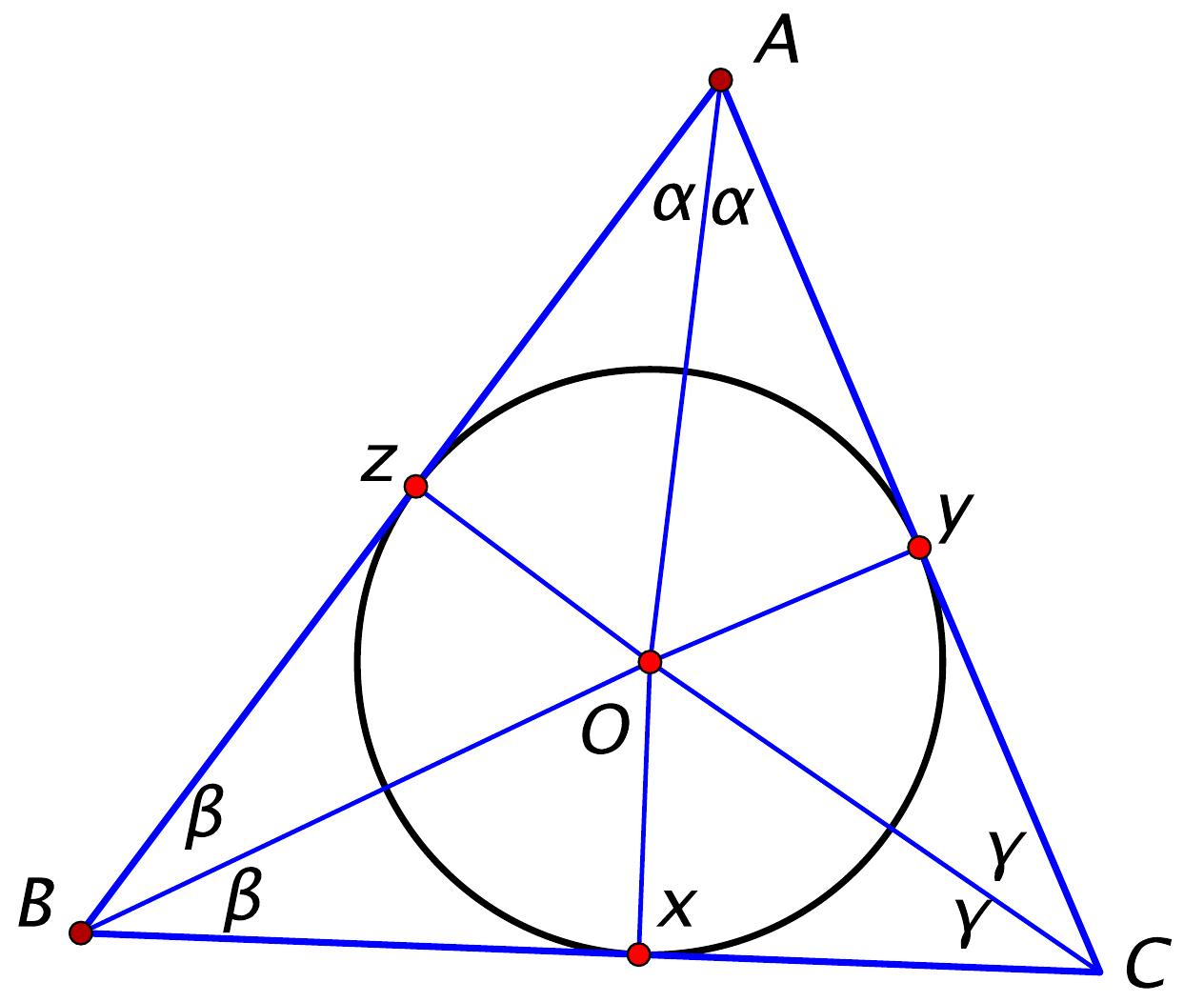}
    \caption{To Theorem~\ref{thm:Ivr}.}
    \label{Ivr}
\end{figure}

\begin{theorem}\label{thm:Ivr}
The set of $3$-periodic points of $\psi_f$ has empty interior in the
phase space.
\end{theorem}

\begin{proof}
Let $ABC$ be a $3$-periodic orbit. We use the notation in
Figure~\ref{Ivr}. One has
\[
\alpha=\frac{\pi}{2}-\frac{z-y}{2},
\qquad
\beta=\frac{\pi}{2}-\frac{x-z}{2},
\qquad
\gamma=\frac{\pi}{2}-\frac{y-x}{2}\, ,
\]
and
\[
f(x)=\frac{\tan\beta}{\tan\gamma},
\qquad
f(y)=\frac{\tan\gamma}{\tan\alpha},
\qquad
f(z)=\frac{\tan\alpha}{\tan\beta}\, .
\]
\noindent Assume that there is an open neighborhood of $ABC$ consisting of
$3$-periodic orbits. Then, for sufficiently small $|t|$, we can move
point $x$ to $x+2t$, keeping point $z$ fixed, and obtaining a
$3$-periodic orbit. Likewise, we can move point $x$ to
$x'=x+2t$, keeping point $y$ fixed, and obtaining a $3$-periodic
orbit. In each of these two cases, we calculate the conformal factor
at point $x'$, and the result must be the same. Equating these two
functions of $t$ yields a contradiction.

\noindent
\textbf{Case 1:} $z$ is fixed. Then
\[
\beta'
=
\frac{\pi}{2}-\frac{x+2t-z}{2}
=
\beta-t
\]
and
\[
f(z)
=
\frac{\tan\alpha}{\tan\beta}
=
\frac{\tan\alpha'}{\tan\beta'} \Rightarrow
\tan\alpha'
=
\frac{\tan\beta'\tan\alpha}{\tan\beta}\, .
\]
Since
\[
\alpha+\beta+\gamma=\frac{\pi}{2}\, ,
\]
we have
\[
\cot\gamma'
=
\tan(\alpha'+\beta')
=
\frac{\tan\alpha'+\tan\beta'}
     {1-\tan\alpha'\tan\beta'}
=
\frac{
\tan\beta'(\tan\alpha+\tan\beta)
}{
\tan\beta-\tan^2\beta'\tan\alpha
}\, .
\]
It follows that
\[
f(x')
=
\frac{\tan\beta'}{\tan\gamma'}
=
\frac{
\tan^2\beta'(\tan\alpha+\tan\beta)
}{
\tan\beta-\tan^2\beta'\tan\alpha
}\, .
\]

\noindent
\textbf{Case 2:} $y$ is fixed. Analogous calculations yield
\[
\gamma'=\gamma+t
\]
and
\[
f(x')
=
\frac{
\tan\gamma-\tan^2\gamma'\tan\alpha
}{
\tan^2\gamma'(\tan\alpha+\tan\gamma)
}\, .
\]
Thus
\begin{equation}\label{eq:confs}
\frac{
\tan^2\beta'(\tan\alpha+\tan\beta)
}{
\tan\beta-\tan^2\beta'\tan\alpha
}
=
\frac{
\tan\gamma-\tan^2\gamma'\tan\alpha
}{
\tan^2\gamma'(\tan\alpha+\tan\gamma)
}
\end{equation}
identically in $t$. \\
Set $\tan t=\tau$. One has
\[
\tan\beta'
=
\frac{\tan\beta-\tau}{1+\tau\tan\beta},
\qquad
\tan\gamma'
=
\frac{\tan\gamma+\tau}{1-\tau\tan\gamma}\, .
\]
To simplify notation, let
\[
\tan\alpha=a,
\qquad
\tan\beta=b,
\qquad
\tan\gamma=c\, .
\]
Substituting the above formulas into~\eqref{eq:confs} and clearing
denominators gives the polynomial identity
\begin{equation}\label{eq:pol}
(b-\tau)^2(c+\tau)^2(a+b)(a+c)
-
[b(1+b\tau)^2-a(b-\tau)^2]
[c(1-c\tau)^2-a(c+\tau)^2]
=
0\, .
\end{equation}
The left-hand side of~\eqref{eq:pol} factors as
\[
-(1+\tau^2)(A\tau^2+B\tau+C)\, ,
\]
where
\[
\begin{aligned}
A&=b^3c^3-bc-a(b^3+b+c^3+c),\\
B&=-2bc(b-c)(ab+ac+bc-1),\\
C&=-bc(bc+1)(ab+ac+bc-1)\, .
\end{aligned}
\]
Since $\alpha+\beta+\gamma=\frac{\pi}{2}$,
we have
\[
a
=
\tan\alpha
=
\frac{1-\tan\beta\tan\gamma}
     {\tan\beta+\tan\gamma}
=
\frac{1-bc}{b+c}\, .
\]
Substitution gives
\[
C=0,
\qquad
B=0,
\qquad
A=(bc-1)(1+b^2)(1+c^2)\, .
\]
Since~\eqref{eq:pol} holds for all sufficiently small $\tau$, we must
have $A=0$. Hence
\[
\tan\beta=\cot\gamma \Rightarrow
\beta+\gamma=\frac{\pi}{2}\, ,
\]
and therefore $\alpha=0$, a contradiction.
\end{proof}

\begin{conjecture}
{\textit{For every period $q\geq3$, the set of $q$-periodic points of $\psi_f$ has measure zero in the phase space.}}
\end{conjecture}

\subsection{An exact symplectic variational formulation}

In this subsection, we investigate when $\psi_f$ admits a generating function $L(x,y)$ such that
\[
\psi_f(x,y)=(y,z)
\]
if and only if
\begin{equation}\label{eq:dL}
L_2(x,y)+L_1(y,z)=0\, .
\end{equation}
Here the subscript $i=1,2$ denotes the $i$-th partial derivative. Assume that such a generating function $L$ exists. Then, taking the differential of~\eqref{eq:dL} and taking the wedge product with $dy$, we obtain the invariant differential form
\[
\omega_L
=
L_{12}(x,y)\,dx\wedge dy
=
L_{12}(y,z)\,dy\wedge dz\, .
\]
Moreover,
\[
\omega_L
=
-d\bigl(L_1(x,y)\,dx\bigr)\, ,
\]
and~\eqref{eq:dL} gives
\[
L_1(x,y)\,dx
-
L_1(y,z)\,dy
=
L_1(x,y)\,dx+L_2(x,y)\,dy
=
dL\, .
\]
Thus, whenever such a generating function exists, the corresponding map is exact symplectic. We refer to \cite{Ve} for this formalism.

\begin{theorem}\label{thm:Lagr}
Assume that
\[
\int_0^{2\pi}\log f(y)\,dy=0\, .
\]
Equivalently,
\[
f(y)=e^{g'(y)}
\]
for a smooth $2\pi$-periodic function $g$. Let $F$ be a primitive of $\log\tan u$ on $(0,\pi/2)$. Then $\psi_f$ has the generating
function
\begin{equation}\label{elle}
L(x,y)
=
F\left(\frac{y-x}{2}\right)
+
\frac12\,g(y)\, .
\end{equation}
In particular, $\psi_f$ is an exact symplectic monotone twist map on the open annulus $\mathcal A$.
\end{theorem}

\begin{proof}
On the one hand, taking the logarithm in~\eqref{eq:circ} gives
\begin{equation}\label{eq:rew}
\log\tan\left(\frac{z-y}{2}\right)
=
g'(y)
+
\log\tan\left(\frac{y-x}{2}\right).
\end{equation}
On the other hand, from~\eqref{elle},
\[
L_1(x,y)
=
-\frac12
\log\tan\left(\frac{y-x}{2}\right),
\]
and
\[
L_2(x,y)
=
\frac12
\log\tan\left(\frac{y-x}{2}\right)
+
\frac12g'(y)\, .
\]
Therefore~\eqref{eq:rew} is precisely
\[
L_2(x,y)+L_1(y,z)=0\, .
\]
Moreover, for $0<y-x<\pi$,
\[
L_{12}(x,y)
=
-\frac{1}{4}
\frac{1}{
\tan\left(\frac{y-x}{2}\right)
\cos^2\left(\frac{y-x}{2}\right)}
=
-\frac{1}{2\sin(y-x)}
<0\, .
\]
Hence the generating function satisfies the monotone twist condition.
\end{proof}

\noindent
The invariant symplectic form associated with the generating function
is
\[
\omega_L
=
L_{12}(x,y)\,dx\wedge dy
=
-\frac12\,\eta\, .
\]
Thus Theorem~\ref{thm:Lagr} also recovers the invariant form of Theorem~\ref{thm:area}. The orbits of $\psi_f$ are critical points of the formal action
functional
\[
\sum_{i\in\mathbb Z}
\left[
F\left(\frac{x_{i+1}-x_i}{2}\right)
+
\frac12 g(x_{i+1})
\right]\, .
\]
Thus standard variational theory for exact monotone twist maps gives, for every rotation number in $(0,1/2)$, a Birkhoff minimizing
orbit. For every rational rotation number $p/q\in(0,1/2)$, one obtains at least two geometrically distinct $(q,p)$-periodic orbits; one is
minimizing, while the second one is in general of minimax type and need not be minimizing. See, for example, \cite[Theorem~1.3.4]{siburg}.

\subsection{The second iterate at infinity}

In the rest of this section we assume that the positive smooth
$2\pi$-periodic function $f$ satisfies
\begin{equation}\label{add}
f(x)f(x+\pi)=1
\qquad
\text{for every }x\, .
\end{equation}
Equivalently,
\[
\log f(x+\pi)=-\log f(x)\, .
\]
In particular,
\[
\int_0^{2\pi}\log f(x)\,dx=0\, .
\]
\noindent We first describe the asymptotic behavior of $\psi_f^2$ at infinity. 

\begin{theorem}\label{HAM}
Assume that $f$ satisfies~\eqref{add}. In the coordinates
$(x,\rho)$ introduced above, the second iterate satisfies
\[
\psi_f^2(x,\rho)
=
\left(
x-\frac{2(1+f(x))}{\rho}+O(\rho^{-2}),
\quad
\rho-2f'(x)+O(\rho^{-1})
\right),
\qquad
\rho\to+\infty\, ,
\]
where the first coordinate is taken modulo $2\pi$ and both estimates are uniform in $x$.
Let
\[
H(x,\rho)
=
\frac{2(1+f(x))}{\rho}\, .
\]
With respect to the invariant symplectic form $\eta=\frac{dx\wedge d\rho}{\rho}$, let $X_H$ be defined by $\iota_{X_H}\eta=dH$, and let $\Phi_H^t$ denote its flow. Then
\[
\psi_f^2(x,\rho)-\Phi_H^1(x,\rho)
=
\bigl(O(\rho^{-2}),O(\rho^{-1})\bigr)
\]
uniformly in $x$, using the lifts of the two maps whose angular displacements tend to zero as $\rho\to+\infty$.
\end{theorem}

\begin{proof}
Consider Figure~\ref{far}.

\begin{figure}[ht]
    \centering
    \includegraphics[width=0.55\linewidth]{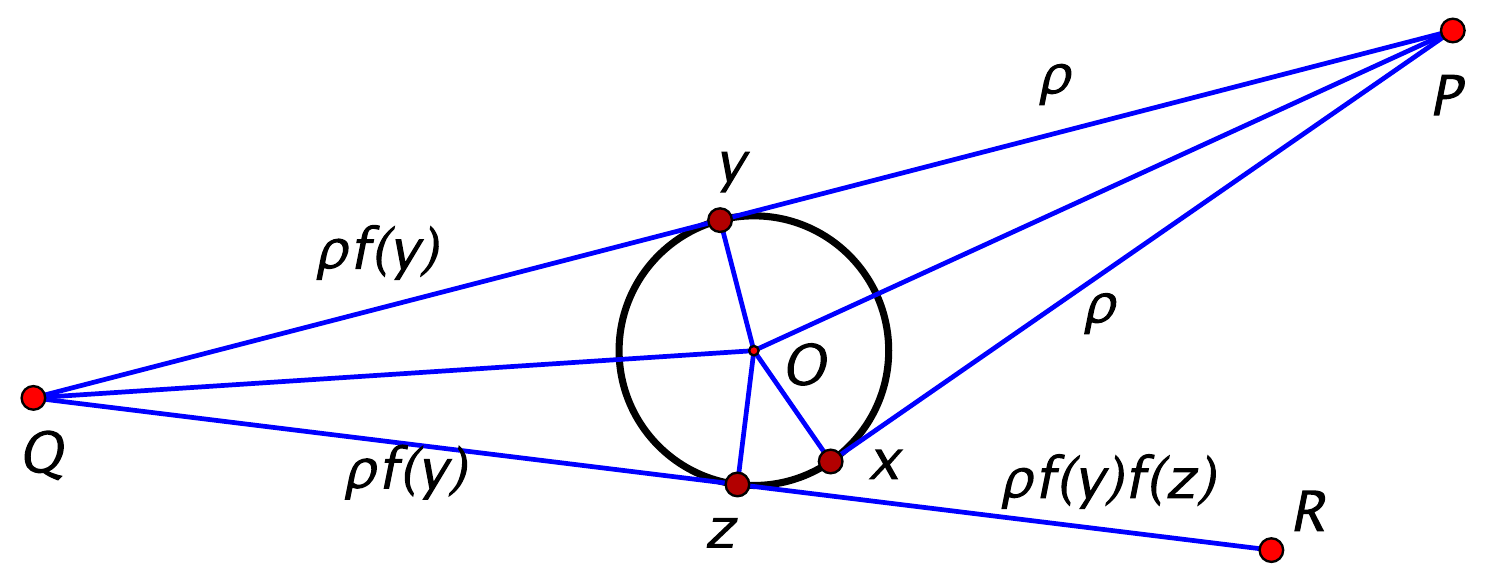}
    \caption{$\psi_f^2:P=(x,\rho)\mapsto
    Q=(z,\rho f(y)f(z))$.}
    \label{far}
\end{figure}
\noindent Set
\[
\angle OPx=\angle OPy=\varepsilon,
\qquad
\angle OQy=\angle OQz=\delta\, .
\]
Then
\[
\rho\tan\varepsilon=1,
\qquad
\rho f(y)\tan\delta=1\, ,
\]
and
\[
y=x+\pi-2\varepsilon,
\qquad
z=y+\pi-2\delta\, .
\]
Hence, for the lift of $\psi_f^2$ whose angular displacement tends to
zero at infinity,
\[
x_2=z-2\pi
=
x-2(\varepsilon+\delta),
\qquad
\rho_2=\rho f(y)f(z)\, .
\]
\noindent Differentiating~\eqref{add} gives
\[
f'(x+\pi)
=
-\frac{f'(x)}{f(x)^2}.
\]
Since $
\tan\varepsilon=\frac1\rho$,
we have $\varepsilon
=
\frac1\rho+O(\rho^{-3})$. 
Moreover,
\[
y
=
x+\pi-\frac{2}{\rho}
+
O(\rho^{-3})\, ,
\]
and therefore
\[
f(y)
=
\frac1{f(x)}
+
\frac{2f'(x)}{f(x)^2\rho}
+
O(\rho^{-2})\, .
\]
It follows that
\[
\frac{1}{\rho f(y)}
=
\frac{f(x)}{\rho}
+
O(\rho^{-2}) \Rightarrow
\delta
=
\frac{f(x)}{\rho}
+
O(\rho^{-2})\, .
\]
Consequently,
\[
x_2
=
x-\frac{2(1+f(x))}{\rho}
+
O(\rho^{-2})\, .
\]
For the radial coordinate,
\[
z
=
x-2(\varepsilon+\delta)
=
x-\frac{2(1+f(x))}{\rho}
+
O(\rho^{-2})\, ,
\]
so that
\[
f(z)
=
f(x)
-
2(\varepsilon+\delta)f'(x)
+
O(\rho^{-2})\, .
\]
Combining this with the expansion of $f(y)$ gives
\[
\rho_2
=
\rho f(y)f(z)
=
\rho-2f'(x)+O(\rho^{-1})\, .
\]
All the estimates are uniform in $x$, since $f$ is smooth, periodic, and bounded away from zero. \\
We now compare the above expansion with the Hamiltonian flow. Since $\eta=\frac{dx\wedge d\rho}{\rho}$, $\iota_{X_H}\eta=dH$
gives
\[
X_H
=
\rho H_\rho\,\partial_x
-
\rho H_x\,\partial_\rho\, .
\]
Then, for $H(x,\rho)=\frac{2(1+f(x))}{\rho}$, we obtain
\[
X_H
=
-\frac{2(1+f(x))}{\rho}\,\partial_x
-
2f'(x)\,\partial_\rho\, .
\]
This agrees exactly with the leading-order terms in the expansion of \(\psi_f^2\). To compare with the time-one map of the Hamiltonian flow, observe that uniformly for
$0\leq t\leq1$, a solution starting at $(x,\rho)$ with $\rho$
sufficiently large satisfies
\[
x(t)-x=O(\rho^{-1}),
\qquad
\rho(t)-\rho=O(1)\, .
\]
Along such a solution, the angular component of $X_H$ differs from its initial value by $O(\rho^{-2})$, whereas the radial component differs by $O(\rho^{-1})$. Integrating over $0\leq t\leq1$ gives
\[
\Phi_H^1(x,\rho)
=
\left(
x-\frac{2(1+f(x))}{\rho}+O(\rho^{-2}),
\quad
\rho-2f'(x)+O(\rho^{-1})
\right)\, .
\]
Comparison with the expansion of $\psi_f^2$ completes the proof.
\end{proof}

\begin{figure}[ht]
    \centering
    \includegraphics[width=0.30\linewidth]{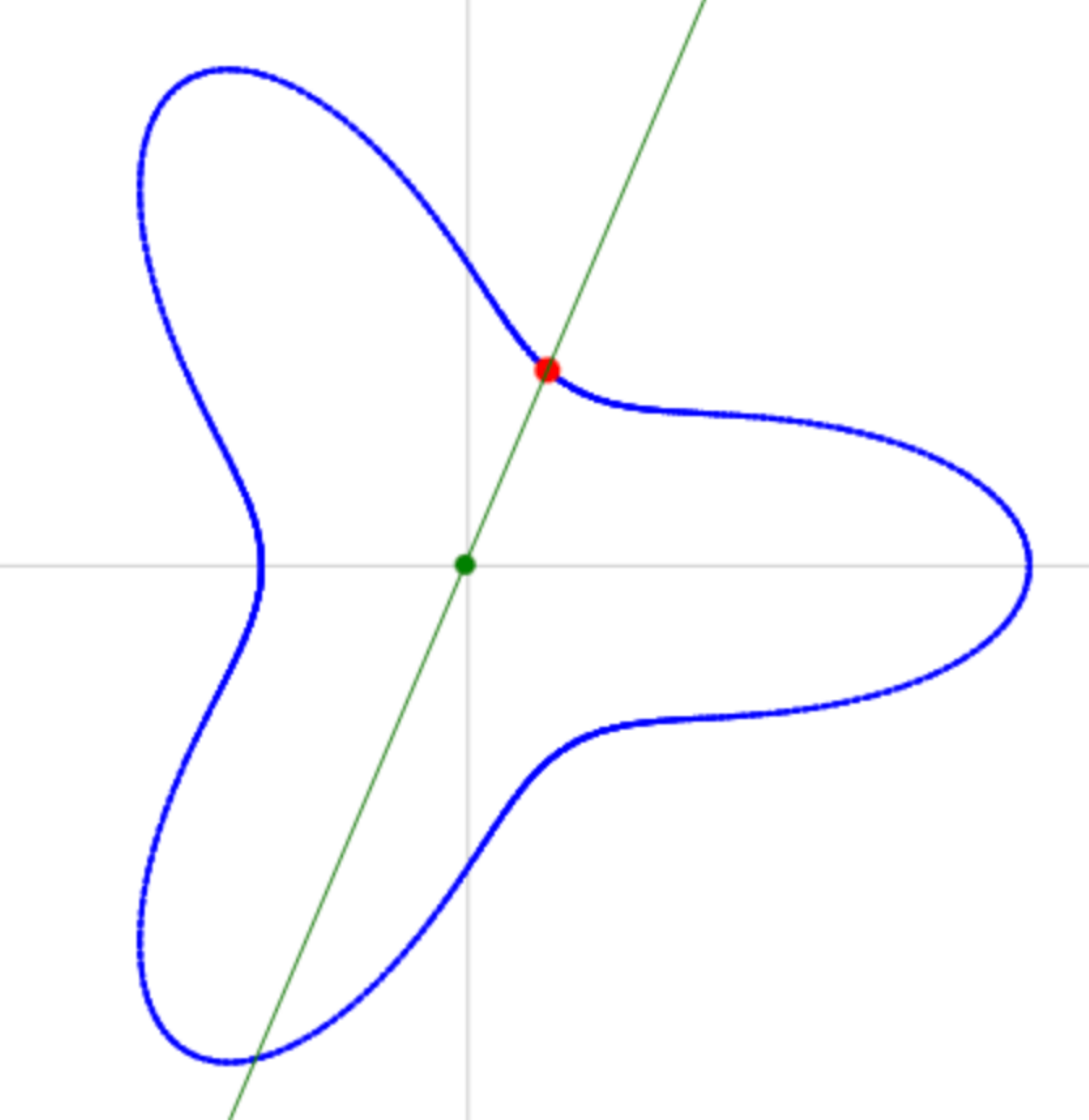}
    \caption{Motion ``at infinity'' for $f(x)=e^{\sin 3x}$
    (the dot in the middle is the scaled-down unit circle).}
    \label{inf}
\end{figure}

\begin{figure}[htbp]
    \centering
    \includegraphics[width=0.5\linewidth]{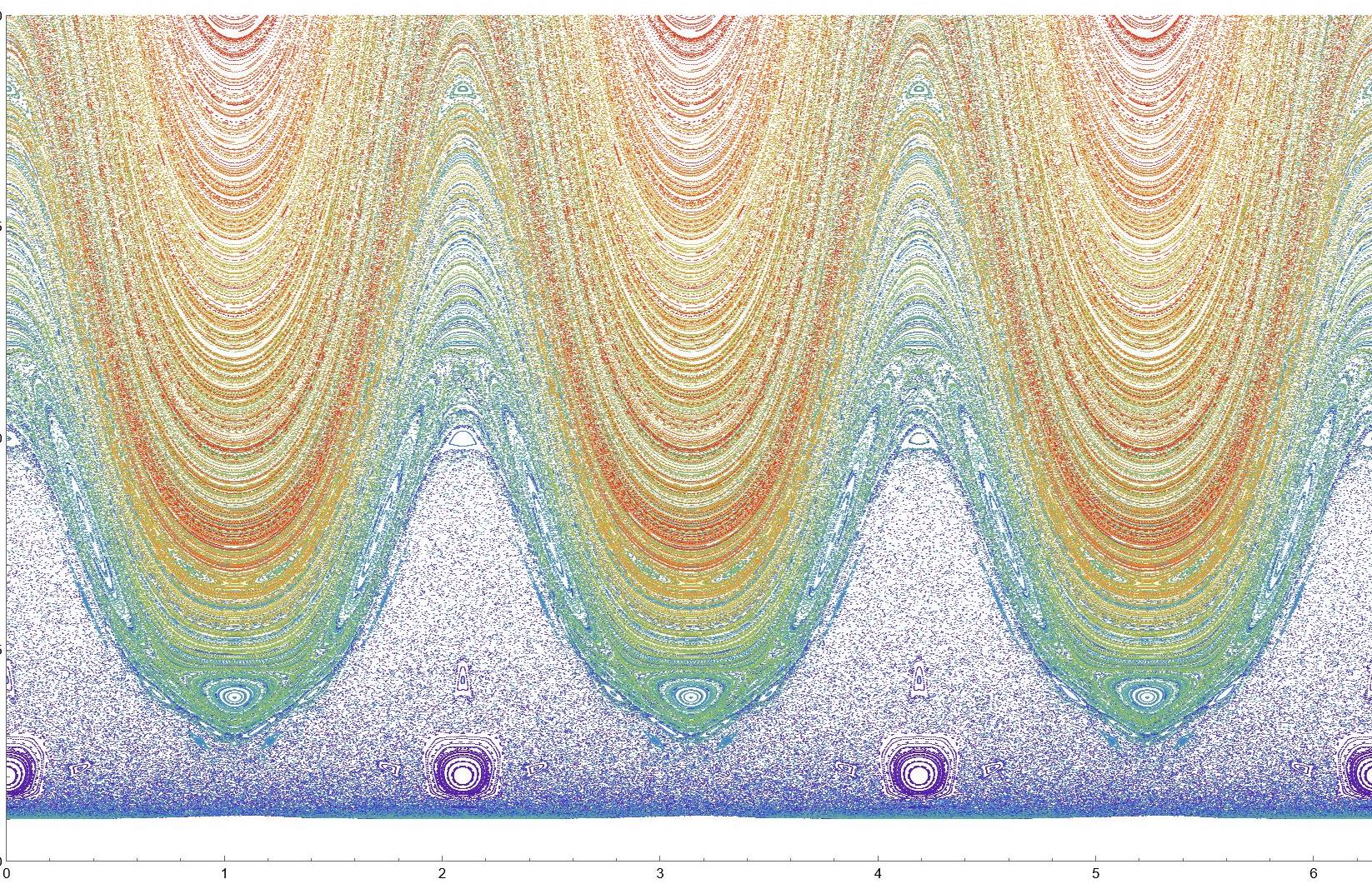}
    \caption{Phase portrait of $\psi_f^2$ for
    $f(x)=e^{\sin 3x}$.}
    \label{fig:sergei2}
\end{figure}

\begin{example}
{\rm
Let $f(x)=e^{\sin3x}$. Choose an initial point far from the origin and consider its orbit under $\psi_f^2$. After rescaling the picture, the orbit appears to follow
a closed curve; see Figure~\ref{inf}. More precisely, in accordance with Theorem~\ref{HAM}, the orbit stays approximately on a level curve of the Hamiltonian $H$.
Figure~\ref{fig:sergei2} shows the corresponding phase portrait. The existence of invariant curves suggested by these numerical pictures is established rigorously in the next theorem.}
\end{example}

\begin{theorem}\label{LUCA}
Assume that the positive smooth $2\pi$-periodic function $f$
satisfies~\eqref{add}. Then there exist essential invariant curves of
$\psi_f^2$ arbitrarily far from the origin. Consequently, every orbit
of $\psi_f$ is bounded.
\end{theorem}

\noindent
The proof uses the following theorem of Douady \cite[Corollary~II.2]{Douady1982}. To avoid confusion with points of the phase space, we denote the annulus in the statement by
\[
\mathbb A:=\mathbb S\times[0,1],
\qquad
\mathbb A_\delta:=\mathbb S\times[0,\delta),
\qquad
\mathbb A_0:=\mathbb S\times\{0\}\, .\]
\begin{theorem}\label{douady}
Let $g\in C^k(\mathbb A_\delta,\mathbb A)$ be a diffeomorphism which admits, in a neighborhood of
$\mathbb A_0$, an expansion of the form
\[
g(\varphi,y)
=
\left(
\varphi+\alpha\pm\eta(\varphi)y+o(y),
\;
y+o(y)
\right)\, ,
\]
where
\[
\alpha\in\mathbb R,
\qquad
0<\eta\in C^{k-1}(\mathbb S,\mathbb R_+)\, .
\]
Assume that $g$ has the intersection property and that all its
iterates have the same property. Suppose further that either
$\alpha\in\mathbb Q$ and $k>5$, or $\alpha$ is a Diophantine
irrational and $k=\infty$. Then, for every $\gamma>0$ and every
$0\leq k'<k-4$,
there exists $\varepsilon>0$ such that, if
\[
K
=
\left\{
\beta\in\mathbb R:
|\beta-\alpha|\leq\varepsilon
\ \text{and}\
\left|\beta-\frac pq\right|
>
\gamma\frac{|\beta-\alpha|}{q^2}
\ \text{for every }\frac pq\in\mathbb Q
\right\},
\]
then there exists a continuous injective map $G:\mathbb S\times K\longrightarrow\mathbb A_\delta$ which is isotopic to the canonical inclusion and satisfies
$$g\circ G=G\circ T\, ,$$ 
where
\[
T(\varphi,\beta)=(\varphi+\beta,\beta)\, .
\]
Moreover, for $\beta\in K$, the maps $G_\beta:\mathbb S\longrightarrow\mathbb A_\delta$ and 
$G_\beta(\varphi)=G(\varphi,\beta)$ are of class $C^{k'}$, and
\[
\lim_{\beta\to\alpha}
\|G_\beta-G_\alpha\|_{C^{k'}}=0,
\qquad
G_\alpha(\varphi)=(\varphi,0)\, .
\]
\end{theorem}
\noindent Recall that the intersection property means that every essential simple closed curve intersects its image. In our application $\alpha=0$, so only the rational case of Douady's theorem is used.
\begin{proof}[Proof of Theorem~\ref{LUCA}]
In polar coordinates, write
\[
\psi_f:
P_0=(\varphi_0,r_0)
\longmapsto
P_1=(\varphi_1,r_1)\, .
\]
Let $\theta_0
=
\varphi_0+\arccos\left(\frac1{r_0}\right)$. The tangent segment from $P_0$ to
the unit circle has length $\sqrt{r_0^2-1}$. After multiplication by $f(\theta_0)$, elementary geometry gives
\begin{equation}\label{eq:polar-psi-f}
\begin{cases}
\displaystyle
\varphi_1
=
\varphi_0
+
\arccos\left(\frac1{r_0}\right)
+
\arctan\left(
f(\theta_0)\sqrt{r_0^2-1}
\right),
\\[3mm]
\displaystyle
r_1
=
\sqrt{
1+
f(\theta_0)^2(r_0^2-1)
}\, .
\end{cases}
\end{equation}
\noindent Introduce the compactifying radial coordinate $y=\frac1r$. Then $r=1$ corresponds to $y=1$, whereas infinity corresponds to
$y=0$. Hence the compactified phase space is $\mathbb S\times[0,1]$. As $y_0\to0^+$,
\[
\arccos y_0
=
\frac\pi2-y_0+O(y_0^3)
\qquad \text{and} \qquad 
\sqrt{r_0^2-1}
=
\frac1{y_0}+O(y_0)\, .
\]
Substituting 
\[
\arctan u
=
\frac\pi2-\frac1u+O(u^{-3}),
\qquad u\to+\infty\, ,
\]
in~\eqref{eq:polar-psi-f}, and expanding  $f$ gives
\begin{equation}\label{eq:first-expansion}
\begin{cases}
\displaystyle
\varphi_1
=
\varphi_0+\pi
-
\left(
1+\frac1{f(\varphi_0+\pi/2)}
\right)y_0
+
O(y_0^2),
\\[3mm]
\displaystyle
y_1
=
\frac{y_0}{f(\varphi_0+\pi/2)}
+
O(y_0^2)\, .
\end{cases}
\end{equation}
The remainders are uniform in $\varphi_0$. Applying~\eqref{eq:first-expansion} once more yields, for the lift of
$\psi_f^2$ close to the identity,
\[
\begin{cases}
\displaystyle
\varphi_2
=
\varphi_0
-
\left(
1+
\frac{2}{f(\varphi_0+\pi/2)}
+
\frac{1}{
f(\varphi_0+\pi/2)f(\varphi_0+3\pi/2)}
\right)y_0
+
O(y_0^2),
\\[4mm]
\displaystyle
y_2
=
\frac{y_0}{
f(\varphi_0+\pi/2)f(\varphi_0+3\pi/2)}
+
O(y_0^2)\, .
\end{cases}
\]
Under assumption~\eqref{add}, $f(\varphi_0+\pi/2)
f(\varphi_0+3\pi/2)
=
1$, and therefore
\begin{equation}\label{expansion}
\begin{cases}
\displaystyle
\varphi_2
=
\varphi_0-\eta(\varphi_0)y_0+O(y_0^2),
\\[2mm]
\displaystyle
y_2
=
y_0+O(y_0^2)\, ,
\end{cases}
\end{equation}
where
\begin{equation}\label{eta}
\eta(\varphi_0)
=
2+\frac{2}{f(\varphi_0+\pi/2)}
>0\, .
\end{equation}
It remains to verify the intersection hypothesis in Theorem~\ref{douady}. By~\eqref{add}, $\int_0^{2\pi}\log f(x)\,dx=0$, so Theorem~\ref{thm:Lagr} implies that $\psi_f$ is exact symplectic.
Consequently, every iterate $\psi_f^n$ is exact symplectic as well. An exact symplectic annulus map isotopic to the identity has the intersection property for essential curves; hence $\psi_f^2$ and all its iterates satisfy the intersection hypothesis required by Douady's theorem. \\
We can therefore apply Theorem~\ref{douady} to $g=\psi_f^2$, with $\alpha=0$, using~\eqref{expansion} and the positivity of~\eqref{eta}. It provides essential invariant curves of $\psi_f^2$ arbitrarily close to the boundary $y=0$, that is, arbitrarily far from the origin in the original polar coordinates. \\
Finally, let $P$ be any point of the phase space. Choose one of these essential invariant curves lying farther from the origin than $P$. The compact annular region between the unit circle and this invariant curve is invariant under $\psi_f^2$, so all even iterates of $P$ remain bounded. Its image under the continuous map $\psi_f$ is also compact, and therefore the odd iterates remain bounded as well. Hence every orbit of $\psi_f$ is bounded.
\end{proof}

\begin{figure}[htbp]
    \centering
    \includegraphics[width=0.5\linewidth]{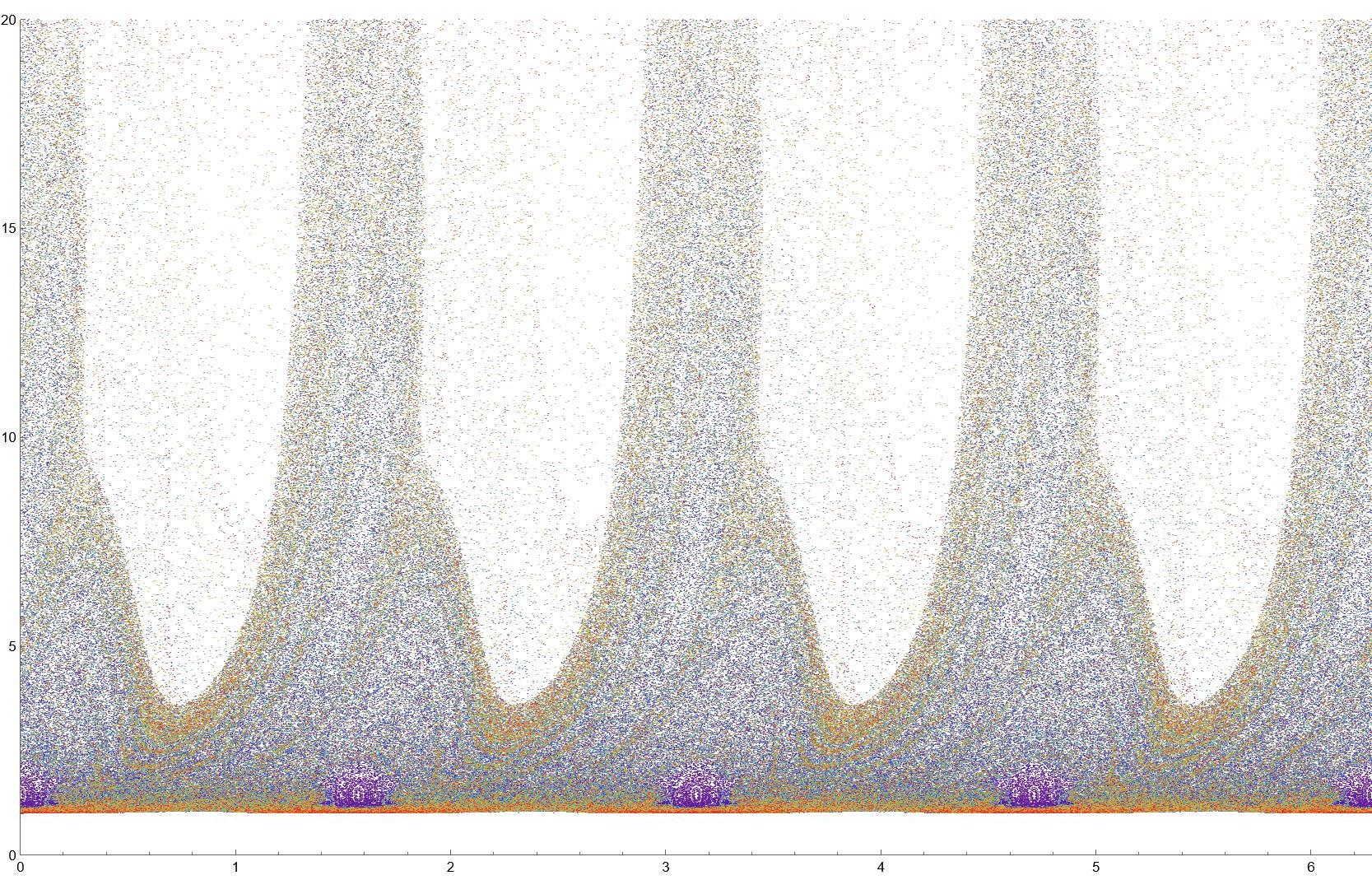}
    \caption{Phase portrait of $\psi_f^2$ for
    $f(x)=e^{\sin4x}$.}
    \label{fig:sergei3}
\end{figure}

\begin{remark}
Since in our application the boundary rotation is $\alpha=0\in\mathbb Q$, the version of Douady's theorem quoted above only requires finite regularity $C^k$ with $k>5$. Thus the same argument applies to $f\in C^k$, $k>5$, provided $f$ is positive and satisfies~\eqref{add}.
\end{remark}

\begin{remark}
Figure~\ref{fig:sergei3} shows the phase portrait of $\psi_f^2$ for $f(x)=e^{\sin4x}$,  which does not satisfy condition~\eqref{add}. No invariant curves are visible in the numerical phase portrait.
\end{remark}

\section{Higher-dimensional dissipative outer billiards}
\label{sect:higher-dim}

We now turn to the higher-dimensional setting. Suppose that $\partial \Omega$ is a smooth hypersurface in $\mathbb{R}^{2n}$, which is now equipped with the standard symplectic structure $\omega$. In this setting, each tangent space of $\partial \Omega$ contains a distinguished direction determined by $\omega$, namely its \emph{characteristic line}, given as the symplectic complement of the tangent space. More precisely, if $J:\mathbb{R}^{2n}\to \mathbb{R}^{2n}$ is a complex structure compatible with $\omega$ (meaning that $\omega(u,v) = Ju\cdot v$ for any pair of vectors $u,v$), then the characteristic line at $M\in \partial \Omega$ is
\[
(T_M\partial \Omega)^\omega = \text{span}\{J {\cal N}(M)\}\, ,
\]
where ${\cal N}(M)$ denotes the unit normal vector to $\partial \Omega$ at $M$. The vector $J{\cal N}(M)$ plays the role of the vector $\mathbf{e}_\alpha$ from Section~\ref{prima sezione}.\\
\noindent Suppose now that $\partial \Omega$ is strongly convex, i.e., its second fundamental form is positive definite at every point.
Then, for every point $A$ in the exterior of $\Omega$, there is a unique $M\in \partial \Omega$ such that $A$ lies on the \emph{negative} part of the characteristic line at $M$. That is, $A = M - tJ{\cal N}(M)$ for some $t>0$. Similarly, there is a unique $N\in \partial \Omega$ such that $A$ lies on the \emph{positive} part of the characteristic line at $N$. This is proved in Lemma 2.4 of \cite{AlbersChavezCalizTabachnikov2026}.\\
For $a\in (0,1)$, the dissipative outer symplectic billiard map $\psi_a$ takes every point $A$ in the exterior of $\Omega$ to
\[
\psi_a(A) = M +a (M -A)\, .
\]
See Figure \ref{fig:diss-orbit}. The same formula defines $\psi_a$ for every $a>0$; below we restrict to $0<a<1$, except in the final conjecture. 
\begin{remark}
Unlike the planar case, for $a\neq 1$, the map $\psi_a$ does not satisfy the identity $\psi_a^* \omega = a^2 \omega$.
\end{remark}
\noindent In the planar case, Theorem \ref{primo} shows that, for every $a\in (0,1)$, all orbits starting sufficiently close to the table converge to the boundary. In particular, there are no nontrivial periodic orbits in a sufficiently small neighborhood of the table. Together with the behavior at infinity (Proposition \ref{first pro}), this suggests that the nontrivial dynamics of the dissipative map should take place in an intermediate region between the table and infinity. We will show that these conclusions persist in higher dimensions. The proof about non-escape to infinity contained in Proposition \ref{first pro} \textit{(iii)} works for higher dimensions. Here, we show how to extend the arguments regarding the behavior near the table to the higher-dimensional case.\\
\noindent Let us first present two results and explain how they imply the main theorem (Theorem \ref{thm:attractor}, the analogue of Theorem \ref{primo}). Their proofs are given after the theorem.
\begin{proposition}
    \label{prop:ratio}
The quotient $|AM|/|NA|$ is bounded above and below by uniform constants $C, 1/C> 0$ that only depend on $\Omega$:
\[
\dfrac{1}{C} \leq \dfrac{|AM|}{|NA|} \leq C\, .
\]
\end{proposition}

\begin{proposition}
    \label{prop:x->y}
    Let $N, M \in \partial \Omega$ such that their characteristic lines intersect at some exterior point $A$. If $N\rightarrow M $, then $|AM|/|NA| \rightarrow 1$. More formally, for every $\epsilon>0$ there is $\delta>0$ such that
    \[
    |NM|<\delta \Rightarrow \left|\dfrac{|AM|}{|NA|}-1 \right|<\epsilon\, .
    \]
\end{proposition}
\noindent These two propositions imply the following result.
\begin{theorem}
    \label{thm:attractor}
    For any $a\in (0,1)$, there is $r>0$ such that if $A$ satisfies $|NA|<r$, then
    \[
    \lim_{n\rightarrow \infty} \textnormal{dist}(\psi_a^n(A) , \partial \Omega) = 0\, .
    \]
\end{theorem}

\begin{proof} [Proof of Theorem \ref{thm:attractor}, assuming the propositions above] Choose $\epsilon = \dfrac{1-a}{1+a}$ (which is positive, since $0<a<1$). By Proposition \ref{prop:x->y}, there is $\delta>0$ such that
\begin{equation}
    \label{eq:x->y}
    |NM|<\delta \Rightarrow  1-\epsilon<\dfrac{|AM|}{|NA|}<1+ \epsilon\, .
\end{equation}
\noindent Let $C$ be the constant given by Proposition \ref{prop:ratio}, and set $r=\delta/(1+C)$. We will show that given any $A_0$ such that $|N_0A_0|<r$, if
\[
\psi_a^n(A_0) = A_n = M_n - |A_nM_n|J{\cal N}(M_n)
= N_n + |N_nA_n|J{\cal N}(N_n)\, ,
\]
where $M_n=N_{n+1} \in \partial \Omega$ are the corresponding  points of tangency (see Figure \ref{fig:diss-orbit}), then there is some $\lambda<1$ such that
\[
|A_nN_n| \leq \lambda^n |A_0N_0|\, .
\]

\begin{figure}
    \centering
    \includegraphics[width=0.65\linewidth]{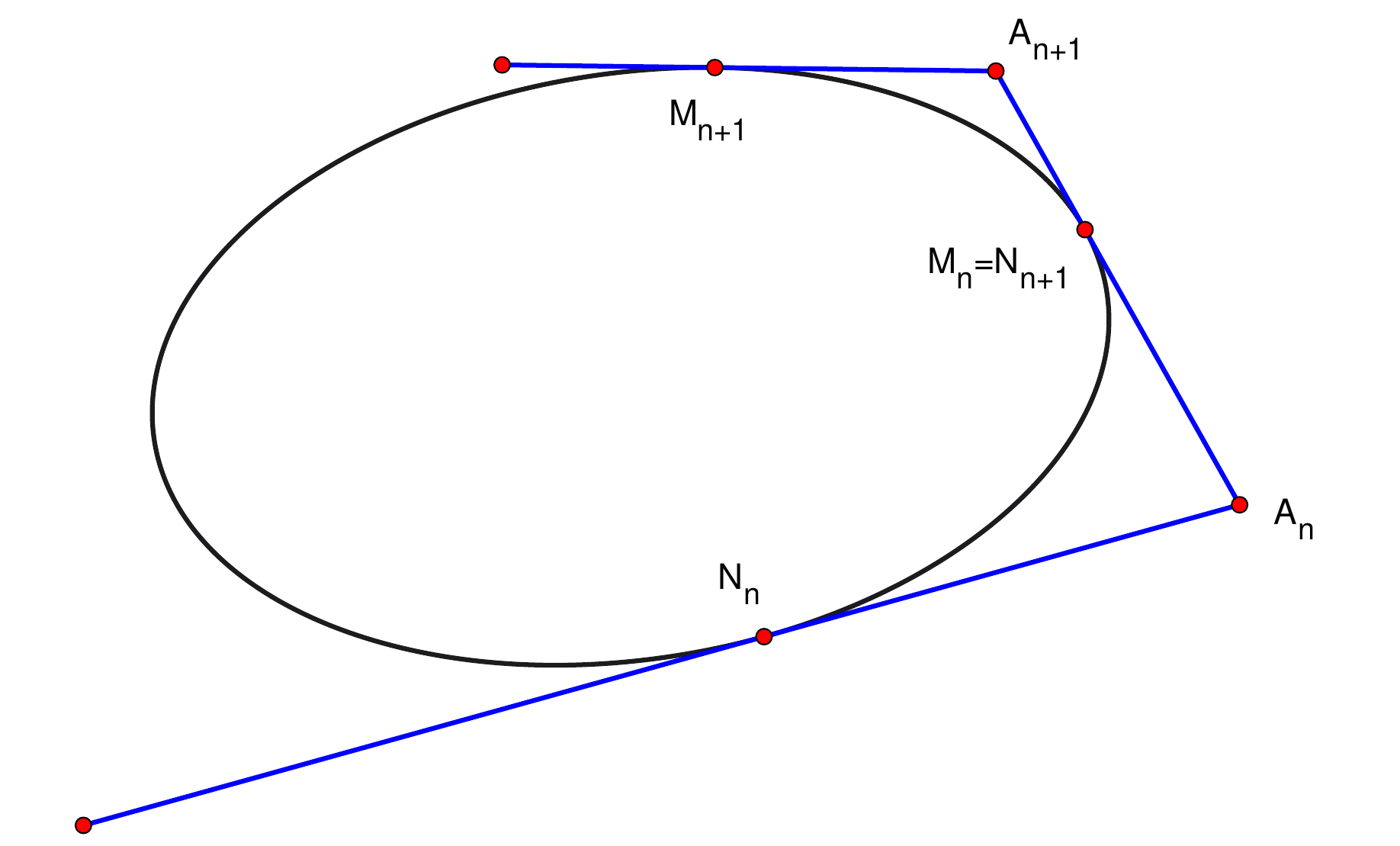}
    \caption{An orbit of $\psi_a$. Each $A_n=\psi_a^n(A_0)$ is the intersection of the characteristic lines at $N_n, M_n \in \partial \Omega$.}
    \label{fig:diss-orbit}
\end{figure}
\noindent This proves the claim, since
\[
0\leq
\limsup_{n\rightarrow\infty}
\operatorname{dist}(\psi_a^n(A_0),\partial\Omega)
\leq
\lim_{n\rightarrow\infty}|A_nN_n|
\leq
\lim_{n\rightarrow\infty}\lambda^n|A_0N_0|
=0\, .
\]
\noindent Proceed by induction. Suppose $|A_nN_n|<r$ and
$|A_nN_n|\leq\lambda^n|A_0N_0|$, where
$\lambda:= a(\epsilon+1)$. By our choice of $\epsilon$,
\[
\lambda= a(\epsilon+1 )=\dfrac{2a}{1+a} <1
\quad \text{since }a<1\, .
\]
By Proposition \ref{prop:ratio} we have
$|A_nM_n|\leq C|N_nA_n|$. Together with the triangle inequality and our choice of $r$, we get
\[
|N_nM_n|\leq |N_nA_n|+|A_nM_n|
\leq (1+C)|N_nA_n|
< (1+C)r = \delta\, .
\]
We can then apply Equation~\eqref{eq:x->y} to conclude
$|A_nM_n|<(\epsilon+1)|N_nA_n|$. Thus
\[
|A_{n+1}N_{n+1}|
=|A_{n+1}M_n|
=a|A_nM_n|
<a(\epsilon+1)|N_nA_n|
=\lambda |N_nA_n|
\leq \lambda^{n+1}|A_0N_0|\, .
\]
The inequality $|A_{n+1}N_{n+1}|<r$ follows immediately from the previous inequality, since $\lambda<1$ and by hypothesis $|A_0N_0|<r$.
\end{proof}

\noindent We first prove Proposition~\ref{prop:x->y} and then deduce Proposition~\ref{prop:ratio}.

\begin{proof} [Proof of Proposition~\ref{prop:x->y}]
Since $A$ belongs to the characteristic lines of $N$ and $M$, one can write $A$ explicitly, using ${\cal N}(N), {\cal N}(M)$, the unit normal vectors to $\partial \Omega$ at $N$ and $M$, and $J$ the complex structure compatible with $\omega$:
\[
N + |NA|J{\cal N}(N)
=
A
=
M - |AM|J{\cal N}(M)\, ,
\]
or equivalently
\[
M-N
=
|NA|J{\cal N}(N)
+
|AM|J{\cal N}(M)\, .
\]
\noindent Taking the dot product with ${\cal N}(N)$ and ${\cal N}(M)$ in turn and using 
$\omega(x,y)=Jx\cdot y$ gives
\begin{equation}
\label{eq:system-dot}
\begin{aligned}
(N-M)\cdot {\cal N}(N)
&=
|AM|\,\omega({\cal N}(N),{\cal N}(M)),\\
(M-N)\cdot {\cal N}(M)
&=
|NA|\,\omega({\cal N}(N),{\cal N}(M))\, .
\end{aligned}
\end{equation}
\noindent Strict convexity implies that the left-hand sides of these equalities are strictly positive for $N\ne M$. Since $|AM|>0$ and $|AN|>0$, it follows that
\[
\omega({\cal N}(N),{\cal N}(M))>0\, .
\]
Therefore,
\begin{equation}
    \label{eq:quotient}
    \dfrac{|AM|}{|NA|}
    =
    \dfrac{(N-M)\cdot {\cal N}(N)}
    {(M-N)\cdot {\cal N}(M)}\, .
\end{equation}
\noindent For $N$ and $M$ sufficiently close, let
$\gamma:[-t,t]\to\partial\Omega$ be the short unit-speed geodesic
joining them, parameterized so that
\[
\gamma(-t)=N,\qquad \gamma(t)=M.
\]
Set $A'=\gamma(0)$ and $u=\gamma'(0)$, and write
${\cal N}(s):={\cal N}(\gamma(s))$. Then ${\cal N}(\pm t)
=
{\cal N}(0)
\pm t\,d_u{\cal N}(0)
+
O(t^2)$, while $\gamma(t)-\gamma(-t)=2tu+O(t^3)$. 
Set
\[
K_u:=u\cdot d_u{\cal N}(0)>0\, ,
\]
where  positivity follows from strong convexity. 
Since ${\cal N}(0)\cdot u=0$, we obtain
\[
(N-M)\cdot {\cal N}(N) =
(\gamma(-t)-\gamma(t))\cdot{\cal N}(-t) =
2t^2K_u+O(t^3)
=
2t^2K_u(1+O(t))\]
and
$$
(M-N)\cdot {\cal N}(M) =
(\gamma(t)-\gamma(-t))\cdot{\cal N}(t) =
2t^2K_u+O(t^3)
=
2t^2K_u(1+O(t))\, .
$$
Because $\partial\Omega$ is compact and strongly convex, these
estimates are uniform on the unit tangent bundle. Hence
\[
\dfrac{|AM|}{|NA|}
=
\dfrac{1+O(t)}{1+O(t)}
=
1+O(t)\, ,
\]
and therefore $|AM|/|NA|\to1$ as $N\to M$.
\end{proof}

\begin{proof} [Proof of Proposition~\ref{prop:ratio}]
For $N\neq M$, define
\[
R(N,M)
:=
\dfrac{(N-M)\cdot{\cal N}(N)}
{(M-N)\cdot{\cal N}(M)}\, .
\]
By strict convexity, both the numerator and the denominator are positive. The computation in the proof of
Proposition~\ref{prop:x->y} shows that
\[
R(N,M)\longrightarrow1
\qquad\text{as }M\to N\, .
\]
Thus, by setting $R(N,N)=1$, the function $R$ extends to a positive continuous function on the compact space $\partial\Omega\times\partial\Omega$. Consequently, there exists
$C\geq1$, depending only on $\Omega$, such that
\[
\frac1C\leq R(N,M)\leq C
\]
for all $N,M\in\partial\Omega$. Whenever the characteristic lines at $N$ and $M$ intersect at an exterior point $A$ as above, Equation~\eqref{eq:quotient} gives
\[
R(N,M)=\frac{|AM|}{|NA|}\, ,
\]
which proves the result.
\end{proof}
\noindent As a consequence of Theorem \ref{thm:attractor}, we obtain a higher-dimensional analogue of Theorem \ref{secondo}  for dissipative symplectic outer billiards. \\
~\newline
\noindent A higher-dimensional notion of Birkhoff attractor has recently been introduced by M.-C. Arnaud, V. Humili\`ere and C. Viterbo \cite{ArnaudHumiliereViterbo2026} for conformally exact symplectic dynamics. Since, by the remark above, the present dissipative outer symplectic billiard map is not conformally symplectic when $a\neq1$, that framework does not directly apply here. We therefore formulate the following result only in terms of the global attractor.

\begin{theorem}
\label{thm:secondo-higher}
For every strongly convex smooth domain
$\Omega\subset(\mathbb R^{2n},\omega)$, there exists $\tilde a = \tilde a(\Omega) \in(0,1)$ such that, if $a\in(0,\tilde a)$, then
$\psi_a$ has no periodic orbits in
\[
{\cal A} = \mathbb R^{2n}\setminus\operatorname{cl}(\Omega)\, ,
\]
and its global attractor coincides with $\partial\Omega$.
\end{theorem}

\begin{proof}
Let $C$ be the constant in Proposition~\ref{prop:ratio} and choose $\tilde a<1/C$. For every orbit we have
\[
|A_{n+1}N_{n+1}|
=
a|A_nM_n|
\leq
aC\,|A_nN_n| \Rightarrow
|A_nN_n|
\leq
(aC)^n|A_0N_0|
\longrightarrow0\, .
\]
It follows that
\[
\operatorname{dist}(A_n,\partial\Omega)\longrightarrow0\, .
\]
The convergence is uniform on bounded subsets of the exterior, so the global attractor is $\partial\Omega$. In particular, there can be no periodic orbit contained in ${\cal A}$.
\end{proof}

\noindent Theorem \ref{thm:secondo-higher} indicates that, for sufficiently small values of $a$, $\psi_a$ has no periodic orbits in the exterior of the domain. This is in sharp contrast with the conservative case ($a=1$), as Theorem 2 in \cite{AlbersChavezCalizTabachnikov2024} guarantees the existence of periodic orbits of odd period in outer symplectic billiards. In the planar setting, Theorem \ref{thm:2fix} ensures that the composition of dissipative billiard maps with coefficients $a_i$ satisfying $\prod_i a_i=1$ has fixed points corresponding to at least two geometrically distinct circumscribed polygons for each admissible rotation number.\\
~\newline
\noindent The existence argument in the planar case does not extend directly to this setting. As observed above, the individual higher-dimensional maps do not satisfy the planar conformal-symplectic identity, so the corresponding computation cannot be used. Moreover, the exterior of a strongly convex table in $\mathbb R^{2n}$ has the homotopy type of $\mathbb S^{2n-1}$. For $n\ge2$, there is therefore no annular winding number analogous to the one used in the planar Poincar\'e--Birkhoff argument. These differences motivate the following conjecture.

\begin{conjecture}
{\textit{Let $\partial\Omega\subset\mathbb R^{2n}$ be a strongly convex
compact hypersurface, let $q\geq3$, and let
$a_1,\ldots,a_q>0$ satisfy
\[
\prod_{i=1}^q a_i=1.
\]
Then the composition
\[
\psi_{a_q}\circ\psi_{a_{q-1}}\circ\cdots\circ\psi_{a_1}
\]
has at least one fixed point in
$\mathbb R^{2n}\setminus\operatorname{cl}(\Omega)$.}}
\end{conjecture}

\noindent We stress that the restriction $q\geq3$ is necessary. For $q=1$, one recovers the classical outer symplectic billiard map, which has no fixed points in
the exterior. The case $q=2$ already fails for the sphere: each characteristic-plane angular increment lies strictly between $0$ and
$\pi$, and hence two such increments cannot add up to $2\pi$.

\bibliographystyle{plain}
\bibliography{biblio.bib}

\end{document}